\documentclass[10pt]{amsart}

\usepackage[utf8]{inputenc}
\usepackage{amssymb,amsmath}
\usepackage{amscd}

\usepackage{comment}

\usepackage{mathtools}

\usepackage[all]{xy}
\usepackage[onehalfspacing]{setspace}
\usepackage{graphicx}

\usepackage{url}
\usepackage[backref=page]{hyperref}

\usepackage{enumitem}

\usepackage[margin=2cm]{geometry}

\usepackage{tikz-cd}
\usepackage{array}
\usepackage{verbatim}
\usepackage{xspace}
\usepackage{xcolor} 
\usepackage{caption}

\usepackage{dsfont}

\usepackage[normalem]{ulem}

\usepackage{pdfpages}
\usepackage{lipsum,atbegshi,etoolbox}

\newcommand{\ZZ}{\ensuremath{\mathbb{Z}}\xspace}

\newcommand{\Z}[1]{\ensuremath{\mathbb{Z}_{(#1)}}\xspace}
\newcommand{\NN}{\ensuremath{\mathbb{N}}\xspace}
\newcommand{\LL}{\ensuremath{\mathbb{L}}\xspace}

\newcommand{\rarr}{\rightarrow}

\newcommand{\xrarr}[1]{\xrightarrow{#1}}

\newcommand{\wt}[1]{\widetilde{#1}}

\newcommand{\mc}[1]{\ensuremath{\mathcal{#1}}}

\newcommand{\ot}{\otimes}

\newcommand{\Sm}{\mathcal{S}\mathrm m}
\newcommand{\SmProj}{\mathcal{S}\mathrm m\mathcal{P}\mathrm{roj}}

\newcommand{\Spec}{\mathrm{Spec\ }}

\newcommand{\End}{\ensuremath{\mathrm{End}}}

\newcommand{\F}[1]{\mathbb{F}_{#1}}

\newcommand{\un}{\ensuremath{\mathds{1}}}

\newcommand{\SO}{\mathrm{SO}}
\newcommand{\CM}{\mathrm{CM}}
\newcommand{\HH}{\mathrm{H}}

\newcommand{\CH}{\ensuremath{\mathrm{CH}}}
\newcommand{\Ch}{\ensuremath{\mathrm{Ch}}}

\newcommand{\family}[2]{\ensuremath{(#1)_{#2}}} 

\newcommand{\Hom}{\ensuremath{\mathrm{Hom}}}

\newcommand{\hyp}{\ensuremath{\mathbb{H}}}   
\newcommand{\sh}[1]{\ensuremath{(#1)}}   
\newcommand{\iw}{\ensuremath{i_\mathrm{W}}}   
\newcommand{\an}{\ensuremath{\mathrm{an}}}   

\newcommand{\A}{\ensuremath{A}}   

\newcommand{\Kn}{\ensuremath{\mathrm{K}(n)}}

\newcommand{\CKn}{\ensuremath{\mathrm{CK}(n)}}

\renewcommand{\int}{\ensuremath{\mathrm{int}}}

\newcommand{\At}[1]{\ensuremath{{\A}\!\left(#1\right)}}   

\newcommand{\Cht}[1]{\ensuremath{{\Ch}\!\left(#1\right)}}
\newcommand{\Knt}[1]{\ensuremath{{\Kn}\!\left(#1\right)}}

\newcommand{\CKnt}[1]{\ensuremath{{\CKn}\!\left(#1\right)}}

\newcommand{\mottech}{\ensuremath{\mathrm{M}}}   
\newcommand{\M}{\mathrm{M}}
\newcommand{\Mot}[2]{\ensuremath{\mottech_{#1}\!\left(#2\right)}}   
\newcommand{\MA}[1]{\ensuremath{\Mot{\A}{#1}}}

\newcommand{\MCh}[1]{\ensuremath{\Mot{\Ch}{#1}}}
\newcommand{\MKn}[1]{\ensuremath{\Mot{\Kn}{#1}}}

\newcommand{\Mker}[1]{\ensuremath{\widetilde{\,\mottech}_{\Kn}\!\left(#1\right)}} 

\newcommand{\oA}{\ensuremath{\overline\A}}   
\newcommand{\oCH}{\ensuremath{\overline{\CH}}}
\newcommand{\oCh}{\ensuremath{\overline{\Ch}}}
\newcommand{\oKn}{\ensuremath{\overline\Kn}}

\newcommand{\oAt}[1]{\ensuremath{{\oA}\left(#1\right)}}   

\newcommand{\oCht}[1]{\ensuremath{{\oCh}\left(#1\right)}}
\newcommand{\oKnt}[1]{\ensuremath{{\oKn}\left(#1\right)}}

\newcommand{\rk}{\ensuremath{\mathrm{rk\ }}}

\newcommand{\Smk}{\ensuremath{\mathcal S\mathrm m_k}}   

\newcommand{\und}[1]{\underline{#1}}

\newcommand{\OGr}{\ensuremath{\mathrm{OGr}}}   
\newcommand{\SB}{\mathrm{SB}}
\newcommand{\Gr}{\mathrm{Gr}}

\newtheorem{Def}{Definition}[section]

\newtheorem{Rk}[Def]{Remark}
\newtheorem{Ex}[Def]{Example}
\newtheorem{Assumption}[Def]{Assumption}

\newtheorem{Th}[Def]{Theorem}
\newtheorem{Prop}[Def]{Proposition}

\newtheorem{Cr}[Def]{Corollary}
\newtheorem{Lm}[Def]{Lemma}

\newtheorem*{Th-intro}{Theorem}
\newtheorem*{Cr-intro}{Corollary}
\newtheorem*{Def-intro}{Definition}
\newtheorem*{Prop-intro}{Proposition}
\newtheorem*{Conj-intro}{Conjecture}

\renewcommand{\char}{\ensuremath{\mathrm{char}}\, }

\title[On the quadratic forms from $I^n$ and virtual Pfister neighbours, and their $J$-invariant]{
On the quadratic forms from $I^n$ and virtual Pfister neighbours,\\ and their $J$-invariant}
\author{Andrei Lavrenov, Pavel Sechin, Maksim Zhykhovich}

\numberwithin{equation}{section}

\begin{document}

\date{}

\begin{abstract}
We study two problems in the theory of quadratic forms: isotropy of forms in the powers $I^n$ of the fundamental ideal of the Witt ring, and the characterization of virtual Pfister neighbours. We compute the $J$-invariant of forms in $I^n$ of dimension $<2^{n+1}$, using Morava K-theory.
We characterize virtual Pfister neighbours in terms of algebraic cycles on orthogonal Grassmannians,
introducing a new discrete invariant $J(i,q)$. In dimensions $2^{n+1}$ and $2^{n+1}-1$, our characterization is
expressed in terms of the classical $J$-invariant.

\end{abstract}


\maketitle

\section{Introduction}

The theory of motives, introduced by Grothendieck, 
is a powerful framework that captures information about cohomology of algebraic varieties via algebraic cycles.
One of its most celebrated applications is  
Voevodsky's proof of the Milnor conjecture~\cite{Voe_Z2}, relying on the motivic decomposition of Pfister quadrics 
determined by Rost~\cite{Rost}. Generalizing the latter, Karpenko described motivic summands of projective homogeneous varieties 
and related them to the canonical dimension~\cite{Karp-poincare}.

Central to this paper is the motivic decomposition of maximal orthogonal Grassmannians,
which is encoded by the $J$-invariant
introduced by Vishik~\cite{Vish-grass}. 
Generalized in~\cite{PSZ}, this invariant has proved to be an effective tool in the theory of quadratic forms and algebraic groups. Remarkably, it has played  an important role in the progress toward Kaplansky's problem about possible values of the $u$-invariant due to Vishik~\cite{Vish-u-inv} and recently Karpenko~\cite{Karp-u}, as well as in Garibaldi and Geldhauser's solution to Serre's problem concerning groups of type $\mathsf E_8$ and their finite subgroups~\cite{Sem-coh-inv,SemE8}.

The results of the present paper relate
the $J$-invariant to several classical questions in the theory of quadratic forms. 
\begin{itemize}
\item
First, for anisotropic quadratic forms from $I^n$ of dimension less than $2^{n+1}$ we show that the $J$-invariant is determined solely by the dimension,
confirming the expectation that such forms admit a reasonable classification~\cite{Scully_holes}.
\item
Second, we prove that for quadratic forms in $I^n$ of dimension $2^{n+1}$ the $J$-invariant determines the isotropy of the form.
This confirms an unpublished expectation of Vishik's from the 2000s. 
\item
 Third, we show that the $J$-invariant controls whether arbitrary forms of dimensions $2^{n+1}$ and $2^{n+1}-1$ 
 can become Pfister neighbours over some field extension of the base field; such forms are called virtual Pfister neighbours. 
 This topic was first explored by Hoffmann and Izhboldin in the 1990s~\cite{Hoffmann,HoffmannIzhboldin,Izh-VPN}. 
 \item
 We give a complete characterization of virtual Pfister neighbours in all dimensions in terms of algebraic cycles on orthogonal Grassmannians.
  For this we introduce a new discrete invariant of quadratic forms $J(i,q)$.
  On the one hand $J(i,q)$ reflects the motivic decomposition of the orthogonal Grassmannian of isotropic $i$-dimensional subspaces of $q$,
  generalizing the $J$-invariant of $q$. On the other hand, $J(i,q)$
  can be viewed as a ``truncated'' version of Vishik's elementary discrete invariant~\cite{Vish-u-inv}. 
  For an even-dimensional form $q$ with $\dim q=2l$ and non-trivial discriminant 
  the invariant $J(l-1,q)$ is the conormed $J$-invariant of Geldhauser and the third author~\cite{GZ}.  
 \end{itemize}

The above results 
are obtained by fairly new methods. For the study of quadratic forms in $I^n$ we employ algebraic Morava K-theory, 
and for the question about Pfister neighbours the quotients of Chow groups are utilized.

\subsection{Main results}

The $J$-invariant of a quadratic form encodes the rationality of algebraic cycles 
on the maximal orthogonal Grassmannian associated with $q$, and determines its motivic decomposition.
Throughout the article, we use the notation of \cite{PSZ} for it,
so that $J(q)$ is a collection of numbers $(j_1, \ldots, j_r)$,
where $r=\lfloor\frac{\dim q+1}{4}\rfloor$ (see Section~\ref{sec:J-invariant}).

\subsubsection{$J$-invariant of quadratic forms from $I^{n}$}

Quadratic forms over $k$ are classified by the Witt ring $W(k)$, which, as a set,
can be identified with the isometry classes of anisotropic quadratic forms. 
It is naturally augmented with the fundamental ideal $I(k)$ of classes of even-dimensional forms,
and the $I(k)$-adic filtration on $W(k)$ is one of the central tools in the study of $W(k)$.
By the Arason--Pfister Hauptsatz this filtration is separated, and by the Milnor conjecture proved by Orlov--Vishik--Voevodsky~\cite{OVV}
its associated graded ring can be identified with the Milnor K-theory of $k$ modulo $2$.

Moreover, non-zero anisotropic quadratic forms from $I^n(k)$ of smallest possible dimension are similar to 
$n$-fold Pfister forms, i.e.\ they have dimension $2^n$.
A celebrated result of Karpenko shows 
that anisotropic forms from $I^n(k)$ of dimension strictly less than $2^{n+1}$ can only have dimension $2^{n+1}-2^{i+1}$ for some $i\in\{0,\ldots,n-1\}$
(see Section~\ref{sec:revisiting_holes}).
Furthermore, it is expected that there is a ``reasonable classification'' of such forms~\cite[Introduction, cf.~Conj.~1.2]{Scully_holes}. 
If these forms can be classified, so should their invariants,
and, in particular, the $J$-invariant. Recently, Harvey and Karpenko have determined the $J$-invariant 
of forms from $I^n(k)$ of dimension $2^n + 2^{n-1}$  and of ``generic'' forms of dimension less than $2^{n+1}$ \cite{HarvKarpHoles,HarvKarp}. 
We compute the $J$-invariant of all forms from $I^n(k)$ of dimension less than~$2^{n+1}$. 

\begin{Th}[for a more precise statement see Theorem~\ref{th:jinv-in}]\label{th:intro_J-inv}
Let $k$ be a field of characteristic $0$, and $q\in I^n(k)$ an anisotropic quadratic form of dimension less than $2^{n+1}$, where $n>1$. 

Then the $J$-invariant of $q$
is determined only by the dimension of $q$ and can be explicitly computed.
\end{Th}

Computation of the $J$-invariant yields the following application to the geometry of orthogonal Grassmannians.
The canonical dimension $\mathrm{cdim}\,X$ defined by Berhuy and Reichstein~\cite{BeRe} is the minimum of the dimension of the image of a rational map $X\dashrightarrow X$. A variant of their definition, the canonical $2$-dimension $\mathrm{cdim}_2X$ of a variety $X$, is the minimum of the dimensions of the closed subvarieties $Y$ of $X$ such that the scheme $Y_{k(X)}$ has a $0$-cycle of odd degree. 
For the maximal orthogonal Grassmannian~$\Gr(q)$ associated with a quadratic form~$q$, the canonical $2$-dimension $\mathrm{cdim}_2$
can be computed in terms of the $J$-invariant~\cite[Th.~90.3]{EKM}. Thus, using Theorem~\ref{th:jinv-in} one shows the following.

\begin{Cr}
Assume that $\char k=0$, $n>1$. For anisotropic $q\in I^n(k)$ of dimension $2^{n+1}-2^{i+1}$ for $i\in\{0,\ldots,n-1\}$ one has
$$
\mathrm{cdim}_2(\Gr(q))=(n-i-1)2^n+2^i-n+i.
$$
\end{Cr}

Quadratic forms from $I^n$ of dimension $2^{n+1}$ exhibit distinct behavior: different $J$-invariants are possible for anisotropic forms.
Nevertheless, the $J$-invariant of such forms turns out to control their isotropy.
This was expected by Vishik 20 years ago, although, this conjecture does not seem to appear in writing. 
\begin{Th}[Theorem~\ref{th:iso-j-inv}]
\label{th:intro-iso-j-inv}
Let $k$ be a field of characteristic $0$, and $q$ a quadratic form of dimension $2^{n+1}$ which belongs to $I^n(k)$ for $n>1$.
Then the $J$-invariant $J(q)=(j_1,\ldots,j_{2^{n-1}})$ (in the notation of \cite{PSZ}) detects the isotropy of this form. 
More precisely, $q$ is isotropic if and only if  $j_{2^{n-1}}=0$.
\end{Th}
The case $n=2$ is known and follows e.g.\ from \cite[Table of A.2]{QSZ}.

\subsubsection{Virtual Pfister neighbours}

Pfister quadratic forms are arguably the most well-understood forms: their isotropy is controlled by 
an element in the Milnor K-theory modulo $2$ (or the Galois cohomology with $\ZZ/2$-coefficients)
and the motivic decomposition is known, due to Rost. For this reason, it sometimes turns out to be beneficial
to reduce to this case: given a quadratic form $q$ over $k$, to find a field extension $E/k$
and an anisotropic Pfister form $\pi$ over $E$
such that $q_E$ is similar to $\pi$, or to a subform of $\pi$.

When no restrictions on the dimension of $\pi$ are imposed,
this can always be achieved for a purely transcendental field extension $E/k$, see \cite[Cr.~3]{VishKernels} and \cite[Th~1.1]{HoffmannIzhboldin}.
However, if one wants the dimensions of $q$ and $\pi$ to be as close as possible, 
the classification of such $q$ is, in general, open. 
If for $n\ge 1$ and $2^n<\dim q\le 2^{n+1}$ such a field extension $E/k$ and a $(n+1)$-fold Pfister form $\pi$
 exist, $q$ is called a virtual Pfister neighbour. If furthermore  $\dim q = 2^{n+1}$, 
 $q$ is called a virtual Pfister form.

A full description of virtual Pfister neighbours was obtained in dimension $2^{n}+1$
by Hoffmann~\cite[Th.~2]{Hoffmann-sep}, and in dimension $2^n+2$ by Izhboldin~\cite[Th.~5.8]{Izh-VPN}.
Partial results are also known for quadratic forms over fields of characteristic~2, as discussed in~\cite[8.C]{ScullyZhu}.

In the present paper we provide a characterization of virtual Pfister neighbours 
in terms of algebraic cycles on orthogonal Grassmannians. To explain this characterization let us start with the following partial case.

\begin{Th}[Corollary~\ref{cr:vpn-disc}]
\label{th:intro_vpn}
Let $k$ be a field with $\char k\neq2$, and $q$ a quadratic form of dimension $2^{n+1}$ or $2^{n+1}-1$. 
Let $J(p)=(j_1(p) ,\ldots,j_{2^{n-1}}(p))$ denote the $J$-invariant of a quadratic form $p$ of dimension $2^{n+1}$ or $2^{n+1}-1$ (in the notation of \cite{PSZ}).

\begin{enumerate}
    \item Assume $\dim q = 2^{n+1}$ 
    and $q$ has trivial discriminant, or that $\dim q =2^{n+1}-1$.\\
    Then $q$ is a virtual Pfister neighbour if and only if $j_{2^{n-1}}(q)=1$.
    
    \item Assume $\dim q =  2^{n+1}$ and $q$ has non-trivial discriminant  
    $\delta$, and let 
    $E=k(\sqrt{\delta})$.\\
    Then  $q$ is a virtual Pfister form if and only if $j_{2^{n-1}}(q_E)=1$.
\end{enumerate}
\end{Th}
Combining Theorems~\ref{th:intro-iso-j-inv} and \ref{th:intro_vpn}
we obtain the following.

\begin{Cr}[{Corollary~\ref{cr:vpn-in}}]
Assume that $\char k=0$, $n>1$. Then every anisotropic $q\in I^n(k)$ of dimension $2^{n+1}$ 
is a virtual $(n+1)$-fold Pfister form. 
\end{Cr}

A necessary condition for a quadratic form of dimension $2^{n+1}-2$ to be a virtual Pfister neighbour is
the non-triviality of its discriminant. 
In this situation, 
a version of the $J$-invariant $J_{K}(q)$ was recently introduced in~\cite{GZ},
where $K$ is the quadratic field extension splitting the discriminant.
This invariant has an advantage over the invariant $J(q_K)$ (as in the Vishik's original definition)~\cite[Rk.~8.18]{GZ},
which is not enough for the characterization of virtual Pfister neighbours of dimension $2^{n+1}-2$.

\begin{Th}[Corollary~\ref{cr:vpn-conormed}]
Let $k$ be a field with $\char k\neq2$, and let $q$ be a quadratic form of dimension $2^{n+1}-2$ with non-trivial discriminant 
$\delta$,
let 
$K=k(\sqrt{\delta})$.
Let $J_K(q)=(j_1,j_2,j_3,\ldots,j_{2^{n-1}+1})$ be the $J$-invariant of $q$, as introduced in~\cite{GZ}.
Then $q$ is a virtual Pfister neighbour  if and only if $j_{2^{n-1}+1}=1$.
\end{Th}

Finally, we introduce a discrete invariant $J(i,q)$ associated with a quadratic form $q$ (Definition~\ref{def:new-j-inv}),
called the $i$-th intermediate $J$-invariant of $q$. 
It encodes the occurrences of Tate twists of the upper motive in the motivic decomposition of the orthogonal Grassmannian $\OGr(i,q)$,
see Section~\ref{sec:shells}. 
When $i$ is maximal, $J(i,q)$ recovers the usual $J$-invariant. Moreover, $J(i,q)$ may also be viewed as a ``truncated'' version of Vishik's elementary discrete invariant. We use these invariants to obtain a complete characterization of virtual Pfister neighbours in arbitrary dimensions.

\begin{Th}[Theorem~\ref{th:vpn-new}]
Let $k$ be a field with $\char k\neq2$, and $q$ be a quadratic form over $k$ of dimension $2^{n}+i$ for $0< i\leq 2^{n}$. 
Let $J(i,q)$
denote 
the $i$-th intermediate $J$-invariant of $q$ 
introduced in Definition~\ref{def:new-j-inv}.

Then $q$ is a virtual Pfister neighbour if and only if 
$j_{2^n-1}=1$.
\end{Th}

\subsection*{Acknowledgments}

The authors are grateful to Nikita Geldhauser for introducing them to the problem solved in Theorem~\ref{th:iso-j-inv}
and to Stephen Scully for introducing the problem of characterizing virtual Pfister neighbours. 
The authors are thankful to Nikita Geldhauser, Nikita Karpenko, Stephen Scully, and Alexander Vishik for valuable feedback and helpful discussions.

This work originated while the first author was a Researcher in Residence at the Center for Advanced Studies, Ludwig-Maximilians-Universit\"at M\"unchen (CAS LMU) and the second author was a member of the CAS Research Group of Nikita Geldhauser. 
The first, the second, and the third
authors were supported by the Deutsche Forschungsgemeinschaft (DFG, German Research Foundation) --- Project numbers 593332097, 575300506, and 432236229, respectively.

\subsection*{AI disclosure}
AI tools were not used to develop any mathematical ideas, to obtain the results, or to write any part of this text.
However, we have used AI for language correction.

\setcounter{tocdepth}{1}
\tableofcontents

\section{Preliminaries}

In the present paper we work over a base field $k$ of characteristic not equal to $2$.
For part of our results we assume additionally $\char k=0$, which is stated at the beginning of corresponding sections. 
We denote by $\Smk$ the category of $k$-smooth quasi-projective varieties.

\subsection{Quadratic forms}

We refer the reader to~\cite{EKM,Lam} for basic facts from the theory of quadratic forms. All quadratic forms are assumed to be non-degenerate. 

For a quadratic form $q$ over $k$ we denote by $q_{\an}$ its anisotropic part and by $\iw(q)$ its Witt index. 
We denote by $\hyp$ the hyperbolic plane, so that $q\simeq q_\an\perp\hyp^{\perp\iw(q)}$. 
$W(k)$ denotes the Witt ring of quadratic forms over $k$,
and $I(k)$ its fundamental ideal. 

Following~\cite[Ch.~II, Sec.~2]{Lam}, we denote by $\mathrm d_\pm(q)$ the signed determinant of $q$, which we also call the discriminant 
when $\dim q$ is even. By a quadratic form with trivial discriminant 
we mean either an odd-dimensional quadratic form, 
or an even-dimensional quadratic form with trivial discriminant $\mathrm d_\pm(q)\in(k^\times)^2$. 
We denote by $C(q)$ the Clifford algebra of $q$~\cite[Ch.~V]{Lam}.

To a quadratic form $q$ one associates a sequence of field extensions $k=k_0\subseteq k_1\subseteq\ldots\subseteq k_h$ 
together with quadratic forms $q_i$ over $k_i$, defined  inductively as 
 $q_t:= (q_{k_{t}})_{\an}$ and $k_{t+1} := k_{t}(q_{t})$, called the \textsl{generic splitting tower} of $q$. Then the Witt indices $\mathfrak j_t=\iw((q_{k_{t}})_{\an})$ 
are called the (absolute) higher Witt indices of $q$. 
The set of these integers is called the \textsl{splitting pattern} of $q$~\cite[\S25]{EKM}.

For a quadratic form $q$ we usually denote by $Q$ the corresponding projective quadric, by $D=\dim Q$ its dimension, and $d=\lfloor\frac{D}{2}\rfloor$, i.e.\ $D=2d$ if $D$ is even and $D=2d+1$ if $D$ is odd. For even-dimensional $q$ with trivial discriminant, its (maximal) orthogonal Grassmannian of $(d+1)$-dimensional isotropic subspaces $\OGr(d+1,\,q)$ has two isomorphic connected components,
we denote the isomorphism class of one of these components by $\Gr=\Gr(q)$.

We say that a quadratic form $p$ is a \textsl{general Pfister form} if it is proportional to a Pfister form.

\subsection{Torsors and twisted forms}
Let $G$ be a smooth affine algebraic group over $k$. We identify the Galois cohomology set $\HH^1(k,\,G)$ with the set of isomorphism classes of $G$-torsors over $\mathrm{Spec}\,k$. 
For a $G$-torsor $E$, we denote by $\!\,_EG$ the corresponding twisted form of $G$.

Let $G$ be a split semisimple group. Then for each parabolic subgroup $P\leq G$ there exists a unique
$\!\,_EG$-homogeneous variety $X=E/P$ which is a twisted form of $G/P$~\cite[Sec.~1.1]{CherMer}.

Let $G=\mathrm{SO}_m$ denote a split special 
orthogonal group. Then we identify the set of $G$-torsors $\HH^1(k,\,G)$ with the set of isomorphism classes of quadratic
forms over $k$ with trivial discriminant. For the $G$-torsor $E$ over $\Spec k$ corresponding to the quadratic form $q$, one has $\!\,_EG\simeq\SO(q)$~\cite[(29.29)]{KMRT}.

\subsection{Oriented cohomology theories}

In the present paper we consider oriented cohomology theories $A$ on $\mathcal S\mathsf m_k$ in the sense of Levine--Morel~\cite{LevMor} 
with values in the category of commutative graded rings. 

The main examples in this paper are Chow groups $\CH$ modulo rational equivalence and their version with finite coefficients $\Ch:=\CH(-;\,\F p)$, 
Morava K-theories $\Kn$ with mod~$2$ coefficients~\cite{Sech,Sech2,SechSem,LPSS,LavPet,LPSS2,LS},
and quotients of Chow theory in the sense of~\cite[Ex.~4.1]{VishIso}, see also~\cite[Sec.~2]{LS}.
We refer the reader to~\cite{Ful,EKM} for the basics on Chow groups, and return to other theories in Sections~\ref{sec:rec-kn} and~\ref{sec:rec-quot}.

We occasionally use the notion of the coherent theory in the sense of~\cite[Def.~2.6]{GilleVishik}. The theories $\Ch$ and $\Kn$ are coherent~\cite[Cr.~2.13]{GilleVishik}.

\subsection{Categories of motives}
\label{sec:cat-of-motives}
For an oriented cohomology theory $A$ on $\Smk$ we consider the category $\CM_A(k)$ of $A$-motives of smooth projective varieties over $k$. 
The construction of this category is the same as for
Chow motives, with $A$ replacing $\CH$, and goes back to Grothendieck~\cite{Manin}, \cite[Ch.~XII]{EKM}. 

Recall that the monoidal structure $\otimes$ on $\CM_{\A}(k)$ is induced by the product of varieties over $k$. 
The motive functor will be denoted by  ${\MA{-}}\colon \SmProj_k \rarr \CM_{\A}(k)$. 
The motive of $\Spec k$ is denoted by $\un$ and the Tate twist of a motive $M$ by $M\sh1$.

For a coherent theory $A$ and 
a field extension $K/k$ 
there exists a restriction functor $\mathrm{res}_{K/k}\colon\CM_A(k)\rightarrow\CM_A(K)$ sending $\MA{X}$ to $\MA{X_K}$. For $M\in\CM_A(k)$ we also denote $\mathrm{res}_{K/k}(M)$ by $M_K$.

\begin{Lm}[Motivic Spreading-Out] 
\label{lm:rel-mot}
Let $A$ be a coherent theory, let $X$ be a smooth projective irreducible $k$-variety with the structure morphism $\pi_X\colon X\to \Spec k$,
and $M$, $N\in\CM_A(k)$ such that $M_{k(X)}\simeq N_{k(X)}$. Assume either that $A=\CH(-;\,\Lambda)$ for some coefficient ring $\Lambda$, or that $\mathrm{char}\,k=0$.
Then 
$
M\otimes \MA{X}\simeq N\otimes\MA{X}.
$
\end{Lm}

For the proof we consider the category $\CM_A(X)$ of $A$-motives over the base $X$, cf.~\cite[Sec.~1.3.2]{LS}, see also~\cite[Sec.~1]{DenMurre},~\cite[Sec.~2]{VishZai} for $\A=\CH$. There exist pullback functors $\CM_A(k)\xrightarrow{\pi_X^*} \CM_A(X)$, $\CM_A(X)\to \CM_A(k(X))$,
as well as a push-forward functor $\CM_A(X)\xrightarrow{(\pi_X)_*} \CM_A(k)$. Moreover, the projection formula holds:
if $M\in \CM_A(k)$, then $(\pi_X)_*(\pi_X^* M)\simeq M\otimes M_A(X)$.

\begin{proof}[{Proof of Lemma~\ref{lm:rel-mot}}]

By~\cite[Prop.~3.1]{VishZai} for $\A=\CH(-;\,\Lambda)$ and by~\cite[Prop.~3.3]{LS} in characteristic $0$, we conclude that 
$\pi_X^*M\simeq \pi_X^*N$ in $\CM_A(X)$.  Applying $(\pi_X)_*$ and the projection formula we get the claim.
\end{proof}

\subsection{Motives of projective homogeneous varieties}
\label{sec:split-motives}

We call the Tate twists $\un\sh i$ of the motive of $\un$ \textsl{Tate motives}, and we say that the motive $M$ 
is \textsl{split} if it is isomorphic to a direct sum of Tate motives, and \textsl{geometrically split} if $M_{\,\overline k}$ is split. 
For a geometrically split motive $M$, its rank $\rk M$ is the number of Tate summands in $M_{\,\overline k}$.

For motives $M$, $N$ the tensor product of morphisms defines a pairing
$$
\Hom_{\CM_A(k)}(M,\un\sh i)\otimes_{A(k)}\Hom_{\CM_A(k)}(N,\un\sh j)\rightarrow\Hom_{\CM_A(k)}(M\otimes N,\un\sh{i+j})
$$
which is an isomorphism if $M$ is a Tate motive, and, by additivity, if $M$ is split, see~\cite[Prop.~64.3]{EKM}.
In particular, for smooth projective varieties $X$, $Y$ such that the $A$-motive of $X$ is split, we refer to the induced isomorphism $A(X)\otimes_{A(k)} A(Y)\simeq A(X\times Y)$ as the K\"unneth formula.

\subsubsection{Rost nilpotence principle}

For a coherent oriented theory $\A$, and $M\in \CM_{\A}(k)$,  
we say that the \textsl{Rost nilpotence principle} holds for $M$ if for any finitely generated field extension $E/k$, the kernel of the restriction map 
 $$
 \mathrm{End}(M)\rarr \mathrm{End}(M_E)
 $$
consists of nilpotent elements.

The Rost nilpotence principle is proved for the Chow motives of projective quadrics by Rost~\cite{Rost}, see also~\cite{BrosnanRost}. It was generalized to the case of motivic summands of arbitrary projective homogeneous varieties for $\A= \CH$~\cite{BrosnanMot, CherGilMer} and for an arbitrary coherent theory $\A$ in~\cite{GilleVishik}.

\subsubsection{Krull--Schmidt principle}
For Chow groups with finite coefficients $\Ch$ and Morava K-theories $\Kn$, indecomposable motivic summands of projective homogeneous varieties have local endomorphism rings, see e.g.~\cite[Lm.~2.4]{Karp-upper}, \cite[Sec.~2.6]{LPSS}.
In particular, the motives of projective homogeneous varieties satisfy the Krull--Schmidt principle~\cite[Ch.~I, Th.~3.6]{Bass}, see also~\cite[Sec.~6]{CherMer}.

\subsubsection{Splitting fields and rational elements}

Let $G$ be a semisimple algebraic group. Let $X$ be a projective homogeneous variety under the action of $G$.  
The $A$-motive of $X$ splits over any field extension over which the group $G$ splits (in the sense of algebraic groups);
in particular, it is geometrically split.
By $\overline{X}$ we denote the variety $X_{\,\overline k}$. 
For a generically constant theory $\A$~\cite[Def.~4.4.1]{LevMor} and a splitting field $L$ of the group $G$, one has an isomorphism $\A(X_L)\simeq \A(\overline X)$. 
This isomorphism will be hidden in some formulas, although it should be clear from the context which splitting field $L$ is used.
By $\overline{\A}(X)$ we denote the image of the restriction homomorphism $\A(X) \rightarrow \A(\overline{X})$. 
We say that an element of $\A(\overline{X})$ is $k$-rational if it belongs to $\overline{\A}(X)$.

\subsubsection{Upper Chow motives}
\label{sec:upper-motives}

Let $X$ be a smooth projective irreducible variety. 
Pulling back a projector $p\in\Ch^{\dim X}(X\times X)$ to $k(X)\times X$ we get a zero cycle, 
and its degree $\mathrm{mult}(p)$ is called the multiplicity of $p$~\cite[\S75]{EKM}.
Following Karpenko~\cite[Def.~2.10]{Karp-upper}, 
we say that 
$p$ is \textsl{upper} if $\mathrm{mult}(p)=1$. In particular, the diagonal $\Delta_X$ is upper. We also say that the motivic summand $M$ of $X$ is upper, if it is defined by an upper projector. Equivalently, $M$ is an upper summand of $X$ if the summand $\Ch^0(M)$ of $\Ch^0(X)$ contains the identity element of the Chow ring of $X$~\cite[Lm.~2.8]{Karp-upper}.

\begin{Lm}
\label{lm:details}
    Let $X$ be a geometrically split smooth projective variety, such that its $\Ch$-motive satisfies the Rost nilpotence principle,
    and let $\pi$, $\rho\in\Ch^{\dim X}(X\times X)$ be indecomposable projectors. 
    If $\pi_*\Ch(X)\cap\rho_*\Ch(X)\neq0$, then the corresponding motivic summands $(\MCh{X},\,\pi)$ and $(\MCh{X},\,\rho)$ are isomorphic.
\end{Lm}
\begin{proof}
Let $r\in \pi_*\Ch(X)\cap\rho_*\Ch(X)\setminus0$, i.e., $\pi_*(r)=\rho_*(r)=r\neq0$. Then $f:=(\pi\circ\rho)^n$ is a projector for some $n\in\NN$ by~\cite[Cr.~2.2]{Karp-upper}. Since $f_*(r)=r\neq 0$, the projector $f$ is non-zero.
Since $\rho$ is a projector, $f\circ \rho = f$, and therefore $\rho\circ f$ is also a projector, non-zero by the same reasoning as above.
We thus get that $\rho\circ f$ is a non-trivial idempotent endomorphism of $(\MCh{X},\,\rho)$
and since the latter motive is indecomposable,
we must have $\rho\circ f = \rho$.  Similarly, $f\circ\pi=\pi$.
These equations imply that $\pi\circ f$ and $\rho\circ\pi$ define mutually inverse isomorphisms between $(\MCh{X},\,\pi)$ and $(\MCh{X},\,\rho)$.
\end{proof}

In particular, Lemma~\ref{lm:details} implies that if $X$ is a geometrically split smooth projective irreducible variety, and its Chow motive satisfies the Rost nilpotence principle, then the \textsl{indecomposable} upper summand of $\MCh X$ is unique up to isomorphism. We denote it by $U_{\Ch}(X)$ and call it \textsl{the} upper motive of $X$ (cf. also~\cite[Rk.~2.13]{Karp-upper}). If additionally $X$ is geometrically connected,  $U_{\Ch}(X)$ can be characterized by the property $\un\sh0\xhookrightarrow{\oplus}\overline{U_{\Ch}(X)}$~\cite[Lm.~2.12]{Karp-upper}.

\begin{Prop}[{\cite[Cr.~2.15]{Karp-upper}}]
\label{prop:upper-iso}
Let $X$ and $Y$ be irreducible geometrically split smooth projective varieties such that their Chow motives satisfy the Rost 
nilpotence principle. Then the upper motives $U_{\Ch}(X)$ and $U_{\Ch}(Y)$  are isomorphic if and only if $X_{k(Y)}$ and $Y_{k(X)}$ have $0$-cycles of degree $1$ modulo $p$.
\end{Prop}

\subsection{$J$-invariant}\label{sec:J-invariant}

The $J$-invariant was first introduced for quadratic forms by Vishik in~\cite{Vish-grass}. 
In \cite{PSZ}, Petrov, Geldhauser, and Zainoulline generalized the notion of the $J$-invariant to any semisimple algebraic group $G$ of inner type.

\subsubsection{$J$-invariant of quadratic forms}

For a quadratic form $q$ with trivial discriminant of dimension $m$, 
let $\Gr$ denote the connected component of its maximal orthogonal Grassmannian. 
The structure of the Chow ring of this variety over a splitting field of $q$ is computed in~\cite[Prop.~3.1]{Vish-grass}, see also~\cite[Prop.~86.16]{EKM}:
$$
\Cht{\overline{\Gr}}\simeq
\mathbb F_2[e_1,e_3,\ldots,e_{2r-1}]/(e_{2i-1}^{2^{k_i}}),
$$
for $r=\lfloor\frac{m+1}{4}\rfloor$, $k_i=\lfloor\mathrm{log}_2(\frac{m-1}{2i-1})\rfloor$.  

\begin{Def}[{\cite[Def.~4.6, Ex.~4.8]{PSZ}}]
\label{def:j-inv}
We define $j_i$ as the smallest non-negative integer such that $e_{2i-1}^{2^{j_i}}$ is rational for $i\in\{1, \dots, r\}$. 
The $r$-tuple of integers $(j_1, \dots, j_r)$ is called the {\it $J$-invariant of $q$} and is denoted by $J(q)$. 
\end{Def}

\subsubsection{$J$-invariant of algebraic groups}

Let $G$ be a semisimple algebraic group of inner type. A projective homogeneous $G$-variety $X$ is called {\it generically split} if the group $G$ splits over the generic point of $X$. 
For a quadratic form $q$ with the trivial discriminant and $G=\SO(q)$ the connected component $\Gr$ of the maximal orthogonal Grassmannian of $q$ is 
generically split. 

In~\cite{PSZ} 
the notion of the $J$-invariant of the group $G$ is introduced. In the case $G=\SO(q)$ for the quadratic form $q$ with the trivial discriminant, it recovers Definition~\ref{def:j-inv}. 
In general, the $J$-invariant of $G$ (for the prime $p$) is the sequence of integers $(j_1,\ldots,j_r)$, and it admits the following motivic interpretation.

For a finite dimensional graded $\F p$-algebra $A=\bigoplus_{i\in\ZZ} A^i$ we denote $P(A,t)=\sum_{i\in\ZZ}(\dim_{\F p} A^i)t^i\in\ZZ[t ]$ its Poincar\'e polynomial.

\begin{Prop}[{\cite[Th.~5.13]{PSZ}}] 
\label{gen-split}
Let $X$ be a generically split $G$-variety.  Then the $\Ch$-motive of $X$ 
decomposes as a direct sum 
\begin{equation}
\label{M(X)}
M(X)\simeq \bigoplus_{i\in\mathcal I} {U}_{\Ch}(X)\sh i
\end{equation}
\noindent of twisted copies of 
the upper $\Ch$-motive ${U}_{\Ch}(X)$ of $X$ 
for some finite multiset of non-negative integers $\mathcal I$. 

Moreover, the 
Poincar\'e polynomial of $\Cht{{U}_{\Ch}(X)_{\,\overline k}}$ 
can be computed via the $J$-invariant of $G$ modulo $p$. 
In particular, for $G=\mathrm{SO}(q)$ and $p=2$ we have
\begin{equation}
\label{formula}
P(\Cht{{U}_{\Ch}(X)_{\,\overline k}}, t) = \prod\limits_{i=1}^{r} \frac{t^{d_i2^{j_i}}-1}{t^{d_i}-1}\, ,
\end{equation}
\noindent where $J(q)=(j_1, \dots, j_r)$ and $d_i:=2i-1$ 
for $i\in\{1, \dots, r\}$. 
\end{Prop}

\subsubsection{Three ways to encode the $J$-invariant}
\label{sec:3J}

Several equivalent ways to encode the $J$-invariant of quadratic forms coexist in the literature, including the original definition of Vishik~\cite{Vish-grass}, the ``dual'' one of~\cite{EKM}, and the version introduced in~\cite{PSZ}, which we adopt throughout the present paper. Since many of the results to which we shall refer are stated in these different conventions, we recall below the dictionary 
relating these descriptions of the $J$-invariant.

As above, let $q$ be a quadratic form of dimension $m$ with trivial discriminant, let $l=\lfloor\frac{m-1}{2}\rfloor$, 
and let $\Gr$ denote a connected component of its maximal orthogonal Grassmannian. 
In~\cite[Def.~5.11]{Vish-grass}, Vishik denotes additionally 
$$
e_{2^t(2i-1)}:=e_{2i-1}^{2^t}\in\Cht{\overline{\Gr}}.
$$
For odd $m$, he defines the $J$-invariant as the subset of $\{1,\ldots,l\}$ 
consisting of those $i$ for which $e_i$ is rational. 
For even $m$, he defines the $J$-invariant as the subset of $\{0,1,\ldots,l\}$ consisting of $0$ and those $i$ for which $e_i$ is rational. 
If $(j_1,\ldots,j_r)$ is the $J$-invariant of $q$ of Definition~\ref{def:j-inv}, then Vishik's $J$-invariant is either the set
$$
\bigcup_{i=1}^r\{2^t(2i-1)\mid j_i\leq t< k_i\}
$$
or the union of this set with $0$ depending on the parity of $\dim q$~\cite[Ex.~4.8]{PSZ}. 
\begin{Rk}
For even-dimensional quadrics the value $0$ is included in Vishik's definition of the $J$-invariant in order to control the triviality of the discriminant. In the present paper we will not use Vishik's $J$-invariant for quadratic forms with non-trivial discriminant.
\end{Rk}

Dually, in~\cite[\S88]{EKM} the $J$-invariant of $q$ is defined as the set of those $i\in\{1,\ldots,l\}$ for which $e_i$ is \textsl{not} rational. If $(j_1,\ldots,j_r)$ is the $J$-invariant of $q$ of Definition~\ref{def:j-inv}, then the $J$-invariant of~\cite{EKM} is the set
$$
\bigcup_{i=1}^r\{2^t(2i-1)\mid 0\leq t< j_i\}.
$$ 

\subsection{$J$-invariant of quadratic forms from $I^n(k)$}

The following result is well-known, e.g.~\cite[Ex.~4.1]{HarvKarp} or~\cite[Prop.~3.2.31]{SmirVish}. 

\begin{Prop}
\label{prop:in-equiv-j}
For a quadratic form $q\in I^2(k)$, $n\geq2$ the following are equivalent:
\begin{enumerate}
    \item 
    $q\in I^{n}(k)$,
    \item 
    $e_{2j-1}$ is rational for all $j<2^{n-2}$.
\end{enumerate}
\end{Prop}

The following result follows from~\cite[Lm.~5.1]{HarvKarp}. 
For the sake of completeness we provide its proof.

\begin{Lm}
\label{lm:holes-j-inv}
Let $q\in I^n(k)$ of dimension $m\leq 2^{n+1}$ for $n\geq2$, 
and denote by $J(q)=(j_1,\ldots,j_r)$ its $J$-invariant. Then $j_t=0$ for all $t$ except possibly the following cases:
\begin{enumerate}
    \item 
    $t=2^{n-1}-2^{i-1}$ for some $i\in\{1,\ldots,n-1\}$; 
    \item 
    $t=2^{n-1}$.
\end{enumerate}
\end{Lm}

\begin{proof}
Recall that $j_t=0$ if and only if $e_{2t-1}\in\oCht{\Gr}$. 
In particular, $j_t=0$ for $t<2^{n-2}$ 
by Proposition~\ref{prop:in-equiv-j}. 
Applying the Steenrod operations $S^i$ to these rational elements we will show that 
all $e_{2t-1}$ are rational except in the cases described in (1) and (2). 
The action of the Steenrod operations $S^i$ on 
$\Cht{\overline\Gr}$ 
is computed in~\cite[Th.~4.1]{Vish-grass}, see also~\cite[\S89]{EKM}.

Let $2t-1$ be an odd integer between $2^n-2^i+1$ and $2^n-2^{i-1}-3$ for some $i\in\{3,\ldots,n-1\}$ and write it as $2t-1=2^n-2^i+2j+1$ for $j\in\{0,\ldots,2^{i-2}-2\}$. 
Then 
$$
\binom{2^{n-1}-2^{i-1}+2j+1}{2^{n-1}-2^{i-1}}
\equiv 1\mod 2
$$
by Lucas's theorem and 
$$
e_{2t-1}=S^{2^{n-1}-2^{i-1}}(e_{2^{n-1}-2^{i-1}+2j+1})
$$
by~\cite[Th.~4.1]{Vish-grass}, in particular, $e_{2t-1}$ is rational. 
\end{proof}

\subsection{Elementary discrete invariant}
\label{sec:prelim-EDI}

In~\cite{Vish-u-inv}, Vishik introduced another numerical invariant of quadratic forms that refines both the Witt index of a quadratic form
and its $J$-invariant: the elementary discrete invariant (EDI). 

Let $q$ be a quadratic form with trivial discriminant of dimension $D+2$, and $d=\lfloor\frac{D}{2}\rfloor$.
Let $\OGr(t_1,\ldots,t_r,\,q)$ denote the variety of isotropic flags of type $(t_1,\ldots, t_r)$;
in particular, $\OGr(1,\,q)=Q$ is a projective quadric. For the natural projections 
$$
\OGr(t+1,\,q)\xleftarrow{f}\OGr(1,t+1,\,q)\xrightarrow{g}Q
$$
define $Z_j^{\boxed{t-d}}:=(f_*\circ g^*)(l_{D-t-j})\in\CH^j(\overline{\OGr(t+1,\,q)})$ for $D-d-t\leq j\leq D-t$. 

Similarly, define $W_j^{\boxed{t-d}}:=(f_*\circ g^*)(h^{t+j})\in\CH^j(\overline{\OGr(t+1,\,q)})$ for $0\leq j\leq d-t+1$, and let $z_j^{\boxed{t-d}}$, $w_j^{\boxed{t-d}}$ denote the images of these elements in $\Ch(\overline{\OGr(t+1,\,q)})$, see~\cite[Sec.~2]{Vish-u-inv} for more details.

The ring $\CH(\overline{\OGr(t+1,\,q)})$ is generated by these elements $Z_j^{\boxed{t-d}}$ and $W_j^{\boxed{t-d}}$~\cite[Prop.~2.11]{Vish-u-inv}. Note also that the elements $W_j^{\boxed{t-d}}$ are rational.

Then $\mathrm{EDI}(Q,t)$ is defined as the set of integers $j$ between $D-d-t$ and $D-t$ such that $z_j^{\boxed{t-d}}\in\oCht{\OGr(t+1,\,q)}$, and the \textsl{elementary discrete invariant} $\mathrm{EDI}(Q)$ is defined as a collection of $\mathrm{EDI}(Q,t)$ for $0\leq t\leq d$~\cite[Def.~2.3]{Vish-u-inv}.

By definition, $z_j^{\boxed{-d}}=l_{D-j}\in\Cht{\overline Q}$, and $\mathrm{EDI}(Q,0)$ 
consists of those integers $j$ between $D-d$ and $D$ such that $D-j<\iw(q)$, i.e.\ $\mathrm{EDI}(Q,0)$ is determined and determines $\iw(q)$.
On the other hand, the elements $z_j^{\boxed{0}}$ for $j=2^s(2i-1)$ coincide with the elements $e_{2i-1}^{2^s}$ in $\Cht{\overline \Gr}$ of Definition~\ref{def:j-inv}, see~\cite[(86.5)]{EKM}. In the even-dimensional case, the element $z_0^{\boxed{0}}$ coincides with the identity element of $\Cht{\overline \Gr}$~\cite[(86.4)]{EKM}, in particular, it is always rational (as we consider here only $q$ with trivial discriminant). 
In other words, $\mathrm{EDI}(Q,d)$ carries the same information as the $J$-invariant of $q$ (cf. Section~\ref{sec:3J}).

\section{Recollection on Morava K-theory}
\label{sec:rec-kn}

\subsection{Morava K-theory}

In this section we assume $\mathrm{char}\,k=0$. 
Algebraic Morava K-theory is a free theory in the sense of Levine-Morel~\cite[Rk~2.4.14]{LevMor},
i.e.\ it is determined by its formal group law and is universal with respect to it. 
We briefly recall its construction in this setting.

Let $n\ge 1$, and let $F_n$ be a formal group law over the graded ring $\Z{2}[v_n^{\pm 1}]$, $\deg v_n=1-2^n$,
with the logarithm $\sum_{i\ge 0} 2^{-i} v_n^{\frac{2^{ni}-1}{2^n-1}} t^{2^{ni}}$,
and let $\phi_n\colon \LL\to \Z{2}[v_n, v_n^{-1}]$ be the corresponding map of graded rings from the Lazard ring~$\LL$.

\begin{Def}\label{def:morava}
    One defines an $n$-th algebraic Morava K-theory modulo 2 as
    \[
    \Kn^* = \Omega^*\otimes_{\LL} \F{2}[v_n^{\pm1}],
    \]
    where $\Omega^*$ is the algebraic cobordism of Levine--Morel,
    and the map $\LL \to \F{2}[v_n^{\pm1}]$ is $\phi_n \bmod 2$. 
\end{Def}

We refer the reader to \cite[Sec.~4.6]{SechSem}, \cite[Sec.~1.2.7]{LS} for more details on this construction,
and to \cite[App.~A]{Sech2} for the relation of this construction to the one in topology.

The map $\phi_n$ actually factors through $\Z{2}[v_n]$, and hence $\phi_n \bmod 2$ factors through $\F{2}[v_n]$.
It is sometimes convenient to consider the ``connected'' version of Morava K-theory 
$\CKn^*=\Omega^*\otimes_{\LL} \F{2}[v_n]$ defined using this factorization, so that $\Kn^*=\CKn^*[v_n^{-1}]$.

\subsection{Specialization of motives from $\Ch$ to $\Kn$ (cf.\ \cite[Sec.~1.3.3]{LS})}
\label{sec:kn-specialization}

A morphism $A\rightarrow B$ of oriented cohomology theories on $\Smk$~\cite[Def.~1.1.2]{LevMor}
 induces a functor between the categories of motives $\CM_A(k)\rightarrow\CM_B(k)$.
It is proved in~\cite[Cr.~2.8]{VishYag} that for the canonical morphism of theories $\Omega\rightarrow\CH$, the induced functor
 $\Phi\colon \CM_\Omega(k)\rightarrow\CM_{\CH}(k)$
on the motivic categories induces a $1$-to-$1$ correspondence between the isomorphic classes of objects. 
The same reasoning applies to the morphisms of theories $\Omega/2\rightarrow\Ch$ and $\CKn\rightarrow\Ch$.

For a $\CH$-motive $M$, we denote by $M_\Omega$ a motive such that $\Phi(M_{\Omega})$ is isomorphic to $M$;
the isomorphism class of $M_\Omega$ is uniquely determined by the explanations above.
For an oriented cohomology theory $A$, we denote by $M_A$ the image of $M_\Omega$ in the category of $A$-motives. 
We call $M_A$ the $A$-specialization of the $\CH$-motive $M$.

If $2=0\in A(k)$, e.g.\ $A=\Kn$, one similarly defines the $A$-specialization of $\Ch$-motives.

\subsection{$\Kn$-kernel summand of quadric}
\label{sec:kn-mot-q}

For a projective quadric $Q$ of dimension $D$, $n>1$, let $h\in\Knt{\overline Q}$ denote the class of the hyperplane section. Then the projectors $\pi_i:=v_n^{-1}h^i\times h^{D-2^n+1-i}\in \oKnt{Q\times Q}$ for $0\leq i\leq D-2^n+1$ are mutually orthogonal \cite[Prop.~7.1]{LPSS}, and determine a canonical decomposition of the $\Kn$-motive of $Q$ as a sum of $\max(D-2^n+2,0)$ Tate motives and a complementary summand $\Mker{Q}$ which we call the \textsl{kernel summand} of $\MKn{Q}$, see~\cite[Sec.~1.5.3]{LS}. If $D\ge 2^n-1$, then the rank of $\Mker{Q}$ equals $2^n$ for $D$ even and $2^n-1$ for $D$ odd.

For an oriented cohomology theory $A$ and $\wt q:=q\perp\hyp$, the $A$-motive of the corresponding projective quadric $\wt Q$ decomposes as
$$
\MA{\wt Q}\simeq\un\oplus \MA{Q}\sh1\oplus \un\sh{\dim\wt Q},
$$
where the case $A=\CH$ is due to Rost~\cite[Prop.~2]{Rost}, and the case of arbitrary $A$ follows by specialization, Section~\ref{sec:kn-specialization}. 
In particular, if $A=\Kn$, $\wt q:=q\perp\hyp^{\perp i}$  and $\dim q\geq 2^n$, then $\Mker{\wt Q}\simeq\Mker{Q}\sh{i}$.

\subsection{Reduction to the $\Kn$-kernel forms}
\label{sec:red-kn-ker}

Let $Q$ be a projective quadric of dimension at least $2^{n+1} - 1$. 
It is shown in \cite[Ex.~3.17]{LS} that for every $X\in\Smk$ 
the canonical map $\oKn(X)\xrarr{\sim}\oKn(X_{k(Q)})$ is an isomorphism.
This allows one to control motivic decompositions over such field extensions, as explained in~[loc.cit., Sec.~3], which we quickly recall.

Let $\mathcal C$, $\mathcal D$ be additive categories, and $S$ be a class of objects in $\mathcal C$.
We say that an additive functor $F\colon\mathcal C\rightarrow\mathcal D$ 
reflects motivic decompositions of objects in $S$ [loc.cit., Def.~3.1] 
if 
\begin{enumerate}
    \item the image of an indecomposable object from $S$ remains indecomposable in $\mathcal D$; 
    \item the images of non-isomorphic objects from $S$ remain non-isomorphic in $\mathcal D$.
\end{enumerate}
Then, for $Q$ as above, $\mathrm{res}_{k(Q)/k}\colon \CM_{\Kn}(k) \rightarrow \CM_{\Kn}(k(Q))$ reflects motivic decompositions of projective homogeneous varieties~[loc.cit., Ex.~3.25]. 
For example, if one determines a direct summand $\wt{N}$ of the motive $\MKn{X_K}$ for a projective homogeneous variety $X/k$,
then there exists a direct summand $N$ of $\MKn{X}$, unique up to an isomorphism, such that $N_K\simeq N$. 

One can apply this principle iteratively, which motivates the following definitions.
Let $K$ be the first field extension of $k$ from the generic splitting tower of $q$
for which $\dim (q_K)_{\an}\le 2^{n+1}$. Then 
the $\Kn$-motivic decompositions are reflected by the base change from $k$
to $K$.  
We call $(q_K)_{\an}$ the $\Kn$-\textsl{kernel form} of $q$~[loc.cit., Def.~4.2].

\subsection{$\Kn$-isotropy of quadrics of small dimension}

It is a well-known corollary of the Springer theorem that a quadratic form $q$ is isotropic
if and only if the class of a rational point $l_0$ lies in $\oCH(Q)$.
As explained in the previous section, $\oKn$ does not change over function fields of high-dimensional quadrics,
so this statement is not true if one replaces $\oCH$ with $\oKn$. Nevertheless,
it was shown in~\cite[Prop.~4.6]{LS} that the statement does hold if $\dim Q\le 2^{n+1}-2$.
This permits one to compute $\oKn$ of the quadric.

\begin{Lm}
\label{lm:oKn-ker=0}
For an anisotropic quadratic form $q$ of dimension $2^n\leq\dim q=2d+2\leq 2^{n+1}$, $n>1$, one has
$$
\rk\oKnt{\Mker{Q}}=2^{n}-d-1.
$$
\end{Lm}
\begin{proof}
Recall that $\MKn{Q}\simeq\Mker{Q}\oplus\bigoplus_{j\in\mathcal J}\un\sh j$, where $|\mathcal J|=(2d+2)-2^n$. Then 
the rank of $\oKnt{Q}$ over $\F2[v_n^{\pm1}]$ equals 
$$
(2d+2)-2^n+\rk\oKnt{\Mker{Q}}.
$$
However, $\Knt{\overline Q}$ is a free $\F2[v_n^{\pm1}]$-module with basis $l_i$, $h^i$ for $0\leq i\leq d$, and the subalgebra of $\Knt{\overline Q}$ generated by $h$ coincides with the submodule generated by $h^i$ for $0\leq i\leq d$, since $h^{d+1}=0$~\cite[Prop.~4.3]{LPSS}. In particular, this subalgebra has rank $d+1$. 

It remains to prove that $\oKnt{Q}$ coincides with this subalgebra. Indeed, if a certain $\F2[v_n^{\pm1}]$-linear combination of $l_i$ and $h^i$ is rational, where at least one of the $l_i$ has a non-zero coefficient, then, multiplying this linear combination by an appropriate power of $h$ and subtracting all $h^i$, we conclude that $l_0$ is rational in $\Knt{\overline Q}$, and therefore $q$ is isotropic by~\cite[Prop.~4.6]{LS}.
\end{proof}

\subsection{Morava $J$-invariant}
\label{sec:kn-j-inv}

The notion of the $J$-invariant was generalized in~\cite{PShopf},
where $\Ch$ is replaced by an oriented cohomology theory~$\A$
in the sense of Levine--Morel~\cite{LevMor} 
satisfying some additional axioms. 
In particular, one can take $\A=\Kn$, $\A=\CKn$, or $\A=\Ch$. 
We sketch this construction in these cases below.

For a $k$-smooth irreducible variety $X$ and the inclusion of the generic point $\eta\colon\mathrm{Spec}\,k(X)\rightarrow X$, consider 
$$
\A(X)\xrightarrow{\eta^*}\A(k(X))\simeq \A^*(k)
$$ 
(cf.~\cite[p.~123]{LevMor}, \cite[Sec.~2.14]{GilleVishik}). The ring $\A(X)$ is augmented by this map, and we will denote the augmentation ideal by $\tau^1\A(X)$.

Let $q$ be a quadratic form over $k$ of dimension $m$ with trivial discriminant, 
and let $E$ be the corresponding $\mathrm{SO}_m$-torsor over $\mathrm{Spec}\,k$.
Recall that the isomorphism $\At{\overline E}\simeq\At{\mathrm{SO}_m}$ does not depend on the choice of isomorphism $\overline E\simeq \mathrm{SO}_m$~\cite[Sec.~4]{PShopf}. Following~\cite[Lm.~4.5, Def.~4.6]{PShopf} we define $J_{\A}(E)\subseteq \At{\mathrm{SO}_m}$ as the ideal generated by the image of the map
$$
\tau^1\At{E}\xrightarrow{\mathrm{res}}\At{\overline E}\simeq\At{\mathrm{SO}_m}, 
$$
and 
$$
H_{\A}(q)=H_{\A}(E)=\At{\mathrm{SO}_m}/J_{\A}(E).
$$
This quotient $H_{\A}(q)$ admits a Hopf algebra structure induced from that of $\At{\mathrm{SO}_m}$~\cite[Lm.~4.5]{PShopf}.

In the case $\A=\Ch$, one has 
\begin{equation}
\label{eq:H_Ch-notation}
H_{\Ch}(q)=\Cht{\Gr}/(e_{2i-1}^{2^{j_i}}),
\end{equation}
where $(j_1,\ldots,j_r)$ is the $J$-invariant of $q$ as defined in Definition~\ref{def:j-inv}, see~\cite[Rk.~4.8]{PShopf}.

In the case $\A=\Kn$, $H_{\Kn}(q)$ is called the \textsl{Morava $J$-invariant}, 
and it is proved in~\cite[Cor.~5.2]{LPSS2} that $H_{\Kn}(q)$ is determined by an appropriate ``truncation'' of the $J$-invariant of $q$. 
We will only need the following corollary of this result. 

\begin{Prop}[\cite{LPSS2}]
\label{prop:jch=jkn}
Let $q$ be a quadratic form of dimension at most $2^{n+1}$ with trivial discriminant and $J$-invariant $(j_1,\ldots,j_r)$. Then $H_{\Kn}(q)$ is (non-canonically) isomorphic to $H_{\Ch}(q)[v_n^{\pm1}]$ as an algebra. In particular, 
$$
\rk_{\F2[v_n^{\pm1}]} H_{\Kn}(q)=\dim_{\F2}H_{\Ch}(q)=2^{j_1}\cdot\ldots\cdot 2^{j_r}.
$$
\end{Prop}

Note that the co-algebra structure of $H_{\Kn}(q)$ may differ from that of $H_{\Ch}(q)$ even in the case $\dim q\leq 2^{n+1}$, see~\cite[Th.~4.1]{LPSS2}.

\subsection{Comodule structure on cohomology of twisted forms}\label{sec:comodule_prelim}

Under the assumptions of the previous section, we recall the construction of the \textsl{realization functor} on the category of $\A$-motives of $E$-twisted forms of projective homogeneous $\mathrm{SO}_m$-varieties, which takes values in  $H_{\A}(E)$-comodules, following \cite{PShopf}.

First, one defines  the coaction of the Hopf algebra $\At{\mathrm{SO}_m}$ on $\At{X}$ 
for a projective $\mathrm{SO}_m$-homogeneous variety $X$. For this, one needs 
the canonical Künneth isomorphism between $\A(\SO_m\times X)$ and $\A(\SO_m)\otimes_{\A(k)} \A(X)$ (\cite[Lm.~4.3]{PShopf}),
and the pullback map 
along the action morphism $\SO_m\times X\to X$.

Second, for any $\SO_m$-torsor $E$ over $\mathrm{Spec}\,k$, 
composing the above coaction with the projection map from $\At{\mathrm{SO}_m}$ to $H_{\A}(E)$, we get the $H_{\A}(E)$-comodule structure on $\At{X}$:
$$
\rho\colon\At{X}\rightarrow \At{\mathrm{SO}_m}\otimes_{\A(k)} \At{X}\rightarrow H_{\A}(E)\otimes_{\A(k)} \A(X),
$$
see~\cite[Def.~4.10]{PShopf} for more details.

Finally, let $\!\,_EX$ be the $E$-twisted form of $X$,
then $\At{\overline{\!\,_EX}}$ has the structure of a $H_{\A}(E)$-comodule.

In~\cite[Th.~4.14]{PShopf} it is proved that this construction is functorial,
i.e.\ given the $E$-twisted forms of the projective $\mathrm{SO}_m$-homogeneous varieties $X$, $Y$ and
 a correspondence  $\alpha\in\At{\!\,_EX\times\!\,_EY}$,
its realization 
$$
\overline\alpha_*:=(\mathrm{pr}_{\,\overline{\!\,_EY}})_*\circ\mathrm{mult}_{\overline\alpha}\circ(\mathrm{pr}_{\,\overline{\!\,_EX}})^*\colon
\At{\overline{\!\,_EX}}\rightarrow \At{\overline{\!\,_EY}}
$$
is a morphism of $H_{\A}(E)$-comodules.
As mentioned in \cite[Rk.~4.15]{PShopf}, we thus obtain a realization functor
from the direct summands of the $\A$-motives of the $E$-twisted forms of projective homogeneous $\mathrm{SO}_m$-varieties
to comodules.
Moreover, this functor  sends the tensor product of motives 
to the tensor product of comodules.

For the computations involving comodules in the next section we need the following fact.
\begin{Lm}[{\cite[Lm.~4.12]{PShopf}}]
\label{lm:rat-coinv}
For a projective $\mathrm{SO}_m$-homogeneous variety $X$, and $\,_EX$ an $E$-twisted form of $X$, let $\alpha\in\oAt{\!\,_EX}\subseteq \At{\overline{\!\,_EX}}$.

Then
$
\rho(\alpha) = 1\otimes \alpha \in H_{\A}(E)\otimes_{\A(k)}\At{X}.
$
\end{Lm}
An element $\alpha$ in a $ H_{\A}(E)$-comodule $\At{\overline{\!\,_EX}}$ that satisfies the formula $\rho(\alpha) = 1\otimes \alpha$, as in the above lemma,
is called~\textsl{coinvariant}.

\subsection{$\Kn$-motives of maximal orthogonal Grassmannians}
\label{sec:kn-ogr}

Let $q$ be a quadratic form with trivial discriminant, 
$Q$ the corresponding projective quadric of dimension $D$, $d=\left\lfloor\frac{D}{2}\right\rfloor$ 
and let $\Gr$ denote the connected component of the (maximal) orthogonal Grassmannian of $(d+1)$-dimensional isotropic subspaces $\OGr(d+1,\,q)$. 
The Chow motive of $\Gr$ decomposes as a direct sum of the Tate twists of its upper motive (Proposition~\ref{gen-split}).
We now describe the decomposition of the $\Kn$-motive of $\Gr$, first established in~\cite{LPSS2}.

\begin{Th}\label{th:j-summand} 
In the notation above, there exists a direct summand $R$ of $\MKn{\Gr}$ that satisfies the following properties:
\begin{enumerate}
    \item for some multiset of integers  $\mathcal I$ one has $\MKn{\Gr}\simeq\oplus_{i\in \mathcal I}R\sh i$,

    \item for $K$ the first field extension of $k$ from the generic splitting tower of $q$
with the property $\dim (q_K)_{\an}\le 2^{n+1}$, the motive $R_K$ is isomorphic 
to the specialization of  the upper Chow motive of $\Gr_K$,

    \item the comodule realization of $R$ is isomorphic to $H_{\Kn}(q)$ as $H_{\Kn}(q)$-comodule over itself.
\end{enumerate}
Let $(j_1,\ldots,j_r)$ be the $J$-invariant of $q$ of Definition~\ref{def:j-inv}.

\begin{enumerate}[start=4]
    \item 
        If $D<2^{n+1}-2$ or $D\geq2^{n+1}-2$ and $j_{2^{n-1}}=0$, i.e.\ $e_{2^n-1}\in\oCht{\Gr}$, then $R$ is indecomposable.
    \item 
        If $D\geq2^{n+1}-2$ and $j_{2^{n-1}}>0$, i.e.\ $e_{2^n-1}\not\in\oCht{\Gr}$, then $R$ decomposes as a sum of two indecomposable motives of the same rank.
\end{enumerate}
\end{Th}
The existence of the decomposition as in (1) with the summand $R$ satisfying (3) 
was proved by Geldhauser--Petrov in~{\cite[Th.~5.7]{PShopf}}. Thus, the decomposition of $R$
is determined by the decomposition of the comodule $H_{\Kn}(q)$,
which allows one to prove (4) and (5), see~\cite[Th.~6.1,~6.2]{LPSS2}.
However the property~(2) is not straightforward in this approach.
Instead, we take (2) as the definition of $R$ and then derive the remaining properties, as we explain below.

Let $K$ be the field extension of $k$ as in (2),
and recall that the $\Kn$-motivic decompositions are reflected by the base change from $k$
to $K$ (Section~\ref{sec:red-kn-ker}). This shows the well-definedness of $R$ in the next definition.

\begin{Def}
\label{def:j-summand-r}
    The direct summand $R$ of $\MKn{\Gr}$ that satisfies~(2) of Theorem~\ref{th:j-summand}
    is called the $J$-summand of $\MKn{\Gr}$.
\end{Def}

\begin{proof}[The $J$-summand $R$ satisfies (1) of Theorem~\ref{th:j-summand}]
    The Chow motive of $\Gr_K$ decomposes as a direct sum of the Tate twists of its upper Chow motive,
    and hence $\MKn{\Gr_K}\simeq\oplus_{i\in \mathcal I}R_K\sh i$ by specialization~(Section~\ref{sec:kn-specialization}).
    Since the $\Kn$-motivic decompositions are reflected by the base change from $k$ to $K$ (Section~\ref{sec:red-kn-ker}),
    the claim follows.
\end{proof}

\begin{proof}[The $J$-summand $R$ satisfies (3) of Theorem~\ref{th:j-summand}]
    Since $H_{\Kn}(-)$ is defined as the quotient of $\Kn(\SO_m)$ by the ideal generated by $\oKn(-)$ (see Section~\ref{sec:kn-j-inv})
and $\oKn$ does not change over $K$ by~\cite[Ex.~3.17]{LS},
it follows that $H_{\Kn}(q_K)$ is isomorphic to $H_{\Kn}(q)$. We can therefore assume that $\dim q\le 2^{n+1}$.
    
Let $U_{\CKn}$ denote the summand of the $\CKn$-motive of $\Gr$ that specializes 
to the upper Chow motive $U$ of $\MCh{\Gr}$, cf. Section~\ref{sec:kn-specialization}. 
We show that $\CKn(\overline{U_{\CKn}})$ is isomorphic to $H_{\CKn}(q)$.
Denote by $\pi\colon\SO_m\rightarrow\Gr$ the natural projection and consider the following diagram,
where $\oplus$ indicates that a map induces a direct summand:
\begin{center}
    \begin{tikzcd}
        \CKnt{\overline{U_{\CKn}}} \arrow[r, hook, "\oplus"] \arrow[d, "v_n=0"] & \CKnt{\overline\Gr}\arrow[r, "\pi^{*}"] \arrow[d, "v_n=0"]& \CKnt{\SO_m} \arrow[d, "v_n=0"]\arrow[r, two heads]&H_{\CKn}(q)\arrow[d, "v_n=0"] \\
        \Cht{\overline U} \arrow[r, hook, "\oplus"] & \Cht{\overline\Gr}\arrow[r, "\pi^{*}"]& \Cht{\SO_m}\arrow[r, two heads]&H_{\Ch}(q)
    \end{tikzcd}
\end{center}
The composition map $\Cht{\overline U}\rightarrow H_{\Ch}(q)$ in the bottom row 
is an isomorphism by {\cite[Th.~5.7]{PShopf}}. 
Using the fact that $\CKnt{\overline{U_{\CKn}}}$ and $H_{\CKn}(q)$ are finitely generated over $\F2[v_n]$, 
we conclude that the composition map 
\[
\Theta\colon\CKnt{\overline{U_{\CKn}}}\rightarrow H_{\CKn}(q)
\]
in the top row is surjective (cf.~\cite[Lm.~5.5]{LPSS}). 
Moreover, $H_{\CKn}(q)$ is free over $\F2[v_n]$ of rank $\dim_{\F2}H_{\Ch}(q)$ by~\cite[Th.~5.1]{LPSS2},
i.e.\ the same rank as of the free module $\CKnt{\overline{U_{\CKn}}}$.
It follows that the map $\Theta$ 
is also an isomorphism. Since $\Theta$ respects the $H_{\CKn}(q)$-comodule structure, 
$\CKnt{\overline{U_{\CKn}}}$ is isomorphic to $H_{\CKn}(q)$ as a comodule over itself. 
Inverting $v_n$, we get the claim, cf.~\cite[Lm.~5.7]{LPSS2}.
\end{proof}

\begin{proof}[The $J$-summand $R$ satisfies (4) of Theorem~\ref{th:j-summand}]
Under the given assumptions on the dimension of $q$,
it is proved in~\cite[Th.~6.1,~6.2]{LPSS2} that $\MKn{\Gr}$ has an indecomposable summand of the same rank as $R$. 
The claim now follows from the Krull--Schmidt principle and (1).
\end{proof}

\begin{proof}[The $J$-summand $R$ satisfies (5) of Theorem~\ref{th:j-summand}]
In this situation, it is proved in~\cite[Th.~6.1,~6.2]{LPSS2} 
that the rank of any indecomposable summands of $\MKn{\Gr}$ is equal to half the rank of $R$.
The claim now follows from (1) and the Krull--Schmidt principle.
\end{proof}

\begin{Cr}
\label{cr:well-def}
For the $J$-summand $R$ of $\MKn{\Gr}$, one has
$\rk R=\rk H_{\Kn}(q)$ and $\rk \oKnt{R}=1$.
\end{Cr}
\begin{proof}
The elements of $\oKnt{R}$ are coinvariant in $\Knt{\overline R}$ by Lemma~\ref{lm:rat-coinv}.
However, the only coinvariant elements in a Hopf algebra are scalar multiples of the identity element.
\end{proof}

This corollary allows us to distinguish the two summands of $R$ that appear in the situation of (5):
only one of them has a non-zero value of $\oKn$.

\begin{Def}
\label{def:j-summand}
    In the notation of Theorem~\ref{th:j-summand}, 
    if $D\geq2^{n+1}-2$ and $j_{2^{n-1}}>0$, let us denote by $R_1, R_2$ 
    the summands of the decomposition of $R$ 
    such that 
    $\oKn(R_1)=0, \rk\oKnt{R_2}=1$.
\end{Def}

\begin{Ex}\label{ex:J-summand-n-Pfister}
Let $q$ be an anisotropic $m$-Pfister form corresponding to a symbol $\alpha$.
Then the Chow motives of $Q$, $\Gr$, and of all other orthogonal Grassmannians of $q$ 
decompose into a direct sum of the Tate twists of the Rost motive $R_\alpha$.
By specializing these decompositions to $\Kn$-motives we get that 
$\MKn{\Gr}\simeq \bigoplus_{i\in\mathcal I} (R_{\alpha})_{\Kn}\sh i$.

If $1\le m\le n$, then by~\cite[Prop.~6.2]{SechSem} the motive $(R_\alpha)_{\Kn}$ is indecomposable,
and hence isomorphic to the $J$-summand of $\MKn{\Gr}$. 
If $m=n+1$, then the motive $(R_\alpha)_{\Kn}$ decomposes as $\un \oplus L_\alpha$,
where $L_\alpha$ is an invertible motive~\cite[Prop.~6.2]{SechSem}. In this case, $R_1\simeq L_\alpha$
and $R_2\simeq \un$.
\end{Ex}

The numbering of the indecomposable summands $R_1$ and $R_2$ of Definition~\ref{def:j-summand} coincides with that of~\cite[Proof of Th.~6.2]{LPSS2},
which uses the computation of the comodule structure on $\Knt{\overline{R_1}}$ and $\Knt{\overline{R_2}}$,
and in particular, of the coaction of the element $e_{2^{n}-1}$. However, the computations in \cite[Proof of Th.~6.2]{LPSS2}
are performed in the dual language of the modules over the dual algebra $H_{\Kn}(q)^\vee$.
The key role is thus played there by the action of $\alpha_{2^n-1}$ (the dual of $e_{2^{n}-1}$ with respect to the ``standard'' basis~\cite[Sec.~6.2]{LPSS})
that we now recall.

\begin{Lm}[{\cite{LPSS2}}]\label{lm:alpha_acts_R1_R_2}
Let $D\geq2^{n+1}-2$ and $j_{2^{n-1}}>0$, 
put $H_i :=\Knt{\overline{R_i}}$, and let $H_i^\vee$ denote the dual $H_{\Kn}(q)^\vee$-module, for $i=1,2$. 
Then the element $\alpha_{2^n-1}$ described above is primitive, it acts as $1$ on $H_1^\vee$, and acts as $0$ on $H_2^\vee$.
\end{Lm}
\begin{proof}
The comultiplication of $H_{\Kn}(q)^\vee$ is determined in~\cite[Prop.~4.10, Prop.~6.5]{LPSS2}. 

Since $R$ decomposes as $R_1\oplus R_2$, passing to the comodule realizations,
we get $H_{\Kn}(q)\simeq H_1\oplus H_2$ as $H_{\Kn}(q)$-comodules by Theorem~\ref{th:j-summand}\,(3). 
The decomposition of $H_{\Kn}(q)^\vee$ as a module over itself is described in~\cite[Cr.~6.8]{LPSS2}, 
the only non-trivial idempotents there are $\alpha_{2^n-1}$ and $1-\alpha_{2^n-1}$. 

Since $\oKnt{R_2}\neq 0$, $H_2$ has non-trivial coinvariant elements by Lemma~\ref{lm:rat-coinv}. 
Dually, $H_2^\vee$ has a non-trivial element on which the augmentation ideal of $H_{\Kn}(q)^\vee$ acts as $0$. Since $\alpha_{2^n-1}$ lies in the augmentation ideal of $H_{\Kn}(q)^\vee$, 
we conclude that $H_2^\vee\simeq (1-\alpha_{2^n-1})H_{\Kn}(q)^\vee$ and $H_1^\vee\simeq \alpha_{2^n-1}H_{\Kn}(q)^\vee$.
\end{proof}

We can now describe the tensor products of the motives $R_1$ and $R_2$ from Definition~\ref{def:j-summand}.

\begin{Prop}
\label{prop:kn-ogr2}
Let $D\geq2^{n+1}-2$ and $j_{2^{n-1}}>0$. 
Then the following holds 
\[
R_1^{\otimes2}\simeq\bigoplus_{i\in \mathcal I_1}R_2\sh i,\quad R_2^{\otimes2}\simeq\bigoplus_{i\in \mathcal I_2}R_2\sh i,\quad\text{and }\ R_1\otimes R_2\simeq\bigoplus_{i\in \mathcal I_3}R_1\sh i
\]
for some multisets of integers $\mathcal I_{1}$, $\mathcal I_2$, $\mathcal I_3$
with $|\mathcal I_{1}|=|\mathcal I_{2}|=|\mathcal I_{3}|=\rk R_1=\rk R_2$. 
\end{Prop}

\begin{proof}
Since $\Gr$ is generically split, 
the motive $\MKn{\Gr}^{\otimes 2}$ decomposes as a direct sum of the Tate twists of $\MKn{\Gr}$ by \hyperref[lm:rel-mot]{Motivic Spreading-Out}.
Therefore each of the motives $R_1^{\otimes 2}$, $R_2^{\otimes 2}$, $R_1\otimes R_2$ decomposes as a sum of Tate twists of $R_1$ and $R_2$
by the Krull--Schmidt principle.

The realization functor of Section~\ref{sec:comodule_prelim} sends $R_i$ to a comodule $H_i=\Knt{\overline{R_i}}$,
and $R_i\ot R_j$  to the tensor product of the comodules $H_i\ot H_j$, for $i,j=1,2$.
Below we compute the action of the element $\alpha_{2^n-1}$ of the dual algebra $H_{\Kn}(q)^\vee$ on $H_i^\vee \ot H_j^\vee$,
which permits one to determine the occurrence of $H_i^\vee$ as a direct summand of these modules.

Recall that the action of $H_{\Kn}(q)^\vee$ on the tensor product $H_i^\vee\otimes H_j^\vee$ 
is defined via the comultiplication of $H_{\Kn}(q)^\vee$. 
Since~$\alpha_{2^n-1}$ is primitive (Lemma~\ref{lm:alpha_acts_R1_R_2}),
for $a\otimes b\in H_i^\vee\otimes H_j^\vee$ one has 
$$
\alpha_{2^n-1}\cdot a\otimes b = (\alpha_{2^n-1}\cdot a)\otimes b+a\otimes (\alpha_{2^n-1}\cdot b)\in H_i^\vee\otimes H_j^\vee.
$$
Therefore $\alpha_{2^n-1}$ acts as $0$ on $(H_i^\vee)^{\otimes2}$, $i=1,2$,
and these modules cannot admit $H_1^\vee$ as a direct summand by Lemma~\ref{lm:alpha_acts_R1_R_2}.
Hence $R_1$ is not a direct summand of $R_1^{\otimes 2}$ or of $R_2^{\otimes 2}$.

Similarly, $\alpha_{2^n-1}$ acts as $1$ on $H_1^\vee\otimes H_2^\vee$,
and therefore 
$R_2$ is not a direct summand of $R_1\ot R_2$.
\end{proof}

Using the comodule realization of the $J$-summand, 
we also check that the summands $R_1$, $R_2$ of the $J$-summand do not ``mix'' with each other
after base change.

\begin{Lm}
\label{lm:ri-field-ext}
Let $D\geq 2^{n+1}-2$, and let $E/k$ be a field extension such that for $J(q_E)=(j_1(q_E),\ldots,j_r(q_E))$ one has $j_{2^{n-1}}(q_E)>0$ (and therefore $j_{2^{n-1}}(q)>0$). Denote by $R(q)\simeq R_1(q)\oplus R_2(q)$ the $J$-summand of $q$, and by $R(q_E)\simeq R_1(q_E)\oplus R_2(q_E)$ the $J$-summand of $q_E$.

Then $R_1(q)_E\simeq \bigoplus_{i\in\mathcal I_1}R_1(q_E)\sh i$ and $R_2(q)_E\simeq \bigoplus_{j\in\mathcal I_2}R_2(q_E)\sh j$ for some multisets of integers $\mathcal I_1$, $\mathcal I_2$.
\end{Lm}
\begin{proof}
Let $H_i(q)=\Knt{\overline{R_i(q)}}$ and $H_i(q_E)=\Knt{\overline{R_i(q_E)}}$ denote the realizations of the respective motives. Clearly, $R_1(q)_E$ decomposes as a direct sum $\bigoplus_{i\in\mathcal I_1}R_1(q_E)\sh i\oplus\bigoplus_{j\in\mathcal I_2}R_2(q_E)\sh j$ for some multisets of integers $\mathcal I_1$, $\mathcal I_2$, and we have to show that $\mathcal I_2=\emptyset$. 

Applying the realization functor, and passing to the dual algebra,
we conclude that $H_1(q)^\vee$ as $H_{\Kn}(q_E)^\vee$-module decomposes as a direct sum of $|\mathcal I_1|$ copies of $H_1(q_E)^\vee$ and $|\mathcal I_2|$ copies of $H_2(q_E)^\vee$. Since the action of $H_{\Kn}(q_E)^\vee$ on $H_1(q)^\vee$ factors through the action of $H_{\Kn}(q)^\vee$, and $\alpha_{2^n-1}$ acts as $1$ on $H_1(q)^\vee$ and as $0$ on $H_2(q_E)^\vee$ by Lemma~\ref{lm:alpha_acts_R1_R_2}, we conclude that $H_2(q_E)^\vee$ cannot be a direct summand of $H_1(q)^\vee$. 
The claim about $R_2(q)_E$ follows similarly.
\end{proof}

\section{$\Kn$-motives of quadrics in $I^n$}

In this section we assume $\mathrm{char}\,k=0$. 
Let $q$ 
be a quadratic form in $I^n(k)\setminus 0$, $n>1$. 
Let $Q$ denote the corresponding projective quadric, $D=2d=\dim Q$,
and let $\Gr$ denote the connected component of the (maximal) orthogonal Grassmannian $\OGr(d+1,\,q)$
of $(d+1)$-dimensional isotropic subspaces.

As explained in Section~\ref{sec:kn-ogr}, the $\Kn$-motive of $\Gr$ 
decomposes as a sum of Tate twists of the motive $R$ from Definition~\ref{def:j-summand-r}, called the $J$-summand.  
If $D<2^{n+1}-2$, then $R$ is indecomposable. If $D\geq 2^{n+1}-2$, then 
the decomposition of the motive $R$ is determined by the $J$-invariant of $q$. Namely, 
in such dimensions there exists an entry $j_{2^{n-1}}$ corresponding to the rationality of $e_{2^n-1}$ in $\Cht{\overline\Gr}$. 
If $j_{2^{n-1}}=0$, i.e.\ if $e_{2^n-1}\in\oCht{\Gr}$, $R$ is indecomposable, and if $j_{2^{n-1}}>0$,
i.e.\ if $e_{2^n-1}\not\in\oCht{\Gr}$, $R$ decomposes as $R_1\oplus R_2$ for indecomposable motives $R_i$ 
from Definition~\ref{def:j-summand}.

It turns out that for $q\in I^n(k)$ these are the only non-Tate indecomposable motives
that can appear in the decomposition of \textsl{any} of its orthogonal Grassmannians. 
The primary case of interest for the applications of this paper is the  case of quadrics treated in the theorem below,
which is the main result of this section.

Recall that $\MKn{Q}$ canonically decomposes as $\Mker{Q}\oplus\bigoplus_{i\in\mathcal I}\un\sh i$,
where $\Mker{Q}$ has rank $2^n$ and $\mathcal I$ depends only on the dimension of $q$, see Section~\ref{sec:kn-mot-q}.

\begin{Th}\label{th:MKn_q_I^n}
Let $n>1$ and $q\in I^n(k)\setminus 0$. In the notation above the following holds:
\begin{enumerate}
    \item\label{item:M_Kn_Q_R} 
    if $D<2^{n+1}-2$, or if $D\geq 2^{n+1}-2$ and $j_{2^{n-1}}=0$,
    then there exists a multiset of integers $\mathcal J$ such that 
    $$\Mker{Q}\simeq\bigoplus_{j\in\mathcal J} R\sh j,$$
    \item\label{item:M_Kn_Q_R_1} 
    if $D\geq 2^{n+1}-2$ and $j_{2^{n-1}}>0$,
    then there exists a multiset of integers $\mathcal J$ such that 
    $$\Mker{Q}\simeq\bigoplus_{j\in\mathcal J} R_1\sh j.$$
    \end{enumerate}
\end{Th}

The following corollary is known to the experts, but it does not seem to appear explicitly in the literature.

\begin{Cr}\label{cr:MCh_q_I^n}
    Let $n>1$ and $q\in I^n(k)$ with $\dim q\le 2^{n+1}$.
    Then the Chow motive $\MCh{Q}$ decomposes as a direct sum of the Tate twists of its upper motive.
\end{Cr}
\begin{proof}  
    The claim follows directly from~\cite[Th.~4.14]{LS}, where it is shown  
    how the decomposition of $\Mker{Q}$   determines the decomposition of $\MCh{Q}$. 
\end{proof}

\begin{Rk}
    The results of Theorem~\ref{th:MKn_q_I^n} contrast with the Chow motivic decompositions of $Q$ and $\Gr$.
    If for an anisotropic form $q\in I^n$ a (non-zero) direct summand of $\MCh{Q}$
    is isomorphic to a direct summand of $\MCh{\Gr}$,
    then $q$ is generically split, and hence is a general Pfister form.
\end{Rk}

\begin{Cr}\label{cr:Mkn_Ogr_i_q_I^n}
    Let $i\colon 1\le i \le d+1$,
    and let $\OGr(i, q)$ be the orthogonal Grassmannian of $i$-dimensional isotropic subspaces of $q$.
    Then $\MKn{\OGr(i, q)}$ decomposes as a direct sum of the Tate twists of the following motives:
    \begin{enumerate}
    \item
    if $D<2^{n+1}-2$, or if $D\geq 2^{n+1}-2$ and  $j_{2^{n-1}}=0$,
    the $J$-summand $R$ and the Tate motive $\un$,

    \item 
    if $D\geq 2^{n+1}-2$ and $j_{2^{n-1}}>0$,
    the motives $R_1$, $R_2$ and  the Tate motive $\un$.
    \end{enumerate}
\end{Cr}
\begin{proof}
    By~\cite[Cr.~91.8]{EKM} the Tate twist of the Chow motive of $\OGr(i,q)$ 
    is a direct summand of the Chow motive of $Q^{\times i}$.
    The same is true for the corresponding $\Kn$-motives by specialization,
    and therefore it suffices to identify  indecomposable 
    direct summands of $\MKn{Q}^{\otimes i}$. This claim follows 
    from the multiplication properties of $R, R_1, R_2$ (Proposition~\ref{prop:kn-ogr2}).
\end{proof}

\subsection{Supporting lemmas}

\begin{Lm}
\label{lm:MKn-descent}
Let $Q$ be a projective quadric of dimension at least $2^n-1$, and $R$ be a $\Kn$-motive such that
\begin{enumerate}
    \item 
    $\oplus_{s\in \mathcal I_1}\MKn{Q}\otimes R\sh s$ is a direct summand of $\oplus_{t\in \mathcal I_2} R\sh t$ for some multisets of integers $\mathcal I_1$, $\mathcal I_2$;
    \item 
    $\Big(\oplus_{i\in \mathcal J_1} R\sh i\Big)_{k(Q)}\simeq\left(\oplus_{j\in \mathcal J_2}\Mker{Q}\sh j\right)_{k(Q)}$ for some multisets of integers $\mathcal J_1$, $\mathcal J_2$.
\end{enumerate}
Then $\Mker{Q}$ is a direct summand of $\oplus_{l\in \mathcal L} R\sh l$ for some multiset of integers $\mathcal L$.
\end{Lm}

\begin{proof}
By \hyperref[lm:rel-mot]{Motivic Spreading-Out} we conclude from (2) that 
$$
\left(\oplus_{j\in \mathcal J_2}\Mker{Q}\sh{j}\right)\otimes\MKn{Q}\simeq\Big(\oplus_{i\in \mathcal J_1}R\sh{i}\Big)\otimes\MKn{Q},
$$
and using (1) that $\oplus_{s\in \mathcal I_1}\oplus_{i\in \mathcal J_1}R\otimes\MKn{Q}\sh{s+i}$ 
is a direct summand of $\oplus_{i\in \mathcal J_1}\oplus_{t\in \mathcal I_2} R\sh{t+i}$. 
However, the condition $\dim Q>2^n-1$ implies that $\MKn{Q}$ has a Tate summand, see Section~\ref{sec:kn-mot-q},
and therefore a Tate twist of $\Mker{Q}$ is a direct summand of $\oplus_{s\in \mathcal I_1}\oplus_{j\in \mathcal J_2}\Mker{Q}\otimes\MKn{Q}\sh{s+j}$,
which is a direct summand of the direct sum of the Tate twists of $R$ as explained above.
\end{proof}

\begin{Lm}\label{lm:J-summand-over-k(Q)}
    Let $q$ be an anisotropic quadratic form over a field $k$ with trivial discriminant,
    let $\widetilde q:=(q_{k(Q)})_{\mathrm{an}}$.
    Let $\Gr$, $\wt{\Gr}$ the connected components of the maximal orthogonal Grassmannians of $q$, respectively, $\wt{q}$.
    Let $R$, $\wt R$ be the $J$-summand of $\MKn{\Gr}$, respectively, of $\MKn{\wt \Gr}$.
    
    Then $R_{k(Q)} \simeq \bigoplus_{j\in \mc T} \wt R(j)$ for a multiset of integers $\mc T$.
    Moreover, if $\dim q>2^{n+1}$, then $R_{k(Q)} \simeq  \wt R$.
\end{Lm}
\begin{proof}
Recall that there is an isomorphism 
$$
\MCh{\Gr}_{k(Q)}\simeq \bigoplus_{j\in\mathcal J}\MCh{\wt\Gr}\sh j
$$
for some multiset $\mathcal J$ by~\cite[(86.2)]{EKM}. By specializing it to $\Kn$-motives,
we get that $R_{k(Q)}$ is a direct summand of $\oplus_{s\in \mathcal S} \wt{R}\sh{s}$ for a multiset $\mathcal{S}$.
If $\dim q\leq 2^{n+1}$, then $\dim\wt q<2^{n+1}$ and $\wt R$ is indecomposable by Theorem~\ref{th:j-summand}\,(4), 
hence the claim follows from the Krull--Schmidt principle. 
If $\dim q>2^{n+1}$, then by the definition of the $J$-summand
we have $R_{k(Q)} \simeq  \wt R$, see Definition~\ref{def:j-summand-r}. 
\end{proof}

\subsection{Proof of Theorem~\ref{th:MKn_q_I^n}}

First, we prove the following weaker version of Theorem~\ref{th:MKn_q_I^n}.

\begin{Prop}\label{prop:MKn_q_I^n_sum_of_R}
    Let $q\in I^n(k)$, let $R$ be the $J$-summand of $\MKn{\Gr}$.

    Then $\Mker{Q}$ is a direct summand of $\oplus_{l\in \mathcal L} R\sh l$ for some multiset of integers $\mathcal L$. 
\end{Prop}
\begin{proof}
    If $q$ is split, then the motives $\Mker{Q}$ and $R$ are also split, and the claim follows.
    We now prove the claim for all anisotropic $q$ over all field extensions of $k$ by induction on dimension.
    
    \textbf{Base of induction:} $\dim q=2^n$.  Then $q$ is isomorphic to a general $n$-fold Pfister form  
    and the claim follows from Example~\ref{ex:J-summand-n-Pfister}.
    
    \textbf{Induction step:} $\dim q>2^n$. 
    Let $K=k(q)$ and consider the quadratic form $\widetilde q:=(q_K)_{\mathrm{an}}$.
    The form $\wt q$ lies in $I^n(K)$ and satisfies $2^n\le \dim \wt q<\dim q$, so by the induction hypothesis for $\wt q$ we get:
$$
\Mker{\widetilde Q}\simeq\bigoplus_{l\in \wt{\mathcal L}}\widetilde R\sh l,
$$
where $\widetilde R$ is the $J$-summand of $\MKn{\wt\Gr}$ and $\wt{\Gr}$ is the connected component of the maximal orthogonal Grassmannian of $\wt{q}$. 

We now check the assumptions of Lemma~\ref{lm:MKn-descent} for $Q$.
Since $\Mker{Q}_{K}\simeq \Mker{\wt{Q}}(s)$ for some $s\in\ZZ$ (see Section~\ref{sec:kn-mot-q} and note that $\dim \wt q \ge 2^n)$,
and $R_K\simeq \oplus_{j\in\mathcal T} \wt{R}(j)$ for a multiset of integers $\mathcal T$ by Lemma~\ref{lm:J-summand-over-k(Q)},
we obtain 
\[
    \bigoplus_{j\in\mathcal T} \Mker{Q}_{K}(i) \simeq \bigoplus_{l\in\wt{\mathcal L}} R_K (l+s), 
\]
which is the condition~(2) of Lemma~\ref{lm:MKn-descent}.

Note that $q$ is split over the function field of $\Gr$, 
in particular, $\MKn{Q}_{k(\Gr)}$ is split. 
By \hyperref[lm:rel-mot]{Motivic Spreading-Out} we get that $\MKn{Q}\otimes \MKn{\Gr}\simeq\oplus_{j\in \mathcal J}\MKn{\Gr}\sh j$ for a multiset $\mathcal J$. 
This implies condition~(1) of Lemma~\ref{lm:MKn-descent}, and the claim now follows from this lemma.
\end{proof}

\begin{proof}[Proof of Theorem~\ref{th:MKn_q_I^n}]
    (1) $D<2^{n+1}-2$, or  $D\geq 2^{n+1}-2$ and  $j_{2^{n-1}}=0$: the $J$-summand $R$ is indecomposable,
    and the claim follows directly from Proposition~\ref{prop:MKn_q_I^n_sum_of_R} by the Krull--Schmidt principle.

    (2) $D\ge 2^{n+1}-2$ and $j_{2^{n-1}}>0$: 
    the $J$-summand $R$ decomposes as $R_1\oplus R_2$, where $R_1$ and $R_2$ are indecomposable.
    From Proposition~\ref{prop:MKn_q_I^n_sum_of_R} and the Krull--Schmidt principle 
    it follows that $\Mker{Q}$ is a direct sum of the Tate twists of the motives $R_1$ and $R_2$.
    To finish the proof, we need to check that the Tate twists of $R_2$ do not appear in this decomposition.

Let $K$ be the first field extension of $k$ in the generic splitting tower of $q$
with the property $\dim (q_K)_{\an}\le 2^{n+1}$. Denote by $\wt q:=(q_K)_{\an}$ and by $J(\wt q)=(\wt j_1,\ldots,\wt j_{\wt r})$ the $J$-invariant of $\wt q$.
The $\Kn$-motivic decompositions are reflected by the base change from $k$
to $K$, see Section~\ref{sec:red-kn-ker}, therefore it is enough to show that $R_2(j)_K$ 
    cannot be a direct summand of $\Mker{\wt Q}$ for any $j$. 
Note also that $(R_i)_K$ are indecomposable and non-isomorphic by the same principle, 
    and hence  $\dim \wt q=2^{n+1}$ and $\wt j_{2^{n-1}}=1$ 
    by Theorem~\ref{th:j-summand}.
    Next, Lemma~\ref{lm:oKn-ker=0} implies that $\oKnt{\Mker{\wt Q}}=0$, 
    but $\oKnt{R_2}_K\neq 0$ by Definition~\ref{def:j-summand},
    and hence $R_2(j)_K$ 
    cannot be a direct summand of $\Mker{\wt Q}$.
\end{proof}

\section{$J$-invariant of quadratic forms in $I^n$}

One of the open questions about the $J$-invariant of quadratic forms is 
whether it is subject to any restrictions, either in general or for particular classes of quadratic forms.
In this section we completely describe the $J$-invariant of a quadratic form $q\in I^n(k)$ under the assumption $\dim q< 2^{n+1}$.
Previously, the $J$-invariant of such quadrics was computed in \cite[Th.~4]{HarvKarpHoles} when $\dim q = 2^n-2^{n-1}$, 
in~\cite[Prop.~6.3]{HarvKarp} for $q$ the difference of pure parts of two $n$-fold Pfister forms,
and in~\cite[Th.~6.2]{HarvKarp} for ``generic'' quadratic forms in $I^n(k)$ in the sense of~loc.\ cit. In this section we assume $\mathrm{char}\,k=0$.

\begin{Th}
\label{th:jinv-in}
Assume $\char k=0$.
Let $q\in I^n(k)\setminus0$ be an anisotropic quadratic form of dimension $\dim q < 2^{n+1}$, $n>1$.

Then the $J$-invariant $J(q)= (j_1, \ldots, j_r)$ is determined only by the dimension of $q$:
\begin{enumerate}
    \item $j_i=0$ if $2i-1 \neq 2^n-2^t-1$ for some $t$;
    \item $j_i=1$ if $2i-1= 2^n-2^t-1$ for some $t$ such that  $0<t<n-1$ and $2^n-2^t-1\le 2r-1$;
    \item \[
       j_{2^{n-2}} =
        \begin{cases}
        1, & \text{if $\dim q<2^{n+1}-2$}, \\
        2, & \text{if $\dim q =2^{n+1}-2$}.
\end{cases}
\]
\end{enumerate}
\end{Th}

In other words, for an anisotropic quadratic form $q\in I^n(k)$,
and for $\Gr$ the connected component of the corresponding maximal orthogonal Grassmannian of $q$,
the only rational elements of $\Cht{\overline{\Gr}}$ are those that are described in Lemma~\ref{lm:holes-j-inv}.
 Theorem~\ref{th:jinv-in} will be proved in Section~\ref{sec:proof_of_jinv}.

\begin{Rk}
    The only possible dimensions of $q$ in Theorem~\ref{th:jinv-in} are $2^{n+1}-2^{i+1}$,  
    as proved 
    by Karpenko (see Theorem~\ref{th:holes} below). 
    We also obtain an independent proof of this fact as a byproduct of our argument.
\end{Rk}

\begin{Ex}
    Let $q\in I^3(k)$ be an anisotropic quadratic form of dimension~$14$.
    Then $J(q)= (0,2,1)$.
\end{Ex}

In the case $\dim q=2^{n+1}$ we get the 
following result that proves an unpublished expectation of Vishik.

\begin{Th}
\label{th:iso-j-inv}
Assume $\char k=0$.
For a quadratic form $q\in I^n(k)$ of dimension $2^{n+1}$, $n>1$, the following are equivalent:
\begin{enumerate}
    \item 
    $q$ is isotropic;
    \item 
    $j_{2^{n-1}}=0$.
\end{enumerate}
\end{Th}

\begin{proof}[Proof of Theorem~\ref{th:iso-j-inv}]
If $q$ is isotropic, then 
$j_{2^{n-1}}=0$ 
by~\cite[Lm.~88.3]{EKM}. 

Assume now that $j_{2^{n-1}}=0$. Then $\Mker{Q}\simeq\oplus_{j\in \mathcal J}R\sh j$ by Theorem~\ref{th:MKn_q_I^n}, 
where $R$ is the $J$-summand of $\MKn{\Gr}$.  By Corollary~\ref{cr:well-def}
we have $\oKnt{R}\neq 0$, but 
if $q$ is anisotropic, then $\oKnt{\Mker{Q}}=0$ by Lemma~\ref{lm:oKn-ker=0}, providing a contradiction.
\end{proof}

The condition ``$q\in I^n(k)$'' in Theorem~\ref{th:iso-j-inv} cannot be weakened, as is shown by the following example. 

\begin{Ex}
Let $p$ be an anisotropic quadratic form from $I^3(k)$ of dimension $12$ 
and let $q:=p_{E}\perp x\cdot\langle\langle y,z\rangle\rangle$ be a quadratic form 
over a purely transcendental field extension $E:=k(x,y,z)$. Then $q$ is an anisotropic form from $I^2(E)$, however, we will now show that $j_4(q)=0$.

Note that $C(q)$ is Brauer-equivalent to the Clifford algebra of $x\cdot\langle\langle y,z\rangle\rangle$,
and hence over the function field $L$ of $\SB(C(q))$, the form $x\cdot\langle\langle y,z\rangle\rangle$ splits.
Thus, the form $q_L$ is isotropic, and $j_4(q_L)=0$~\cite[Lm.~88.3]{EKM}.  By~\cite[Th.~4.1\,(i)]{Zhykh} it follows that $j_4(q)=0$.
\end{Ex}

\subsection{Proof of Theorem~\ref{th:jinv-in}}\label{sec:proof_of_jinv}

We provide an argument that is independent of the ``Holes in $I^n$'', which we revisit in Section~\ref{sec:revisiting_holes}.

\begin{Prop}
\label{prop:fire-in-the-hole}
    Assume $\char k=0$ and let $q$ be an anisotropic quadratic form of dimension $\dim q$ satisfying $2^n \le \dim q < 2^{n+1}$. 
    Assume that $\Mker{Q}\simeq \oplus_{i\in\mathcal I}R(i)$  for a multiset $\mathcal I$,
    where $R$ is the $J$-summand of $\Gr$.

    Then $\dim q = 2^{n+1} - 2^{i+1}$ for some $i\in\{0,\ldots,n-1\}$, and, moreover, $\rk R=2^{n-i}$. 
\end{Prop}
\begin{proof}
    The rank of $R$ is a power of $2$ by Theorem~\ref{th:j-summand}\,(3) together with Proposition~\ref{prop:jch=jkn}, and let $r$ be such that $\rk R = 2^r$.
    Recall that the rank of $\Mker{Q}$ is $2^n$, and hence $2^n = |\mathcal I| \cdot 2^r$, i.e.\ $|\mathcal I| = 2^{n-r}$. 

    On the other hand, since $\rk\oKnt{R}=1$ by Corollary~\ref{cr:well-def}, $|\mathcal I|$ equals $\rk \oKn(\Mker{Q})$, 
    which by Lemma~\ref{lm:oKn-ker=0} equals $2^{n}-\frac{1}{2}\,\dim q$.
    Therefore $\dim q = 2^{n+1} - 2^{n-r+1}$.    
\end{proof}

\begin{proof}[Proof of Theorem~\ref{th:jinv-in}]
By Theorem~\ref{th:MKn_q_I^n}, $\Mker{Q}$ decomposes as a direct sum of Tate twists of the $J$-summand $R$ of $\Gr$, and by Proposition~\ref{prop:fire-in-the-hole} one has $\dim q=2^{n+1}-2^{i+1}$ and $\rk R=2^{n-i}$ for $i\in\{0,\ldots,n-1\}$.

On the other hand, it follows from Lemma~\ref{lm:holes-j-inv} (cf.~\eqref{eq:H_Ch-notation} of Section~\ref{sec:kn-j-inv}) that $H_{\Ch}(q)$ is a quotient of the algebra
$$
H:=
\begin{cases}
\F2[e_{2^{n-1}-1},\ldots,e_{2^n-2^t-1},\ldots,e_{2^n-2^{i}-1}]/(e_{2^n-2^t-1}^2\mid i\leq t\leq n-1),&i\geq 1;\\
\F2[e_{2^{n-1}-1},\ldots,e_{2^n-2^t-1},\ldots,e_{2^n-3}]/(e_{2^{n-1}-1}^4,e_{2^n-2^t-1}^2\mid 1\leq t< n-1),&i=0.
\end{cases}
$$
Clearly, $\rk H=2^{n-i}$. Since  $\rk H_{\Ch}(q)=\rk H_{\Kn}(q)$ by Proposition~\ref{prop:jch=jkn} and $\rk H_{\Kn}(q)=\rk R=2^{n-i}$ as well by Theorem~\ref{th:j-summand}\,(3), we conclude that $H_{\Ch}(q)$ is in fact isomorphic to $H$. In other words, the $J$-invariant of $q$ is as claimed.
\end{proof}

Since the $J$-invariant is determined by the anisotropic kernel~\cite[Lm.~88.3]{EKM}, one can equivalently restate Theorem~\ref{th:jinv-in} without the assumption that $q$ is anisotropic.
\begin{Cr}
\label{cr:j=iw}
Let $q\in I^n(k)$ be a quadratic form of dimension $\dim q < 2^{n+1}$, $n>1$. 
Then the $J$-invariant $J(q)= (j_1, \ldots, j_r)$ carries the same information as the Witt index of $q$:
\begin{enumerate}
    \item $j_{2^{n-1}-2^{t-1}}=1$ if and only if $\dim q_{\an}\geq2^{n+1}-2^{t+1}$ for $t$ such that  $0<t\leq n-1$;
    \item 
       $j_{2^{n-2}} = 2$  if and only if $\dim q_{\an} =2^{n+1}-2$.
\end{enumerate}
\end{Cr}

\subsection{Revisiting holes in $I^n$}\label{sec:revisiting_holes}

Let $q\in I^n(k)$ be an anisotropic quadratic form. 
By the classical Arason--Pfister Hauptsatz~\cite{ArPf}, the dimension of $q$ is at least $2^n$. 
It was later proved that if $\dim q>2^n$, then in fact $\dim q\geq 2^n+2^{n-1}$: 
first, by Pfister for $n = 3$~\cite[Beweis des Satz 14]{Pfister}, 
then by Hoffmann for $n = 4$~\cite{Hoffmann}, 
and, lastly, by Vishik for arbitrary $n$~\cite{VishIn}, \cite[Th.~6.4]{Vish-quad}.
These results are generalized in the following ``Holes in $I^n$'' theorem by Karpenko.

\begin{Th}[Karpenko, \cite{Karp-holes}]
\label{th:holes}
If $q\in I^n(k)\setminus0$ is an anisotropic quadratic form and $\dim q<2^{n+1}$, 
then
$\dim q=2^{n+1}-2^{i+1}$ for some $i\in\{0,\ldots,n-1\}$.
\end{Th}

The results of this paper are independent of this theorem,
for which we can now give an alternative proof.
\begin{proof}[Proof of Theorem~\ref{th:holes}]
    By Theorem~\ref{th:MKn_q_I^n} the quadratic form $q$ satisfies the assumptions of Proposition~\ref{prop:fire-in-the-hole},
    which yields the claim.    
\end{proof}

Theorem~\ref{th:jinv-in} also implies Karpenko's Theorem~\cite[Cr.~82.3]{EKM} on the splitting pattern of quadrics in $I^n(k)$ of dimension less than $2^{n+1}$. 
Let  $k=k_0\subseteq k_1\subseteq\ldots\subseteq k_h$  be the generic splitting tower of $q$. 
 Consider the splitting pattern of $q$, i.e.\ the set of (absolute) higher Witt indices $\mathfrak j_t=\iw((q_{k_{t}})_{\an})$ of $q$~\cite[\S25]{EKM}. 
\begin{Cr}[Karpenko]
\label{cr:In-SP}
Let $q\in I^n(k)$ be an anisotropic form of dimension $2d+2=2^{n+1}-2^{i+1}$.
Then $h=n-i$ and $\mathfrak j_t(q)=2^i(2^t-1)$ for $0\leq t\leq n-i$.
\end{Cr}
\begin{proof}
It follows from Theorem~\ref{th:jinv-in} together with~\cite[Prop.~88.8]{EKM} that
$$
\{2^{n}-2^{i}-1,2^n-2^{i+1}-1,\ldots,2^{n-1}-1\}\subseteq\{d-\mathfrak j_0(q),d-\mathfrak j_1(q),\ldots,d-\mathfrak j_{h-1}(q)\}.
$$
This implies that 
  \textsl{all} possible dimensions of quadratic forms in $I^n$ smaller than $2^{n+1}-2^{i+1}$ listed in Theorem~\ref{th:holes} 
  appear among the numbers $\dim q_t=2(d-\mathfrak j_t(q)+1)$.
  These dimensions, in turn, determine the Witt indices. 
\end{proof}

\subsection{EDI of quadrics in $I^n$}

As another corollary of Theorem~\ref{th:jinv-in} we compute the EDI of quadratic forms in $I^n(k)$ of  dimension less than $2^{n+1}$, see Section~\ref{sec:prelim-EDI}. 
It turns out that, similar to the $J$-invariant, EDI of such an anisotropic quadratic form is determined solely by its dimension.

\begin{Cr}
\label{cr:EDI-In}
Let $q\in I^n(k)$ be an anisotropic quadratic form of dimension $2d+2=2^{n+1}-2^{i+1}$ for some $i\in\{0,\ldots,n-1\}$. Then $\mathrm{EDI}(Q,d-t)$ coincides with the complement of the union
$$
\bigcup_{j=i}^{n-1}\{s\in\ZZ\mid 2^n-2^j-1\leq s\leq 2^n-2^j-1+t\}
$$
inside the set $\{s\in\ZZ\mid t\leq s\leq d+t\}$.
\end{Cr}

\begin{Ex}
One can visualize the elementary discrete invariant as a square with $(d+1)\times (d+1)$ nodes according to~\cite[Def.~2.3]{Vish-u-inv}. The rows of this square are numbered from bottom to top by the numbers between $0$ and $d$, and the $t$-th row corresponds to $\mathrm{EDI}(Q,t)$. The nodes in the $t$-th row are numbered by integers between $D-d-t$ and $D-t$, and the number decreases from left to right. The $j$-th node of the $t$-th row is drawn as a filled circle 
if $j\in\mathrm{EDI}(Q,t)$, and as a hollow circle otherwise.
 
Then the EDI of a $30$-dimensional anisotropic form from $I^4$ looks as follows. 
\begin{center}
\begin{tikzpicture}
\filldraw [white] (-0.3,0) circle (1pt);
\filldraw [black] (0,0) circle (2pt);
\filldraw [white] (0,0) circle (1pt);
\filldraw [black] (0.5,0) circle (2pt);
\filldraw [white] (0.5,0) circle (1pt);
\filldraw [black] (1,0) circle (2pt);
\filldraw [white] (1,0) circle (1pt);
\filldraw [black] (1.5,0) circle (2pt);
\filldraw [white] (1.5,0) circle (1pt);
\filldraw [black] (2,0) circle (2pt);
\filldraw [white] (2,0) circle (1pt);
\filldraw [black] (2.5,0) circle (2pt);
\filldraw [white] (2.5,0) circle (1pt);
\filldraw [black] (3,0) circle (2pt);
\filldraw [white] (3,0) circle (1pt);
\filldraw [black] (3.5,0) circle (2pt);
\filldraw [white] (3.5,0) circle (1pt);
\filldraw [black] (4,0) circle (2pt);
\filldraw [white] (4,0) circle (1pt);
\filldraw [black] (4.5,0) circle (2pt);
\filldraw [white] (4.5,0) circle (1pt);
\filldraw [black] (5,0) circle (2pt);
\filldraw [white] (5,0) circle (1pt);
\filldraw [black] (5.5,0) circle (2pt);
\filldraw [white] (5.5,0) circle (1pt);
\filldraw [black] (6,0) circle (2pt);
\filldraw [white] (6,0) circle (1pt);
\filldraw [black] (6.5,0) circle (2pt);
\filldraw [white] (6.5,0) circle (1pt);
\filldraw [black] (7,0) circle (2pt);
\filldraw [white] (7,0) circle (1pt);
\filldraw [black] (0,0.5) circle (2pt);
\filldraw [white] (0,0.5) circle (1pt);
\filldraw [black] (0.5,0.5) circle (2pt);
\filldraw [white] (0.5,0.5) circle (1pt);
\filldraw [black] (1,0.5) circle (2pt);
\filldraw [white] (1,0.5) circle (1pt);
\filldraw [black] (1.5,0.5) circle (2pt);
\filldraw [white] (1.5,0.5) circle (1pt);
\filldraw [black] (2,0.5) circle (2pt);
\filldraw [white] (2,0.5) circle (1pt);
\filldraw [black] (2.5,0.5) circle (2pt);
\filldraw [white] (2.5,0.5) circle (1pt);
\filldraw [black] (3,0.5) circle (2pt);
\filldraw [white] (3,0.5) circle (1pt);
\filldraw [black] (3.5,0.5) circle (2pt);
\filldraw [white] (3.5,0.5) circle (1pt);
\filldraw [black] (4,0.5) circle (2pt);
\filldraw [white] (4,0.5) circle (1pt);
\filldraw [black] (4.5,0.5) circle (2pt);
\filldraw [white] (4.5,0.5) circle (1pt);
\filldraw [black] (5,0.5) circle (2pt);
\filldraw [white] (5,0.5) circle (1pt);
\filldraw [black] (5.5,0.5) circle (2pt);
\filldraw [white] (5.5,0.5) circle (1pt);
\filldraw [black] (6,0.5) circle (2pt);
\filldraw [white] (6,0.5) circle (1pt);
\filldraw [black] (6.5,0.5) circle (2pt);
\filldraw [white] (6.5,0.5) circle (1pt);
\filldraw [black] (7,0.5) circle (2pt);
\filldraw [white] (7,0.5) circle (1pt);
\filldraw [black] (0,1) circle (2pt);
\filldraw [white] (0,1) circle (1pt);
\filldraw [black] (0.5,1) circle (2pt);
\filldraw [white] (0.5,1) circle (1pt);
\filldraw [black] (1,1) circle (2pt);
\filldraw [white] (1,1) circle (1pt);
\filldraw [black] (1.5,1) circle (2pt);
\filldraw [white] (1.5,1) circle (1pt);
\filldraw [black] (2,1) circle (2pt);
\filldraw [white] (2,1) circle (1pt);
\filldraw [black] (2.5,1) circle (2pt);
\filldraw [white] (2.5,1) circle (1pt);
\filldraw [black] (3,1) circle (2pt);
\filldraw [white] (3,1) circle (1pt);
\filldraw [black] (3.5,1) circle (2pt);
\filldraw [white] (3.5,1) circle (1pt);
\filldraw [black] (4,1) circle (2pt);
\filldraw [white] (4,1) circle (1pt);
\filldraw [black] (4.5,1) circle (2pt);
\filldraw [white] (4.5,1) circle (1pt);
\filldraw [black] (5,1) circle (2pt);
\filldraw [white] (5,1) circle (1pt);
\filldraw [black] (5.5,1) circle (2pt);
\filldraw [white] (5.5,1) circle (1pt);
\filldraw [black] (6,1) circle (2pt);
\filldraw [white] (6,1) circle (1pt);
\filldraw [black] (6.5,1) circle (2pt);
\filldraw [white] (6.5,1) circle (1pt);
\filldraw [black] (7,1) circle (2pt);
\filldraw [white] (7,1) circle (1pt);
\filldraw [black] (0,1.5) circle (2pt);
\filldraw [white] (0,1.5) circle (1pt);
\filldraw [black] (0.5,1.5) circle (2pt);
\filldraw [white] (0.5,1.5) circle (1pt);
\filldraw [black] (1,1.5) circle (2pt);
\filldraw [white] (1,1.5) circle (1pt);
\filldraw [black] (1.5,1.5) circle (2pt);
\filldraw [white] (1.5,1.5) circle (1pt);
\filldraw [black] (2,1.5) circle (2pt);
\filldraw [white] (2,1.5) circle (1pt);
\filldraw [black] (2.5,1.5) circle (2pt);
\filldraw [white] (2.5,1.5) circle (1pt);
\filldraw [black] (3,1.5) circle (2pt);
\filldraw [white] (3,1.5) circle (1pt);
\filldraw [black] (3.5,1.5) circle (2pt);
\filldraw [white] (3.5,1.5) circle (1pt);
\filldraw [black] (4,1.5) circle (2pt);
\filldraw [white] (4,1.5) circle (1pt);
\filldraw [black] (4.5,1.5) circle (2pt);
\filldraw [white] (4.5,1.5) circle (1pt);
\filldraw [black] (5,1.5) circle (2pt);
\filldraw [white] (5,1.5) circle (1pt);
\filldraw [black] (5.5,1.5) circle (2pt);
\filldraw [white] (5.5,1.5) circle (1pt);
\filldraw [black] (6,1.5) circle (2pt);
\filldraw [white] (6,1.5) circle (1pt);
\filldraw [black] (6.5,1.5) circle (2pt);
\filldraw [white] (6.5,1.5) circle (1pt);
\filldraw [black] (7,1.5) circle (2pt);
\filldraw [white] (7,1.5) circle (1pt);
\filldraw [black] (0,2) circle (2pt);
\filldraw [white] (0,2) circle (1pt);
\filldraw [black] (0.5,2) circle (2pt);
\filldraw [white] (0.5,2) circle (1pt);
\filldraw [black] (1,2) circle (2pt);
\filldraw [white] (1,2) circle (1pt);
\filldraw [black] (1.5,2) circle (2pt);
\filldraw [white] (1.5,2) circle (1pt);
\filldraw [black] (2,2) circle (2pt);
\filldraw [white] (2,2) circle (1pt);
\filldraw [black] (2.5,2) circle (2pt);
\filldraw [white] (2.5,2) circle (1pt);
\filldraw [black] (3,2) circle (2pt);
\filldraw [white] (3,2) circle (1pt);
\filldraw [black] (3.5,2) circle (2pt);
\filldraw [white] (3.5,2) circle (1pt);
\filldraw [black] (4,2) circle (2pt);
\filldraw [white] (4,2) circle (1pt);
\filldraw [black] (4.5,2) circle (2pt);
\filldraw [white] (4.5,2) circle (1pt);
\filldraw [black] (5,2) circle (2pt);
\filldraw [white] (5,2) circle (1pt);
\filldraw [black] (5.5,2) circle (2pt);
\filldraw [white] (5.5,2) circle (1pt);
\filldraw [black] (6,2) circle (2pt);
\filldraw [white] (6,2) circle (1pt);
\filldraw [black] (6.5,2) circle (2pt);
\filldraw [white] (6.5,2) circle (1pt);
\filldraw [black] (7,2) circle (2pt);
\filldraw [white] (7,2) circle (1pt);
\filldraw [black] (0,2.5) circle (2pt);
\filldraw [white] (0,2.5) circle (1pt);
\filldraw [black] (0.5,2.5) circle (2pt);
\filldraw [white] (0.5,2.5) circle (1pt);
\filldraw [black] (1,2.5) circle (2pt);
\filldraw [white] (1,2.5) circle (1pt);
\filldraw [black] (1.5,2.5) circle (2pt);
\filldraw [white] (1.5,2.5) circle (1pt);
\filldraw [black] (2,2.5) circle (2pt);
\filldraw [white] (2,2.5) circle (1pt);
\filldraw [black] (2.5,2.5) circle (2pt);
\filldraw [white] (2.5,2.5) circle (1pt);
\filldraw [black] (3,2.5) circle (2pt);
\filldraw [white] (3,2.5) circle (1pt);
\filldraw [black] (3.5,2.5) circle (2pt);
\filldraw [white] (3.5,2.5) circle (1pt);
\filldraw [black] (4,2.5) circle (2pt);
\filldraw [white] (4,2.5) circle (1pt);
\filldraw [black] (4.5,2.5) circle (2pt);
\filldraw [white] (4.5,2.5) circle (1pt);
\filldraw [black] (5,2.5) circle (2pt);
\filldraw [white] (5,2.5) circle (1pt);
\filldraw [black] (5.5,2.5) circle (2pt);
\filldraw [white] (5.5,2.5) circle (1pt);
\filldraw [black] (6,2.5) circle (2pt);
\filldraw [white] (6,2.5) circle (1pt);
\filldraw [black] (6.5,2.5) circle (2pt);
\filldraw [white] (6.5,2.5) circle (1pt);
\filldraw [black] (7,2.5) circle (2pt);
\filldraw [white] (7,2.5) circle (1pt);
\filldraw [black] (0,3) circle (2pt);
\filldraw [white] (0,3) circle (1pt);
\filldraw [black] (0.5,3) circle (2pt);
\filldraw [white] (0.5,3) circle (1pt);
\filldraw [black] (1,3) circle (2pt);
\filldraw [white] (1,3) circle (1pt);
\filldraw [black] (1.5,3) circle (2pt);
\filldraw [white] (1.5,3) circle (1pt);
\filldraw [black] (2,3) circle (2pt);
\filldraw [white] (2,3) circle (1pt);
\filldraw [black] (2.5,3) circle (2pt);
\filldraw [white] (2.5,3) circle (1pt);
\filldraw [black] (3,3) circle (2pt);
\filldraw [white] (3,3) circle (1pt);
\filldraw [black] (3.5,3) circle (2pt);
\filldraw [white] (3.5,3) circle (1pt);
\filldraw [black] (4,3) circle (2pt);
\filldraw [white] (4,3) circle (1pt);
\filldraw [black] (4.5,3) circle (2pt);
\filldraw [white] (4.5,3) circle (1pt);
\filldraw [black] (5,3) circle (2pt);
\filldraw [white] (5,3) circle (1pt);
\filldraw [black] (5.5,3) circle (2pt);
\filldraw [white] (5.5,3) circle (1pt);
\filldraw [black] (6,3) circle (2pt);
\filldraw [white] (6,3) circle (1pt);
\filldraw [black] (6.5,3) circle (2pt);
\filldraw [white] (6.5,3) circle (1pt);
\filldraw [black] (7,3) circle (2pt);
\filldraw [white] (7,3) circle (1pt);
\filldraw [black] (0,3.5) circle (2pt);
\filldraw [white] (0,3.5) circle (1pt);
\filldraw [black] (0.5,3.5) circle (2pt);
\filldraw [white] (0.5,3.5) circle (1pt);
\filldraw [black] (1,3.5) circle (2pt);
\filldraw [white] (1,3.5) circle (1pt);
\filldraw [black] (1.5,3.5) circle (2pt);
\filldraw [white] (1.5,3.5) circle (1pt);
\filldraw [black] (2,3.5) circle (2pt);
\filldraw [white] (2,3.5) circle (1pt);
\filldraw [black] (2.5,3.5) circle (2pt);
\filldraw [white] (2.5,3.5) circle (1pt);
\filldraw [black] (3,3.5) circle (2pt);
\filldraw [white] (3,3.5) circle (1pt);
\filldraw [black] (3.5,3.5) circle (2pt);
\filldraw [white] (3.5,3.5) circle (1pt);
\filldraw [black] (4,3.5) circle (2pt);
\filldraw [white] (4,3.5) circle (1pt);
\filldraw [black] (4.5,3.5) circle (2pt);
\filldraw [white] (4.5,3.5) circle (1pt);
\filldraw [black] (5,3.5) circle (2pt);
\filldraw [white] (5,3.5) circle (1pt);
\filldraw [black] (5.5,3.5) circle (2pt);
\filldraw [white] (5.5,3.5) circle (1pt);
\filldraw [black] (6,3.5) circle (2pt);
\filldraw [white] (6,3.5) circle (1pt);
\filldraw [black] (6.5,3.5) circle (2pt);
\filldraw [white] (6.5,3.5) circle (1pt);
\filldraw [black] (7,3.5) circle (2pt);
\filldraw [white] (7,3.5) circle (1pt);
\filldraw [black] (0,4) circle (2pt);
\filldraw [white] (0,4) circle (1pt);
\filldraw [black] (0.5,4) circle (2pt);
\filldraw [white] (0.5,4) circle (1pt);
\filldraw [black] (1,4) circle (2pt);
\filldraw [white] (1,4) circle (1pt);
\filldraw [black] (1.5,4) circle (2pt);
\filldraw [white] (1.5,4) circle (1pt);
\filldraw [black] (2,4) circle (2pt);
\filldraw [white] (2,4) circle (1pt);
\filldraw [black] (2.5,4) circle (2pt);
\filldraw [white] (2.5,4) circle (1pt);
\filldraw [black] (3,4) circle (2pt);
\filldraw [white] (3,4) circle (1pt);
\filldraw [black] (3.5,4) circle (2pt);
\filldraw [white] (3.5,4) circle (1pt);
\filldraw [black] (4,4) circle (2pt);
\filldraw [white] (4,4) circle (1pt);
\filldraw [black] (4.5,4) circle (2pt);
\filldraw [white] (4.5,4) circle (1pt);
\filldraw [black] (5,4) circle (2pt);
\filldraw [white] (5,4) circle (1pt);
\filldraw [black] (5.5,4) circle (2pt);
\filldraw [white] (5.5,4) circle (1pt);
\filldraw [black] (6,4) circle (2pt);
\filldraw [white] (6,4) circle (1pt);
\filldraw [black] (6.5,4) circle (2pt);
\filldraw [white] (6.5,4) circle (1pt);
\filldraw [black] (7,4) circle (2pt);
\filldraw [black] (0,4.5) circle (2pt);
\filldraw [white] (0,4.5) circle (1pt);
\filldraw [black] (0.5,4.5) circle (2pt);
\filldraw [white] (0.5,4.5) circle (1pt);
\filldraw [black] (1,4.5) circle (2pt);
\filldraw [white] (1,4.5) circle (1pt);
\filldraw [black] (1.5,4.5) circle (2pt);
\filldraw [white] (1.5,4.5) circle (1pt);
\filldraw [black] (2,4.5) circle (2pt);
\filldraw [white] (2,4.5) circle (1pt);
\filldraw [black] (2.5,4.5) circle (2pt);
\filldraw [white] (2.5,4.5) circle (1pt);
\filldraw [black] (3,4.5) circle (2pt);
\filldraw [white] (3,4.5) circle (1pt);
\filldraw [black] (3.5,4.5) circle (2pt);
\filldraw [white] (3.5,4.5) circle (1pt);
\filldraw [black] (4,4.5) circle (2pt);
\filldraw [white] (4,4.5) circle (1pt);
\filldraw [black] (4.5,4.5) circle (2pt);
\filldraw [white] (4.5,4.5) circle (1pt);
\filldraw [black] (5,4.5) circle (2pt);
\filldraw [white] (5,4.5) circle (1pt);
\filldraw [black] (5.5,4.5) circle (2pt);
\filldraw [white] (5.5,4.5) circle (1pt);
\filldraw [black] (6,4.5) circle (2pt);
\filldraw [white] (6,4.5) circle (1pt);
\filldraw [black] (6.5,4.5) circle (2pt);
\filldraw [black] (7,4.5) circle (2pt);
\filldraw [black] (0,5) circle (2pt);
\filldraw [white] (0,5) circle (1pt);
\filldraw [black] (0.5,5) circle (2pt);
\filldraw [white] (0.5,5) circle (1pt);
\filldraw [black] (1,5) circle (2pt);
\filldraw [white] (1,5) circle (1pt);
\filldraw [black] (1.5,5) circle (2pt);
\filldraw [white] (1.5,5) circle (1pt);
\filldraw [black] (2,5) circle (2pt);
\filldraw [white] (2,5) circle (1pt);
\filldraw [black] (2.5,5) circle (2pt);
\filldraw [white] (2.5,5) circle (1pt);
\filldraw [black] (3,5) circle (2pt);
\filldraw [white] (3,5) circle (1pt);
\filldraw [black] (3.5,5) circle (2pt);
\filldraw [white] (3.5,5) circle (1pt);
\filldraw [black] (4,5) circle (2pt);
\filldraw [white] (4,5) circle (1pt);
\filldraw [black] (4.5,5) circle (2pt);
\filldraw [white] (4.5,5) circle (1pt);
\filldraw [black] (5,5) circle (2pt);
\filldraw [white] (5,5) circle (1pt);
\filldraw [black] (5.5,5) circle (2pt);
\filldraw [white] (5.5,5) circle (1pt);
\filldraw [black] (6,5) circle (2pt);
\filldraw [black] (6.5,5) circle (2pt);
\filldraw [black] (7,5) circle (2pt);
\filldraw [black] (0,5.5) circle (2pt);
\filldraw [white] (0,5.5) circle (1pt);
\filldraw [black] (0.5,5.5) circle (2pt);
\filldraw [white] (0.5,5.5) circle (1pt);
\filldraw [black] (1,5.5) circle (2pt);
\filldraw [white] (1,5.5) circle (1pt);
\filldraw [black] (1.5,5.5) circle (2pt);
\filldraw [white] (1.5,5.5) circle (1pt);
\filldraw [black] (2,5.5) circle (2pt);
\filldraw [white] (2,5.5) circle (1pt);
\filldraw [black] (2.5,5.5) circle (2pt);
\filldraw [white] (2.5,5.5) circle (1pt);
\filldraw [black] (3,5.5) circle (2pt);
\filldraw [white] (3,5.5) circle (1pt);
\filldraw [black] (3.5,5.5) circle (2pt);
\filldraw [white] (3.5,5.5) circle (1pt);
\filldraw [black] (4,5.5) circle (2pt);
\filldraw [white] (4,5.5) circle (1pt);
\filldraw [black] (4.5,5.5) circle (2pt);
\filldraw [white] (4.5,5.5) circle (1pt);
\filldraw [black] (5,5.5) circle (2pt);
\filldraw [white] (5,5.5) circle (1pt);
\filldraw [black] (5.5,5.5) circle (2pt);
\filldraw [black] (6,5.5) circle (2pt);
\filldraw [black] (6.5,5.5) circle (2pt);
\filldraw [black] (7,5.5) circle (2pt);
\filldraw [black] (0,6) circle (2pt);
\filldraw [white] (0,6) circle (1pt);
\filldraw [black] (0.5,6) circle (2pt);
\filldraw [white] (0.5,6) circle (1pt);
\filldraw [black] (1,6) circle (2pt);
\filldraw [white] (1,6) circle (1pt);
\filldraw [black] (1.5,6) circle (2pt);
\filldraw [white] (1.5,6) circle (1pt);
\filldraw [black] (2,6) circle (2pt);
\filldraw [white] (2,6) circle (1pt);
\filldraw [black] (2.5,6) circle (2pt);
\filldraw [white] (2.5,6) circle (1pt);
\filldraw [black] (3,6) circle (2pt);
\filldraw [black] (3.5,6) circle (2pt);
\filldraw [white] (3.5,6) circle (1pt);
\filldraw [black] (4,6) circle (2pt);
\filldraw [white] (4,6) circle (1pt);
\filldraw [black] (4.5,6) circle (2pt);
\filldraw [white] (4.5,6) circle (1pt);
\filldraw [black] (5,6) circle (2pt);
\filldraw [black] (5.5,6) circle (2pt);
\filldraw [black] (6,6) circle (2pt);
\filldraw [black] (6.5,6) circle (2pt);
\filldraw [black] (7,6) circle (2pt);
\filldraw [black] (0,6.5) circle (2pt);
\filldraw [white] (0,6.5) circle (1pt);
\filldraw [black] (0.5,6.5) circle (2pt);
\filldraw [white] (0.5,6.5) circle (1pt);
\filldraw [black] (1,6.5) circle (2pt);
\filldraw [white] (1,6.5) circle (1pt);
\filldraw [black] (1.5,6.5) circle (2pt);
\filldraw [white] (1.5,6.5) circle (1pt);
\filldraw [black] (2,6.5) circle (2pt);
\filldraw [white] (2,6.5) circle (1pt);
\filldraw [black] (2.5,6.5) circle (2pt);
\filldraw [black] (3,6.5) circle (2pt);
\filldraw [black] (3.5,6.5) circle (2pt);
\filldraw [white] (3.5,6.5) circle (1pt);
\filldraw [black] (4,6.5) circle (2pt);
\filldraw [white] (4,6.5) circle (1pt);
\filldraw [black] (4.5,6.5) circle (2pt);
\filldraw [black] (5,6.5) circle (2pt);
\filldraw [black] (5.5,6.5) circle (2pt);
\filldraw [black] (6,6.5) circle (2pt);
\filldraw [black] (6.5,6.5) circle (2pt);
\filldraw [black] (7,6.5) circle (2pt);
\filldraw [black] (0,7) circle (2pt);
\filldraw [white] (0,7) circle (1pt);
\filldraw [black] (0.5,7) circle (2pt);
\filldraw [white] (0.5,7) circle (1pt);
\filldraw [black] (1,7) circle (2pt);
\filldraw [black] (1.5,7) circle (2pt);
\filldraw [white] (1.5,7) circle (1pt);
\filldraw [black] (2,7) circle (2pt);
\filldraw [black] (2.5,7) circle (2pt);
\filldraw [black] (3,7) circle (2pt);
\filldraw [black] (3.5,7) circle (2pt);
\filldraw [white] (3.5,7) circle (1pt);
\filldraw [black] (4,7) circle (2pt);
\filldraw [black] (4.5,7) circle (2pt);
\filldraw [black] (5,7) circle (2pt);
\filldraw [black] (5.5,7) circle (2pt);
\filldraw [black] (6,7) circle (2pt);
\filldraw [black] (6.5,7) circle (2pt);
\filldraw [black] (7,7) circle (2pt);
\filldraw [white] (1.3,7.5) circle (1pt);
\end{tikzpicture}
\end{center}
\end{Ex}

\begin{proof}[Proof of Corollary~\ref{cr:EDI-In}]
First, we show that all the expected non-rational elements of EDI are indeed non-rational. 
The key result that we need is \cite[Prop.~2.5]{Vish-u-inv}: if $s\not\in\mathrm{EDI}(Q,r)$, then $s$, $s+1\not\in\mathrm{EDI}(Q,r-1)$.
We can apply it to the EDI starting from $\mathrm{EDI}(Q,d)$, 
which amounts to the previously computed $J$-invariant.
Since $2^n-2^j-1\not\in\mathrm{EDI}(Q,d)$ for $i\leq j\leq n-1$ by Theorem~\ref{th:jinv-in}, 
we conclude that the integers between $2^n-2^j-1$ and $2^n-2^j-1+t$ do not belong to $\mathrm{EDI}(Q,d-t)$ for $0\leq t\leq d$. 

It remains to prove that all the other elements of $\mathrm{EDI}(Q,d-t)$ are rational. 
The argument is essentially the same as in~\cite[Ex.~3.2]{Vish-u-inv}: we pass along the generic splitting tower of $q$
and can control the rationality of sufficiently many elements. 

Let $k=:k_0\subseteq\ldots\subseteq k_h$ denote the generic splitting tower of $q$. 
It follows from Corollary~\ref{cr:In-SP} that $\iw(q_{k_r}) = 2^i(2^r-1)$,
and therefore $l_u\in\oCht{Q_{k_r}}$ if and only if $u<2^i(2^r-1)$.  
Thus, $D-u  \in\mathrm{EDI}(Q_{k_r},0)$ if and only if $u<2^i(2^r-1)$.
By invoking again \cite[Prop.~2.5]{Vish-u-inv} we get that 
if  $s:=(D-u)-(d-t)$ satisfies  $s>2^n-2^{i+r}-1+t$, then $s\in\mathrm{EDI}(Q_{k_r},d-t)$.
Finally, a result of Vishik~\cite[Cr.~3.5]{VishGenPoint} (which is sometimes referred to as Main Tool Lemma) 
implies that $z_{s}^{\boxed{t}}\in\Cht{\overline{\OGr(d-t+1,q)}}$ is $k_r$-rational if and only if it is $k_{r-1}$-rational for $s<2^n-2^{i+r-1}-1$.
In particular, $s\in\mathrm{EDI}(Q_{k_r},d-t)$ implies that $s\in\mathrm{EDI}(Q_{},d-t)$ for $s<2^n-2^{i+r-1}-1$. Together with the previous observation, we conclude that $s\in\mathrm{EDI}(Q_{},d-t)$ whenever $2^n-2^{i+r}-1+t<s<2^n-2^{i+r-1}-1$ for some $r$.
\end{proof}

\section{Further consequences}
\label{sec:appendix}

We collect here two further consequences of the above results. After obtaining these statements,
Scully informed us that they
can also be proved by more classical methods. 
To the best of our knowledge, however, these consequences do not appear explicitly in the literature, and we record them here for completeness. In this section we assume $\char k=0$.

\subsection{Maximal orthogonal Grassmannian determines Chow motive of quadric}

\begin{Prop}
    Let $n>1$, and let $q, q' \in I^n(k)$ be anisotropic quadratic forms with $\dim q, \dim q' \le 2^{n+1}$.
    Assume that the upper motives
    of $\Gr:=\Gr(q)$ and of $\Gr':=\Gr(q')$
    are isomorphic (equivalently, that $\Gr$ and $\Gr'$ are stably birational).

    Then $\dim q = \dim q'$ and the Chow motives of $Q$ and of $Q'$ are isomorphic.
\end{Prop}
\begin{proof}
    Under the conditions of the proposition, for any field extension $E/k$ one has $J(q_E)=J(q'_E)$.
    It follows from 
    Corollary~\ref{cr:j=iw}
    that the Witt indices of $q_E$ and $q'_E$ are equal as well.
    By Vishik's criterion~\cite[Statement~1.4.1]{VishInt} (see also \cite[Criterion~0.1]{Karp_mot_eq}),
    the motives of $Q$ and $Q'$ are isomorphic.
\end{proof}
\begin{Rk}
    The conclusion of the corollary cannot be strengthened to $Q$ and $Q'$ being isomorphic.
    Izhboldin in~\cite[Cr.~4.8 and the paragraph after it]{Izh_mot} has proved that 
    for any $n\ge 3$ there exist $q,q' \in I^n(k)$  with $\dim(q) = \dim(q') = 2^{n+1}-2$
    that are not similar, but whose Chow motives are isomorphic ($q\overset{m}{\sim} q'$ in the notation of Izhboldin).
\end{Rk}

\subsection{On the binary motives in projective homogeneous varieties}

A binary summand of the motive of a projective homogeneous variety over $k$
is a motive $N$ such that $N_{\overline{k}}$ is isomorphic to a direct sum of two Tate motives $\ZZ(a)\oplus\ZZ(b)$.
The length of $N$ is the non-negative number $|a-b|$.
The main example of a binary summand is the Rost motive $R_\alpha$, for a symbol $\alpha\in \mathrm{K}^M_{n+1}(k)/2$,
constructed as a direct summand of the Pfister quadric $Q_\alpha$~\cite{Rost}. It has length $2^{n}-1$.

In fact, it is expected that any binary summand of the motive of a projective quadric
is isomorphic to the Rost motive $R_\alpha$ for some $\alpha$~\cite[Conj.~4.2.1]{Vish-quad}.
By~\cite[Th.~4.20]{Vish-quad}, binary summands in quadrics always have length $2^n-1$ for some $n\ge 1$.
In~\cite[Th.~6.9]{IzhVish} (cf.\ \cite[Th.~1.21]{LS}), Izhboldin and Vishik prove that to every binary summand of length $2^n-1$
one can associate an element $\alpha\in \mathrm{K}^M_{n+1}(k)/2$ controlling its splitting.
The above conjecture thus can be reformulated as $\alpha$ has to be a symbol.
We prove below that $\alpha$ cannot have length $2$, i.e.\ if it is not a symbol,
then it cannot be written down as a sum of two symbols.

\begin{Prop}
    Let $n>1$, let $\alpha \in \HH^{n}(k,\ZZ/2)$ be a non-zero element of length at most $2$,
    and let $R_\alpha$ be a binary Chow motive satisfying two properties:
    \begin{enumerate}
        \item $R_\alpha$ is an upper motive of a projective homogeneous variety $X_\alpha$,
        \item for a field extension $K/k$ the splitting of the motives $(R_\alpha)_K$
        is equivalent to the vanishing of $\alpha_K\in \HH^{n}(K,\ZZ/2)$.
    \end{enumerate}

    Then $\alpha$ cannot have length $2$. 
\end{Prop}
\begin{proof}
    Let $\alpha = \und{a} + \und{b}$, where $\und{a}, \und{b}$ are symbols,
    and let $q\in I^n(k)$ be the anisotropic kernel of the difference of two Pfister forms $\langle\und{a}\rangle-\langle\und{b}\rangle$.
    By construction $[q]\in I^n(k)/I^{n+1}(k)$ corresponds to $\alpha$ under the isomorphisms between $\HH^n(k,\ZZ/2)$ and $I^n(k)/I^{n+1}(k)$
    following from the Milnor conjectures.
    Note that $\dim q<2^{n+1}$, since the Pfister forms represent $1$, and hence a difference of two Pfister forms
    splits off a hyperbolic plane.

    Let $\Gr:=\Gr(q)$, and let $R$ be the upper (Chow) motive of $\Gr$. 
    Over $k(X_\alpha)$ the element $\alpha$ vanishes, and hence $q_{k(X_\alpha)}\in I^{n+1}(k(X_\alpha))$.
    By Arason--Pfister Hauptsatz, $q_{k(X_\alpha)}$ is thus split, and hence $\Gr$ and $R$ are also split. 
    Over $k(\Gr)$ the element $[q]\in I^n/I^{n+1}$ is split, and hence $\alpha$ vanishes,
    and by the assumptions the motive $R$ splits.
    It follows from the theory of upper motives that $R\simeq R_\alpha$.

    However, the rank of $R$ is determined by the $J$-invariant of $q$,
    and if $\dim q \neq 2^n$, i.e.\ if $q$ is not a general Pfister form,
    then by the computation of Theorem~\ref{th:jinv-in} the motive $R$ is never binary.
    The claim now follows.
\end{proof}

\section{Upper motives for quotients of Chow groups}

In this section by $\Ch$ we denote Chow groups with $\F p$-coefficients for a prime number $p$.

\subsection{Quotient theories and their properties}
\label{sec:rec-quot}

Let $N$ be a smooth projective variety over $k$.
Let $X\in \Sm_k$ and let $\mathrm{pr}_2\colon N\times X\rightarrow X$ be the canonical projection.
Then by the projection formula the subgroup $(\mathrm{pr}_2)_*(\Ch(N\times X))$ in $\Ch(X)$
is an ideal. 

\begin{Def}
 For $X\in\Smk$ we define $\Ch_N(X)$ as the quotient $\Ch(X)/(\mathrm{pr}_2)_*(\Ch(N\times X))$. 
Pullback and push-forward maps on $\Ch_N$ induced from $\Ch$ give it 
the structure of an oriented cohomology theory.
\end{Def}

A special case of this construction, corresponding to $N=\Spec E$ for a
quadratic field extension $E/k$, has already been used in the study of
projective homogeneous varieties under the action of unitary groups, see
~\cite{Karp-unitary,KaZh13,Fino}.
This theory was further developed into \textsl{conormed Chow groups} of~\cite{GZ,AG}, which has already proved useful in several contexts, including Karpenko's 
result on $\mathrm{Spin}_{11}$~\cite{Karp-Spin11} and the computation of Chow groups of quasi-split groups in~\cite{AG}. Another special case was considered in~\cite{KarpMerNorm}. In~\cite[Ex.~4.1]{VishIso}, Vishik introduced a more general construction of quotients of oriented cohomology theories. 

For a field extension $K/k$,
by some abuse of notation, we will denote the theory $\Ch_{N_K}$ on $\Sm_K$ also by $\Ch_N$. The restriction of scalars induces a well-defined map on quotient Chow theories $\Ch_N(X)\rightarrow \Ch_N(X_K)$ for $X\in\Smk$ in this situation. Moreover, for an irreducible $Y\in\Smk$, the surjective pullback along the generic point of $Y$ induces a well-defined surjective map $\Ch_N(X\times Y)\rightarrow\Ch_N(X_{k(Y)})$, cf.~\cite[Prop.~2.5]{LS}.

The natural projection $\Ch\rightarrow\Ch_N$ induces a specialization functor on the corresponding categories of motives, see Section~\ref{sec:cat-of-motives}. 
For a $\Ch$-motive $M$, we denote by $M_N$ its $\Ch_N$-specialization.

\begin{Lm}
\label{conorm-indec}
 Let $X$ be
a geometrically split smooth projective variety such that its Chow motive satisfies the Rost nilpotence principle. 
\begin{enumerate}
    \item 
    Let $M$ be an indecomposable direct summand of $\MCh{X}$. Then its specialization $M_N$ is also indecomposable. 
    \item 
The Krull--Schmidt principle holds for $\Mot{\Ch_N}{X}$.
\item 
If a Tate motive $\un(i)$ is a non-zero direct summand of the $\Ch_N$-motive of $X$ for some $i\in\ZZ$,
then $\un(i)$ is a direct summand of the $\Ch$-motive of $X$.
In particular, for irreducible $X$ and $M=U_\Ch(X)$ the upper motive  of $X$, if $M_N\simeq\un\sh i$, then $M\simeq\un$ and $i=0$.
\end{enumerate} 
\end{Lm}

The following proofs of (1) and (2) were obtained by the third author 
in joint work with Geldhauser and Hendrichs~\cite{GHZ}.

\begin{proof}
\phantom{a}
\begin{enumerate}
    \item 
    Since $\End(M)\rightarrow \End(M_N) $ is a surjective homomorphism of rings,
    one can lift a projector $\pi$ on $M_N$ 
    to an element $f\in \End(M)$. However, under the assumptions on $X$ some power of $f$ is a projector by \cite[Cr.~2.2]{Karp-upper}.
    The power of $f$ is also mapped to $\pi$  in $\End(M_N)$ and 
    thus every projector in  $\End(M_N)$ has a lift to a projector in $ \End(M)$, from which the claim follows.
\item By~(1) every indecomposable summand of $\Mot{\Ch_N}{X}$ is a $\Ch_N$-specialization of an indecomposable summand $M$ of $\MCh X$.
By~\cite[Lm.~2.4]{Karp-upper}, the 
endomorphism ring $\End(M)$ of $M$ as an object of $\CM_{\Ch}(k)$ 
is local, and hence 
the endomorphism ring $\End(M_N)$ of $M_N$ as an object of $\CM_{\Ch_N}(k)$ 
as its quotient is also local. 
The Krull--Schmidt principle now follows by~\cite[Ch.~I, Th.~3.6]{Bass}. 
\item 
A similar, more general claim is shown in~\cite[Prop.~6.7~(2)]{LS} for an arbitrary oriented theory instead of $\Ch_N$,
but under the assumption $\char k=0$. For $\Ch_N$ the proof works verbatim for any base field $k$.
\end{enumerate}
\end{proof}

\begin{Def}
A smooth $k$-variety $X$ is called $p$-\textsl{isotropic}, if it has a $0$-cycle of degree $1\in\F p$, and $p$-\textsl{anisotropic} otherwise.
\end{Def}

\begin{Ex}
    If $N$ 
    is $p$-isotropic,
    then $\Ch_N(X)=0$ for every $X\in \Sm_k$.
\end{Ex}

\begin{Lm}
\label{lm:M_N=0}
For an irreducible smooth projective variety $X$, 
the following are equivalent:
\begin{enumerate}
    \item 
    $N_{k(X)}$ 
    is $p$-isotropic; 

    \item $\Ch_N(X)=0$;

    \item 
    $\Mot{\Ch_N}{X}=0$.
    \item 
    There exists an upper projector $p\in\Ch(X\times X)$ such that its $\Ch_N$-specialization is zero.  
\end{enumerate}
\end{Lm}
\begin{proof}
(1)$\Rightarrow$(2).
Let $l_0$ denote a $0$-cycle of degree $1$ in $\Ch_0(N_{k(X)})$, and let $\xi$ be a lift of $l_0$ under the surjective pullback $\Ch_{\dim X}(N\times X)\rightarrow\Ch_0(N_{k(X)})$. 
For $\alpha:=(\mathrm{pr}_2)_*(\xi)\in \Ch^0(X)$, its pullback to the generic point of $X$ equals $\deg(l_0)=1$ by transversal base change for Chow groups, 
thus $\alpha$ is the identity element of the ring $\Ch(X)$, cf.~\cite[Lm.~75.1]{EKM}. 
Clearly, if the identity element of $\Ch_N(X)$ is zero, then $\Ch_N(X)$ is the zero ring.

(2)$\Rightarrow$(3). It suffices to show that $\Ch_N(X\times X)=0$,
however, it is a module over $\Ch_N(X)$ 
(via the pullback map along any of the natural projections $\mathrm{pr}\colon X\times X\rightarrow X$),
which is the zero ring by the assumption.

(3)$\Rightarrow$(4). 
Take $p=\Delta_X$, which is an upper projector.

(4)$\Rightarrow$(1). 
Let $\xi\in\Ch_{\dim X}(N\times X\times X)$ be an element such that its push-forward to $\Ch_{\dim X}(X\times X)$ is an upper projector~$p$.
We claim that the push-forward of $\xi_{N\times k(X)\times X}$ to $\Ch_0(N_{k(X)})$, denoted $l_0$, has degree $1$.
This follows by using the transversal base change property of Chow groups in the following diagram.
\begin{center}
    \begin{tikzcd}
        N\times X\times X \arrow[d, ""] & N\times k(X)\times X \arrow[d, ""]\arrow[r, ""]\arrow[l, hook', ""]& N_{k(X)} \arrow[d, ""]\\
        X\times X  & k(X)\times X\arrow[r, ""]\arrow[l, hook', ""]& \Spec k(X)
    \end{tikzcd}\qquad
        \begin{tikzcd}
        \xi \arrow[d, |->] \arrow[r,  |->] & \xi_{N\times k(X)\times X} \arrow[d,  |->]\arrow[r, |->, ""]& l_0 \arrow[d, ""]\\
        p \arrow[r, |->, ""]  & p_{k(X)\times X} \arrow[r, |->, ""]& 1
    \end{tikzcd}
\end{center}
\end{proof}

\begin{Lm}
\label{lm:n-wtn}
Let $\wt N$ be a smooth projective irreducible variety such that $N_{k(\wt N)}$ 
is $p$-isotropic. 
Then the natural quotient map $\Ch\rightarrow\Ch_N$ factors through $\Ch_{\wt N}$, inducing the morphism of theories: 
\begin{center}
    \begin{tikzcd}
        &\Ch\arrow[rd, two heads, ""]\arrow[ld, two heads, ""]& \\
        \Ch_{\wt N}\arrow[rr, dashed, two heads, ""]& &\Ch_{N}.
    \end{tikzcd}
\end{center}
\end{Lm}
\begin{proof}
Let $l_0\in \Ch_0(N_{k(\wt N)})$ be a $0$-cycle of degree $1$,
and let $\zeta\in\Ch_{\dim \wt{N}}(N\times \wt{N})$ be an element whose restriction is $l_0$.
We claim that for every $X\in\Smk$
the pullback $\xi$ of $\zeta$ to $\Ch(N\times \wt{N}\times X)$ is mapped to $1$ under the push-forward map to $\Ch(\wt{N}\times X)$.
This follows by using the transversal base change property of Chow groups in the following diagram. 
\begin{center}
    \begin{tikzcd}
        N_{k(\wt N)}\arrow[r, hook, ""] \arrow[d, ""]&N\times \wt N \arrow[d, "\mathrm{pr}_{2}"] & N\times \wt N\times X \arrow[d, "\mathrm{pr}_{23}"] \arrow[l,  ""]&\\
        \Spec k(\wt N)\arrow[r, hook, ""]&\wt N  & \wt N\times X \arrow[l, ""]& 
    \end{tikzcd}
    \begin{tikzcd}
        l_0  \arrow[d, |->, ""]& \zeta \arrow[l,|->] \arrow[d, |->, ""] \arrow[r, |->, ""]& \xi  
        \arrow[d, |->, ""] &\\
       1 &1_{\wt N} \arrow[l, |->]  \arrow[r, |->, ""]& 1_{\wt N\times X} & 
    \end{tikzcd}
\end{center}
With the above claim and applying the projection formula, 
we get that the push-forward map $(\mathrm{pr}_{23})_*$ is surjective on $\Ch$. 
Therefore $(\mathrm{pr}_{2})_*(\Ch(\wt{N}\times X))=(\mathrm{pr}_{3})_*(\Ch(N\times \wt{N}\times X))$ as subgroups of $\Ch(X)$,
where $\mathrm{pr}_{3}\colon N\times \wt{N}\times X \to X$ is the canonical projection.
However, $\mathrm{pr}_{3}$ factors through the projection $N\times X\to X$, and therefore 
$(\mathrm{pr}_{2})_*(\Ch(\wt{N}\times X))$ is a subgroup of $(\mathrm{pr}_{2})_*(\Ch(N\times X))$, from which the claim follows.
\end{proof}

The following result was also independently obtained in~\cite{oliver-thesis}.

\begin{Cr}
\label{cr:Ch_N=Ch_wtN}
If both $N_{k(\wt N)}$ and $\wt N_{k(N)}$ 
are $p$-isotropic, 
then $\Ch_N=\Ch_{\wt N}$
(as quotients of $\Ch$).

In particular, $\Ch_N$ depends only on the stably birational class of $N$.
\end{Cr}

\subsection{Generically split varieties with respect to $\Ch_N$-theory}
\label{sec:shells}
In this section, let $N$ be a smooth projective $p$-anisotropic variety.  
\begin{Def}
\label{def:chn-gen-split}
We say that a smooth projective variety $X$ is $\Ch_N$-\textsl{generically split} if the $\Ch_N$-motive of $X$ 
is non-zero and 
splits over the function field $k(X)$, i.e.\ decomposes as a direct sum of 
Tate motives. 
\end{Def}
Note that if $X$ is $\Ch_N$-generically split, 
then $N_{k(X)}$ is $p$-anisotropic by Lemma~\ref{lm:M_N=0}, in particular, the Tate motives appearing in the decomposition of the $\Ch_N$-motive of  ${X_{k(X)}}$ are non-zero.

Let $G$ be a semisimple algebraic group over $k$. Following~\cite{Karp-upper-outer,Karp-poincare}, in this section we make the following assumption on $G$.

\begin{Assumption}
\label{ass:outer}
There exists a finite $p$-primary Galois field extension 
$E/k$ such that the group $G_E$ 
is of inner type. 
\end{Assumption}

For a quadratic form $q$ over $k$ with non-trivial discriminant $\delta$, the group $G=\SO(q)$ satisfies the above condition for the discriminant extension $E=k(\sqrt{\delta})$. Similarly, the product of finitely many special orthogonal groups 
satisfies the assumption.

The main result of this section is the 
following analogue of Proposition~\ref{gen-split}\,(i). 
Section~\ref{sec:EDI_N} is devoted to the corresponding analogue of Proposition~\ref{gen-split}\,(ii).

\begin{Th}
\label{th:poly-iden}
Let $G$ satisfy~\ref{ass:outer}, 
and let 
$X$ be a $\Ch_N$-generically split projective $G$-homogeneous variety. 
Let $U$ denote the $\Ch_N$-specialization of the upper Chow motive $U_{\Ch}(X)$ of $X$. Let $K=k(X)$ and denote by $\overline{\Ch_N}(X)$ the subring of $k$-rational elements in $\Ch_N(X_{K})$.

Then the $\Ch_N$-motive of $X$ decomposes as a sum of Tate twists of $U$ and the following polynomial identity holds:
$$
P(\Ch_N(X_{K}),\,t)=P(\Ch_N(U_{K}),\,t)\cdot P(\overline{\Ch_N}^{\,*}(X),\,t).
$$
\end{Th}

Under Assumption~\ref{ass:outer}, the following classification of possible motivic summands of a projective $G$-homogeneous variety $X$ is established by Karpenko.

\begin{Th}[{\cite[Th.~1.1]{Karp-upper-outer}}]
\label{th:karp-upper-outer}
Under Assumption~\ref{ass:outer}, for the Chow theory $\Ch$ with $\F p$-coefficients, 
and $M$ an indecomposable motivic summand of $\MCh{X}$, there exists an intermediate field extension $E/L/k$ and a projective $G_L$-homogeneous variety $Y$ such that $M$ is isomorphic to a Tate twist of the upper $\Ch$-motive $U_{\Ch}(Y)$ of $Y$ (considered as a variety over $k$).
\end{Th}

\begin{Prop}
\label{prop:only-upper}
Let $X$ be a  $\Ch_N$-generically split projective $G$-homogeneous variety.
Let $U_{\Ch}(Y)\sh i$ be a 
direct summand of $\M_{\Ch}(X)$ for some $G_L$-homogeneous variety $Y$ over a finite separable field extension $L\supseteq k$ and $i\in\ZZ$. 
If $U_{\Ch}(Y)\ncong U_{\Ch}(X)$, then $U_{\Ch}(Y)_N=0$.

In particular, if $G$ satisfies~\ref{ass:outer}, then the $\Ch_N$-motive of $X$ decomposes as a direct sum of Tate twists of $\Ch_N$-specializations of its upper Chow motive $U_{\Ch}(X)$. 
\end{Prop}
\begin{proof}
Note that $U_{\Ch}(X)_{k(Y)}$ has a Tate summand $\un(0)$,
since the existence of a Tate summand $\un\sh i$ 
in $\M_{\Ch}(X)$ implies that $\deg \Ch_0(X_{k(Y)})\to \F{p}$ is non-zero (see e.g.~\cite[Lm.~2.2]{DCQM}). 
This has two consequences:
\begin{enumerate}[label=(\alph*)]
    \item 
    $U_{\Ch}(Y)_{k(X)}$ has no Tate summands, as otherwise  the upper motives $U_{\Ch}(X)$ and $U_{\Ch}(Y)$
would be isomorphic by Proposition~\ref{prop:upper-iso};
\item 
the map  $\Ch(N_{k(Y)})\to \Ch(N_{k(X\times Y)})$ is an isomorphism
by~\cite[Lm.~2.9]{KarpMer_norm}.
\end{enumerate}
On the other hand, by the assumption on the motive of $X$ 
the $\Ch_N$-specialization of 
the motive $U_{\Ch}(Y)_{k(X)}$ splits. 
By Lemma~\ref{conorm-indec}\,(3) and 
(a) above we conclude that $(U_{\Ch}(Y)_{k(X)})_N$ is zero. 
Therefore  $N_{k(X\times Y)}$ has a zero cycle of degree $1$ by Lemma~\ref{lm:M_N=0}.
However, by  
(b) above $N_{k(Y)}$ has a zero cycle of degree $1$,
and again by Lemma~\ref{lm:M_N=0} the motive $U_{\Ch}(Y)_N$ is zero.

Finally, the claim about the $\Ch_N$-motive of $X$ follows now by Theorem~\ref{th:karp-upper-outer}. 
\end{proof}

Recall that for a projective $G$-homogeneous variety $X$, the \textit{first shell} is defined in~\cite[Def.~4.1, Ex.~4.2]{GPS} as the set of $k(X)$-rational homogeneous elements $a\in \Cht{{\overline X}}$ such that there exists a $k(X)$-rational element $b\in \Cht{{\overline X}}$ satisfying $\deg(ab)=1\in\F p$.

Let $M$ be a geometrically split motive such that $\overline{M}\simeq\un\sh i\oplus\bigoplus_{j\in\mathcal J}\un\sh j$ for some multiset $\mathcal J$ of integers $j>i$. 
If $M$ is a direct summand of $\MCh X$, then non-zero elements of $\Ch^i(M_{\overline k})$ inside $\Ch(X_{\overline k})$ are called \textsl{generic points} of $M$~\cite[Def.~3.3]{GPS}. 

\begin{Prop}[{\cite[Cr.~4.11]{GPS}}]
\label{prop:GPS-shells}
For a projective $G$-homogeneous variety $X$, and a $k$-rational element $r$ from the first shell of $X$, 
there exists a motivic summand $M$ of $\MCh{X}$ with a generic point $r$,
isomorphic to a Tate twist of $U_{\Ch}(X)$. 
\end{Prop}

\begin{proof}
The result is proved in~\cite[Cr.~4.11]{GPS} for $G$ of inner type. Moreover, the partial case of~\cite[Th.~4.10]{GPS} stated for the first shell and needed for~\cite[Cr.~4.11]{GPS} remains valid for an arbitrary semisimple group $G$. Indeed, in the notation of~\cite[Th.~4.10]{GPS}, for $l=0$ we have $Y=X$ and $M\simeq N\simeq U_{\Ch}(X)$ by definition of the first shell, therefore the first two sentences of~\cite[Proof of Th.~4.10]{GPS} can be skipped, and the rest of the argument can be repeated verbatim. 
\end{proof}

\begin{Prop}
\label{prop:shells}
Assume that $X$ is a $\Ch_N$-generically split projective homogeneous $G$-variety. Let $U=U_\Ch(X)$ be its upper Chow motive, and let $K=k(X)$.
    Then the subring of $k$-rational elements in $\Ch_N(U_K)$ is a one-dimensional $\F p$-vector space, concentrated in codimension $0$ and generated by the identity element of $\Ch_N(X_K)$.
\end{Prop}
\begin{proof}
Let $r'$ be a non-zero $k$-rational homogeneous element of $\Ch_N(U_K)$ and let $r\in\Ch(U_K)$ be its $k$-rational homogeneous lift. 
Since the $\Ch_N$-motive of $X_K$ is split, there exists an element $b'\in\Ch_N(X)$ projecting to one of the Tate summands, such that $\deg(r'b')=1$.
Lifting $b'$ to $\Ch(X)$, we obtain a $K$-rational element $b$ such that $\deg(rb)=1$.
 This implies that $r$ lies in the first shell of $X$.

Then by Proposition~\ref{prop:GPS-shells}, 
there exists a motivic summand $M$ of $\MCh{X}$ isomorphic to a Tate twist of $U$ with a generic point $r$. 
Since $r\neq0$ lies in the intersection of Chow groups of indecomposable motives $U$ and $M$, these motives are in fact isomorphic by Lemma~\ref{lm:details}. This implies that $r$ is in fact a generic point of $U$, in particular $r\in\Ch^0(U_K)=\Ch^0(X_K)\simeq \F p$. 
\end{proof}

\begin{proof}[Proof of Theorem~\ref{th:poly-iden}]
    The decomposition of the $\Ch_N$-motive of $X$ as a sum of Tate twists of $U$ follows from Proposition~\ref{prop:only-upper}.
    Let $\mc I$ denote a multiset such that 
    \begin{equation}\label{eq:mot_decompos_ChN_upper}
        \Mot{\Ch_N}{X}\cong \oplus_{i\in \mc I} U(i).
    \end{equation}
    By Proposition~\ref{prop:shells}, $P(\overline{\Ch_N}^{\,*}(X), t) = \sum_{i\in \mc{I}} t^i$,
    and the claim follows by taking the base change of \eqref{eq:mot_decompos_ChN_upper} to $K$ and computing the Poincar\'e polynomials.
\end{proof}

\section{Quotients of Chow rings of orthogonal Grassmannians}
\label{sec:EDI_N}

The goal of this section is to introduce a new discrete invariant of quadratic forms,
the $J$-invariant of intermediate Grassmannians~$J(i,q)$.

Let $q$ be a quadratic form over $k$ with trivial discriminant, and let $\Gr$ be the connected component of its maximal orthogonal Grassmannian. 
The variety $\Gr$ is generically split, which has two useful consequences. 
First, 
its Chow motive decomposes as a direct sum of twists of its upper motive $U$. 
Second, the decomposition, i.e.\ essentially  the Poincaré polynomial of \Cht{U}, 
can be described solely by the rational cycles on $\Gr$. These properties make the theory of the $J$-invariant of $q$
a convenient framework to work with the Chow motive of $\Gr$, see Section~\ref{sec:J-invariant}.

An intermediate orthogonal Grassmannian $Y=\OGr(i,q)$, where $2i < \dim q -1$, is, in general, not generically split,
and it is not enough to compute the rational cycles on $Y$ in order to describe its motivic decomposition. 
The upper motive $U$ of $Y$ and the Poincaré polynomial of $\Ch(U)$ are also less well understood.

The motive of $Y$ decomposes as the sum of Tate twists of its upper motive and of the upper motives of orthogonal Grassmannians $\OGr(j,q)$, $j>i$. 
The idea that we pursue is that by killing the motives of these ``higher'' orthogonal Grassmannians the situation becomes 
similar
to that of the maximal Grassmannian.

We consider the category of $\Ch_N$-motives for $N=\OGr(i+1,q)$. In Lemma~\ref{lm:X_K-split} we show that, if the Witt index of $q$ equals $i$, then with this choice of $N$, the $\Ch_N$-motives of all orthogonal Grassmannians associated with $q$ become split (we do not need $q$ to be completely split, as in the case of classical Chow motives). 

More generally, assume that $i$ belongs to the splitting pattern of $q$. Since the Witt index of $q$ over the function field $K=k(Y)$ equals $i$, the field $K$ can be viewed as an analogue of a splitting field of $q$ when working with $\Ch_N$-motives instead of classical Chow motives.
Most importantly, the variety $Y$ is generically split for the $\Ch_N$-theory (see Corollary \ref{Cr:Y-gen-split}).

Now by Theorem~\ref{th:poly-iden},
to describe the $\Ch_N$-motive of $Y$ it is enough to compute $\Ch_N(Y_K)$, 
and study the subring of $k$-rational elements in it, similar to the case of the $J$-invariant.
We compute the ring  $\Ch_N(Y_K)$ in Theorem~\ref{th:Ch_N-split}, and use the rational cycles in it
to define the analogue of the $J$-invariant for $Y$, the $i$-th intermediate $J$-invariant $J(i,q)$ (Section~\ref{sec:def-J(i,q)}).

\textbf{Notation.} 
In this section $\Ch$ denotes the Chow rings with $\F 2$-coefficients, 
$q$ is a  quadratic form over $k$ of dimension $\dim q=D+2$, $d= \lfloor\frac{D}{2}\rfloor$. 
Throughout this section we fix an integer $i\leq d$,  
and denote by $Y=\OGr(i,q)$ and $N=\OGr(i+1,q)$.

\subsection{Quotients of Chow rings in the split case}
The following lemma shows that a quadratic form with Witt index $i$ corresponds to the split case in $\Ch_N$-theory.

\begin{Lm}
\label{lm:X_K-split}
Let $q$ be a quadratic form with $\iw(q)=i$  and let 
$X=\OGr(j,q)$ for $j\leq i$. Then
\begin{enumerate}

    \item 
The Chow motive of $X$  is isomorphic to a direct sum $T\oplus M$, where $T$ is a direct sum of Tate motives and 
$M_N=0$. In particular, the $\Ch_N$-motive of $X$ is split.
 \item 
The dimension of $\Ch^s_N(X)$ is equal to the multiplicity of the Tate summand $\un\sh{s}$ in the $\Ch$-motive of $X$.
    \item 
    The ring $\Ch_N(X)$ can be computed as a quotient of $\overline{\Ch}(X)$ modulo the image of $\Ch(N\times X)$ inside it.
\end{enumerate}

\end{Lm}
\begin{proof}

By~\cite{KarpIso}, the Chow motive of $X $ decomposes as a direct sum of $T\oplus M$,
where $T$ is a direct sum of Tate motives and $M$ is a direct sum of Tate twists of Chow motives of orthogonal Grassmannians $\OGr(j',q_{\an})$ for $j'>0$ associated with anisotropic kernel $q_{\an}$ of $q$, see also~\cite{BrosnanMot}.

Since $N$ becomes isotropic over the function field of $\OGr(j',q_{\an})$ 
if $2j'<\dim q$, or over the function field of one of its connected components if $2j'=\dim q$, 
Lemma~\ref{lm:M_N=0} implies that $\Ch_N(\OGr(j', q_{\an}))=0$, and hence $\Ch_N(M)=0$. This proves (1) and (2).

On the other hand, this implies that 
$\Ch(M)\subset \Ch(X)$ lies in the image of $\Ch(N\times X)$.
Hence, the kernel of the map $\Ch(X)\rightarrow \Ch(\overline X)$ is contained in the image of $\Ch(N\times X)$ 
(note that the kernel intersects $\Ch(T)\subset \Ch(X)$ trivially), 
and (3) follows. 
\end{proof}

\begin{Cr}
\label{Cr:Y-gen-split}
Let $q$ be a quadratic form such that $i$ belongs to the splitting pattern of $q$. Then $Y = \OGr(i,q)$ is a $\Ch_N$-generically split variety.
\end{Cr}
\begin{proof}
Note that the Witt index of $q$ over the function field $K$ of $Y$ equals $i$. Hence, by Lemma~\ref{lm:X_K-split}\,(1), the $\Ch_N$-motive is split, while $N_K$ remains anisotropic.
\end{proof}

Under the same assumptions as in the preceding corollary, we can now apply Theorem~\ref{th:poly-iden} to study the $\Ch_N$-motive of the $\Ch_N$-generically split variety $Y$. Namely, to describe the $\Ch_N$-motive of $Y$, we will investigate the subring of $k$-rational cycles in $\Ch_N(Y_K)$, where $K=k(Y)$. We first need to compute the ring $\Ch_N(Y_K)$.

\subsubsection{The $\Ch_N$-ring of $Y$ in the split case}
\label{sec:analogue-splitting}

In this section, we compute the $\Ch_N$-ring of $Y$ in the split case, see Theorem~\ref{th:Ch_N-split}.
The main ingredients of the proof are the tools developed in~~\cite[Sec.~2]{Vish-u-inv}. 

We first compute the dimension of the group $\Ch_N(Y)$ in the split case.

\begin{Lm}
\label{lm:Y_K-rank}
Assume that $\iw(q)=i$. Then 
$\dim_{\F2}\Ch_N(Y)=2^i$. 
\end{Lm}
\begin{proof}

Let $q_0=q_{\an}$ and let $q_{t+1}=q_t\perp\hyp$ for $t\in\{0,\dots,i-1\}$, in particular, $q_i=q$. Note also that $\iw(q_t)=t$.

The 
Chow motive of $\OGr(t+1,q_{t+1})$ decomposes as a direct sum of two twisted copies of the motive of $\OGr(t,q_{t})$  and one twisted  motive of 
$\OGr(t+1,q_{t})$, 
see~\cite[(2.6)]{KarpGen}.

Observe that over the function field $E$ of the $\OGr(t+1,q_{t})$, the Witt index of $q_E$ is at least 
$i+1$. 
Hence, $N =\OGr(i+1,q) $ becomes isotropic over $E$. It follows from Lemma~\ref{lm:M_N=0}, that the $\Ch_N$-motive of  $\OGr(t+1,q_{t})$ is zero.  

Therefore, the $\Ch_N$-motive of $\OGr(t+1,q_{t+1})$ is isomorphic to the direct sum of two twisted copies of the $\Ch_N$-motive of $\OGr(t,q_{t})$. Iterating this decomposition, we conclude that the
$\Ch_N$-motive of $Y=\OGr(i,q)$ decomposes as a
direct sum of $2^i$ twisted copies of the
$\Ch_N$-motive of $\OGr(0,q_0)$, which is a Tate motive.
\end{proof}

Denote by
$Z_j:=Z_j^{\boxed{i-1-d}}\in\CH^j(\overline{Y})$ defined for $D-d-i+1\leq j\leq D-i+1$, and 
$W_j:=W_j^{\boxed{i-1-d}}\in\CH^j(\overline{Y})$ for $0\leq j\leq d-i+1$, and $z_j$, $w_j$ their images in $\Ch(\overline Y)$, see Section~\ref{sec:prelim-EDI}.

\begin{Lm}
\label{lm:z2-steenrod}
One has $z_j^2=\sum_{t=0}^{d-i+1} z_{2j-t}\cdot w_t$ in $\Ch(\overline Y)$, where $z_t$ is assumed to be $0$ for $t>D-i+1$.
\end{Lm}
\begin{proof}
Apply~\cite[Prop.~2.9]{Vish-u-inv} with $m=j$ 
(the Steenrod operation $S^j$ acts on $z_j$ as $z_j^2$, see e.g.~\cite[Th.~61.13]{EKM}).
\end{proof}

Let $\mathcal I:=\{D-2(i-1),\ldots, D-(i-1)\}$, and for $\mathcal J\subseteq\mathcal I$ denote by $Z_{\mathcal J}:=\prod_{j\in\mathcal J}Z_j$ in $\CH(\overline Y)$,
and by $z_{\mathcal J}$ the image of $Z_{\mathcal J}$ in $\Ch(\overline Y)$. Recall that $Z_{\mathcal I}$ is the class of the point in $\CH(\overline Y)$~\cite[Statement~2.15]{Vish-u-inv}. By $|\mathcal J|$ we will denote the cardinality of $\mathcal J$, in particular, $|\mathcal I|=i$.

\begin{Lm}
\label{lm:mult-table-Y}
Let $\mathcal J$, $\mathcal J'\subseteq\mathcal  I$ such that $\mathcal J\cap \mathcal J'\neq\emptyset$ and $|\mathcal J|+|\mathcal J'|\leq i$, and such that $z_{\mathcal J}\cdot z_{\mathcal J'}$ 
lies in the $0$-dimensional Chow group.
Then  
$
z_{\mathcal J}\cdot z_{\mathcal J'}=0.
$
\end{Lm}
In the proof we use an argument similar to that of~\cite[Proof of Prop.~12]{Karp-isotropy}.

\begin{proof}

The claim depends only on the structure of Chow rings of split orthogonal Grassmannians, and does not depend on $q$. Therefore we may assume that $q$ is generic with trivial discriminant, in particular 
\begin{equation}
\label{eq:gen-ind}
\oCH_0(Y)=2^i\CH_0(\overline Y),
\end{equation} 
see~\cite[Ex.~1.3]{KarpMerSpin}.

For $j\in \mathcal J\cap \mathcal J'$ we have $z_j^2=\sum_{t=0}^{d-i+1} z_{2j-t}\cdot w_t$ by Lemma~\ref{lm:z2-steenrod}, 
therefore 
\begin{equation}
\label{eq:zz=sum}
z_{\mathcal J}\cdot z_{\mathcal J'}=\sum_{t=0}^{d-i+1}w_t\cdot\prod_{s=1}^{m_t} z_{j_{t,s}}
\end{equation}
where 
$m_t<|\mathcal J|+|\mathcal J'|$ for all $t$. 

It follows from~\eqref{eq:zz=sum} that $Z_{\mathcal J}\cdot Z_{\mathcal J'}-\sum_{t=0}^{d-i+1}W_t\cdot\prod_{s=1}^{m_t} Z_{j_{t,s}}=2\xi$ for some $\xi\in\CH_0(\overline Y)$. 
Since $W_t$ and $2Z_j$ are $k$-rational for all $t$ and $j$,  
and $m_t<|\mathcal J|+|\mathcal J'|\leq i$ for all $t$, the sum   $2^{i-1} \sum_{t=0}^{d-i+1}W_t\cdot\prod_{s=1}^{m_t} Z_{j_{t,s}}$ is $k$-rational.
By multiplying the last equation with $2^{i-1}$,
we conclude that 
the element $2^{i-1}Z_{\mathcal J}\cdot Z_{\mathcal J'}-2^i\xi$ is $k$-rational. 
However, by~\eqref{eq:gen-ind} $2^i\xi$ is $k$-rational as well, hence $2^{i-1}Z_{\mathcal J}\cdot Z_{\mathcal J'}$ is $k$-rational.

Assume now the opposite of the claim of the lemma, i.e.\ $z_{\mathcal J}z_{\mathcal J'}$ is non-zero in $\Ch(\overline Y)$. 
This implies that $Z_{\mathcal J}Z_{\mathcal J'}=(2u+1)Z_{\mathcal I}$ for some $u\in\mathbb Z$. 
By the previous discussion 
we get that $(2u+1)2^{i-1}Z_{\mathcal I}$ is rational,  
which 
contradicts~\eqref{eq:gen-ind}. 
\end{proof}

Until the end of this section we assume that $\iw(q)=i$. 
Recall that $z_j$ are $k$-rational for $D-2(i-1)\leq j\leq D-(i-1)$ by~\cite[Prop.~2.5]{Vish-u-inv} under this assumption. In particular, for $\mathcal J\subseteq \mathcal  I$ we can consider the classes of $z_{\mathcal J}$ in $\Ch_N(Y)$ by Lemma~\ref{lm:X_K-split}\,(3). 
We will denote these classes 
by the same letters. 

\begin{Prop}
\label{prop:z_J-ind}
The classes of $z_{\mathcal J}$ in $\Ch_N(Y)$ are linearly independent for $\mathcal J\subseteq \mathcal I$.
\end{Prop}

\begin{proof}
Since $N\times Y$ does not have $0$-cycles of odd degree under the assumption $\iw(q)=i$, 
the class of $z_{\mathcal I}\in \oCh(Y)$ is non-zero in $\Ch_N(Y)$. 

Assume that there is a relation between classes $z_{\mathcal J}$,
i.e.\ the class of $z_{\mathcal J_1}+\ldots+z_{\mathcal J_s}$ is $0$ in $\Ch_N(Y)$ for distinct $\mathcal J_t\subseteq \mathcal I$ such that $z_{\mathcal J_t}$ have the same codimension.
Without loss of generality 
assume that $|\mathcal J_1|$ is maximal among $|\mathcal J_t|$. 
Let $\mathcal J':=\mathcal I\setminus \mathcal J_1$, then $z_{\mathcal J'}z_{\mathcal J_1}=z_{\mathcal I}$. 

Let $t\neq 1$ and consider the element $z_{\mathcal J'}z_{\mathcal J_t}$. 
It has the same codimension 
$\sum_{i\in \mathcal I} i$ as $z_{\mathcal I}$. Therefore,
if $\mathcal J'$ and $\mathcal J_t$ do not intersect, we have $\mathcal J'\sqcup \mathcal J_t=\mathcal I$ and hence $\mathcal J_t=\mathcal J_1$,
providing a contradiction to $t\neq 1$.
Hence $\mathcal J'\cap \mathcal J_t\neq \emptyset$. 
Moreover, since $|\mathcal J_1|\ge |\mathcal J_t|$, one has $|\mathcal J_t|+|\mathcal J'|\leq |\mathcal J_1|+|\mathcal I\setminus \mathcal J_1|=i$. 
By Lemma~\ref{lm:mult-table-Y} it follows that $z_{\mathcal J'}z_{\mathcal J_t}=0$.
Therefore  $z_{\mathcal I}=z_{\mathcal J'}(z_{\mathcal J_1}+\ldots+z_{\mathcal J_s})$ is $0$ in $\Ch_N(Y)$ providing a contradiction. 
\end{proof}

\begin{Cr}
\label{cr:Y_K-basis}
\phantom{a}
\begin{enumerate}
    \item 
    Elements $z_{\mathcal J}$ for $\mathcal J\subseteq \mathcal I$ form a basis of $\Ch_N(Y)$.
    \item 
    The classes of $w_j$ for $j>0$ are $0$ in $\Ch_N(Y)$.
\end{enumerate}
\end{Cr}
\begin{proof}
By Proposition~\ref{prop:z_J-ind} the elements $z_{\mathcal J}$ form a subspace of dimension $2^i$,
and by Lemma~\ref{lm:Y_K-rank} we get (1).

To get (2), note that the codimension of $w_j$ is at most $d-i+1$, however, the minimal codimension of the generator $z_t$ is $D-2(i-1)>d-i+1$. This implies that the class of $w_j$ cannot equal a non-zero linear combination of $z_{\mathcal J}$ for $j>0$.
\end{proof}

\begin{Lm}
\label{lm:z2}
In $\Ch_N(Y)$ one has $z_j^2=z_{2j}$, where $j \in \mathcal I$ and $z_{2j}$ is assumed to be $0$ if $2j \notin \mathcal I$.
\end{Lm}
\begin{proof}
Note that for $j \in \mathcal I$, the cycles appearing in the formula in  Lemma~\ref{lm:z2-steenrod} are $k$-rational. Hence, we can consider the same formula in $\Ch_N(Y)$. Moreover, by Corollary~\ref{cr:Y_K-basis}\,(2), we have $w_t=0$ in $\Ch_N(Y)$ and therefore $z_j^2=z_{2j}$ in $\Ch_N(Y)$.
Apply Lemma~\ref{lm:z2-steenrod} together with Corollary~\ref{cr:Y_K-basis}\,(2); note that $2j-t\geq j$ for any $t$ as in Lemma~\ref{lm:z2-steenrod}.
\end{proof}

\begin{Th}
\label{th:Ch_N-split}
Let $q$ be a quadratic form of dimension $\dim q=D+2$ with the Witt index 
$\iw(q)=i$, and denote by $\mathcal I=\{D-2(i-1),\ldots, D-(i-1)\}$. Then one has the following algebra isomorphism 
of graded algebras
$$
\Ch_N(Y)\simeq\F2[z_{t}\mid t\in\mathcal I]/(z_t^2-z_{2t}\mid t\in\mathcal I)
$$ 
where 
$z_t$ has degree $t$ and
$z_{2t}=0$ for $2t\not\in\mathcal I$.
\end{Th}

\begin{proof}
By Lemma~\ref{lm:z2}, there is an $\F2$-algebra map from the right hand side to the left hand side of the claimed isomorphism. 
By Corollary~\ref{cr:Y_K-basis}\,(1) it is an isomorphism,
since $z_J$, $\mathcal{J}\subseteq \mathcal{I}$, form bases of the underlying vector spaces of both rings.
\end{proof}

\subsubsection{Quotients of Chow rings of quadrics}
\label{sec:Ch_N-quadrics}

In this section we also assume that $\iw(q)=i$. We complement Theorem~\ref{th:Ch_N-split} with several results on the $\Ch_N$-rings of a projective quadric $Q$ and its product $Q\times Q$, which we need in the sequel.

Since the cycles $l_j\in\Ch_j(\overline Q)$ for $0\leq j\leq i-1$ and $h^j \in \Ch^j(\overline Q)$ for $0\leq j\leq d$  are $k$-rational, we can consider their classes in $\Ch_N(Q)$ due to Lemma~\ref{lm:X_K-split}\,(3). Recall that these cycles form a basis of $\overline{\Ch}(Q)$.

\begin{Prop}
\label{prop:Ch_N(Q)-split}
The classes of $l_j$, $h^j\in\Ch(\overline Q)$ for $0\leq j\leq i-1$ form a basis of $\Ch_N(Q_K)$. Moreover, the classes of $h^j$ are zero in $\Ch_N(Q_K)$ for $j\geq i$.
\end{Prop}
\begin{proof}
Decomposing $q= \widetilde{q}\perp \hyp^{\perp i}$, we have the following motivic decomposition of $Q$
$$
M(Q) \simeq M(\widetilde{Q})\sh i\oplus \bigoplus_{t=0}^{i-1}(\un\sh t \oplus \un\sh{\dim Q -t)}.
$$
Note that $N$ becomes isotropic over the function field of $\widetilde{Q}$, hence the $\Ch_N$-motive of $\widetilde{Q}$ is zero by Lemma~\ref{lm:M_N=0}. It follows that $\Ch^j_N(Q) =0$ for $j=i, \dots, d$. Therefore, the classes of 
$h^j$ are zero in $\Ch_N(Q)$ for $j\geq i$.\\ 
Since the $\Ch_N$-motive of $Q$ decomposes as a sum of $2i$ Tate motives, the dimension of $\Ch_N(Q)$ equals $2i$. Note that the number of classes $l_j$, $h^j\in\Ch_N(Q)$, $j=0, \dots i-1$, is also $2i$ and these classes generate $\Ch_N(Q)$. Hence, they form a basis of $\Ch_N(Q)$.
\end{proof}

For a smooth projective $X$, $Y$ with split $\Ch_N$-motives we will identify $\Ch_N(X)\otimes\Ch_N(Y)\xrightarrow{\simeq}\Ch_N(X\times Y)$, see Section~\ref{sec:split-motives}. By $a\times b\in \Ch_N(X\times Y)$ we denote the image of $a\otimes b\in\Ch_N(X)\otimes\Ch_N(Y)$ under this isomorphism. 

\begin{Lm}
\label{lm:diagonal}
The class of the diagonal in $\Ch_N(Q\times Q)$ 
equals
$$
\sum_{j=0}^{i-1}(h^j\times l_j+l_j\times h^j).
$$
\end{Lm}
\begin{proof}
Let $q=\wt q\perp\hyp^{\perp i}$, then $\Mot{\Ch_N}{\wt Q}=0$ by Lemma~\ref{lm:M_N=0}. With some abuse of notation, let us denote the classes of $j$-dimensional isotropic subspaces on $Q$ by $l_j\in\Ch(Q)$ for $0\leq j\leq i-1$, and the classes of the hyperplane section as $h^j\in\Ch(Q)$. Clearly,  the images of these classes in $\Ch(\overline Q)$ and in $\Ch_N(Q)$ coincide with the $l_j$ and $h^j$ considered previously. 
Then 
the diagonal $\Delta\in\Ch(Q\times Q)$ decomposes as
$$
\Delta = \sum_{j=0}^{i-1}(h^j\times l_j+l_j\times h^j)+\Pi
$$
where 
$\Pi$ 
is a 
projector such that the corresponding motive is isomorphic to $\Mot{\Ch}{\wt Q}\sh i$~\cite[Lm.~73.1, Th.~94.1]{EKM}. Since the $\Ch_N$-specialization of this motive is $0$, we conclude that the image of $\Pi$ in $\Ch_N(Q\times Q)$ is zero as well. 
\end{proof}

\subsection{Subring of rational cycles}
\label{sec:subring-rational}

In this section we 
make 
the following 

\begin{Assumption}
\label{as:iw(q)=i}
The value $i$ belongs to the splitting pattern of $q$.
\end{Assumption}
Let $K=k(Y)$, then Assumption~\ref{as:iw(q)=i}
is equivalent to the condition 
    $\iw(q_K)=i$.

\begin{Th}
\label{th:j-simple-def}
In the notation of Theorem~\ref{th:Ch_N-split}, the subring of $k$-rational elements inside $\Ch_N(Y_K)$ is generated by all $z_j\in \Ch_N(Y_K)$, $j\in \mathcal I$, such that $z_j$ is $k$-rational.
\end{Th}

For the maximal orthogonal Grassmannian, the analogous result is due to~\cite[Main Theorem~5.8]{Vish-grass}. 
Our proof follows the approach of~\cite[Sec.~87]{EKM} and is presented after some preliminary results.

Recall that the $\Ch_N$-motives of $Q_K$ and $Y_K$ are split, in particular, we can identify $\Ch_N((Q\times Y)_K)$ with 
$\Ch_N(Q_K)\otimes\Ch_N(Y_K)$, see Section~\ref{sec:split-motives},  
and consider the elements $a\times b\in \Ch_N((Q\times Y)_K)$ defined as the images of the elements $a\otimes b\in\Ch_N(Q_K)\otimes\Ch_N(Y_K)$
under this isomorphism. 

Similarly, we consider below $a\times b\in \Ch_N((Y\times Y)_K)$ for $a\otimes b\in\Ch_N(Y_K)\otimes\Ch_N(Y_K)$, and $a\times b\times c\in \Ch_N((Q\times Y\times Y)_K)$ for $a\otimes b\otimes c\in\Ch_N(Q_K)\otimes\Ch_N(Y_K)\otimes\Ch_N(Y_K)$.

\begin{Prop}
\label{cr:Ch_N-zeta}
Denote by $Y\xleftarrow{\pi_1}\OGr(1,i,q)\xrightarrow{\pi_2}Q$ the natural projections. Then
$$
\zeta:=(\mathrm{id}\times\pi_1)_*(\mathrm{id}\times\pi_2)^*(\Delta)=l_{i-1}\times 1+\sum_{j=0}^{i-1}h^j\times z_{D-(i-1)-j}\in\Ch_N((Q\times Y)_K).
$$
\noindent In particular, the cycle $\zeta$ is $k$-rational.
\end{Prop}
\begin{proof}
We apply $(\mathrm{id}\times\pi_1)_*(\mathrm{id}\times\pi_2)^*$ to the formula for the diagonal obtained in Lemma~\ref{lm:diagonal}. 
Recall that $(\pi_1)_*(\pi_2)^*(l_j)=z_{D-(i-1)-j}$ for $j=0, \dots , i-1$ and $(\pi_1)_*(\pi_2)^*(h^{i-1})=w_0=1$, see Section~\ref{sec:prelim-EDI}. 
Since, moreover, $(\pi_1)_*(\pi_2)^*(h^j)=0$ for $j<i-1$ by codimension reasons, the claim follows.
\end{proof}

\begin{Prop}
\label{prop:rj-rat}
The  
elements $r_j:=1\times z_j+z_j\times 1$ in $\Ch_N((Y\times Y)_K)$ are $k$-rational for $D-2(i-1)\leq j\leq D-(i-1)$. 
\end{Prop}
\begin{proof}
Denote by
$$
\xi_{t}:=\sum_{j=0}^{t}h^j\times r_{D-(i-1)-j}\in\Ch_N((Q\times Y\times Y)_K)
$$
for $0\leq t\leq i-1$.  
Consider the natural projections $\rho_{j}\colon Q\times Y\times Y\rightarrow Q\times Y$ for $j=1,2$, and 
let $\zeta\in\Ch_N((Q\times Y)_K)$ denote the 
$k$-rational
element defined in Corollary~\ref{cr:Ch_N-zeta}.  
Then $\xi_{i-1}$ 
is equal to $\rho_1^*(\zeta)+\rho_2^*(\zeta)$, 
in particular, it
is also $k$-rational. 

Since the pullback along the generic point $\Ch_N(Q\times Y\times Y)\rightarrow\Ch_N(Q_{k(Y\times Y)})$ is well-defined and surjective
(see Section~\ref{sec:rec-quot}), and 
$l_t\in\Ch_N(Q_{k(Y\times Y)})$ are defined over $k(Y\times Y)$ for $t<i$, there exist $k$-rational elements $\lambda_t\in\Ch_N((Q\times Y\times Y)_K)$ such that their pullback to $\Ch_N(Q_{K(Y\times Y)})$ equals $l_t$. 
Decompose 
$$
\lambda_t= l_t\times1\times 1+\sum_{j}^{}a_j\times b_j
$$
for some $b_j\in\Ch_N((Y\times Y)_K)$ of positive codimension and $a_j\in\Ch_N(Q_K)$ of dimension strictly greater than $t$. 
Now for the natural projection $\pi\colon Q\times Y\times Y\rightarrow Y\times Y$, it is easy to see that 
$$
\pi_*(\xi_t\cdot\lambda_t)=r_{D-(i-1)-t}
$$
for any $0\leq t\leq i-1$. 
Thus, if $\xi_t$ is $k$-rational, then $r_{D-(i-1)-t}$ is $k$-rational,
and hence $\xi_{t-1} = \xi_t - h^{t}\times r_{D-(i-1)-t}$ is also $k$-rational.
Since  $\xi_{i-1}$ is $k$-rational, it follows by induction that all $r_{D-(i-1)-t}$ and all $\xi_t$ are as well $k$-rational.
\end{proof}

\begin{Lm}
For $\mathcal J$, $\mathcal J'\subseteq \mathcal I$ one has
$$
\mathrm{deg}(z_{\mathcal J}\cdot z_{\mathcal J'})=
\begin{cases}
1& \text{ for } \mathcal J'=\mathcal I\setminus \mathcal J,\\
0& \text{ otherwise.}
\end{cases}
$$
\end{Lm}
\begin{proof} 
The proof follows~\cite[Lm.~87.6]{EKM}, using that $z_{\mathcal I}$ is the class of the point and the relations among $z_j$. 
For the convenience of the reader we provide the details. 

By Lemma~\ref{lm:z2}, either $z_{\mathcal J}\cdot z_{\mathcal J'}$ is zero or it equals a monomial $z_{\mathcal K}$ for some $\mathcal K\subset \mathcal{I}$. 
However, this monomial does not lie in the dimension $0$  
component of $\Ch_N$, 
unless $\mathcal K=\mathcal{I}$. 
The latter is only possible if $\mathcal J'=\mathcal I\setminus \mathcal J$, and in this case $z_{\mathcal J}\cdot z_{\mathcal J'} = z_{\mathcal I}$ is the class of a rational point.
\end{proof}

For $\mathcal J\subseteq \mathcal I$ denote by $r_{\mathcal J}:=\prod_{j\in \mathcal J}r_j=\prod_{j\in \mathcal J}(1\times z_j+z_j\times 1)$ 
in 
$\Ch_N((Y\times Y)_K)$.

\begin{Cr}
\label{cr:r(z)}
For $\mathcal J$, $\mathcal J'\subseteq \mathcal I$ one has
$$
(r_{\mathcal J})_*(z_{\mathcal J'})=
\begin{cases}
z_{\mathcal J\cap \mathcal J'}& \text{ if }\mathcal J\cup \mathcal J'=\mathcal I,\\
0& \text{ otherwise},
\end{cases}
$$
where $(\ )_*$ denotes the action by the correspondence.
\end{Cr}
\begin{proof} 
The proof is the same as for~\cite[Lm.~87.5]{EKM}, using the above lemma instead of~\cite[Lm.~87.6]{EKM}.
\end{proof}

The following proof follows~\cite[Claim of Th.~87.7]{EKM}, but for the convenience of the reader we provide the details. 

\begin{proof}[Proof of Theorem~\ref{th:j-simple-def}]
Decompose a $k$-rational element $\alpha\in \Ch_N(Y_K)$ as a sum $\alpha=\sum_{\mathcal J\subseteq \mathcal I} a_{\mathcal J}z_{\mathcal J}$ for $a_{\mathcal J}\in\F2$ by Corollary~\ref{cr:Y_K-basis}\,(1). It suffices to prove that for any $\mathcal J$ such that $a_{\mathcal J}=1$ the elements $z_j$ are $k$-rational for all $j\in \mathcal J$.

We may assume that $\alpha$ is homogeneous.
Among subsets $\mathcal J\subseteq\mathcal{I}$ with $a_{\mathcal J}=1$, let $\mathcal J_0$ be the one with the maximal $|\mathcal J_0|$.
Let $j\in \mathcal{J}_0$ and let $\mathcal K:=(\mathcal{I}\setminus \mathcal{J}_0)\cup \{j\}.$
By Corollary~\ref{cr:r(z)}, $(r_{\mathcal K})_* z_{\mathcal J_0} = z_{j}$,
and  $(r_{\mathcal K})_* z_{\mathcal J}$ is non-zero only if $\mathcal{J}$ 
contains $\mathcal{J}_0\setminus\{j\}$. However, among those $\mathcal J$ with $a_{\mathcal J}=1$, 
only $\mathcal J_0$, $\mathcal J_0\setminus \{j\}$, 
and $\{l\}\cup\mathcal J_0\setminus \{j\}$ for some $l\in \mathcal I$ are possible, since $|\mathcal J_0|$ was chosen to be maximal.
The element $z_{\{l\}\cup\mathcal J_0\setminus \{j\}}$, however, has the same degree as $\alpha$ only if  $l=j$, i.e.\ when it equals $z_{\mathcal J_0}$.
And $(r_{\mathcal K})_* z_{\mathcal J_0\setminus \{j\}}=1$ by Corollary~\ref{cr:r(z)}. 
Therefore $(r_{\mathcal K})_*(\alpha)$ is either $z_{j}$ or $1+z_{j}$.

By Proposition~\ref{prop:rj-rat} the elements $r_{\mathcal J}$, for all $\mathcal J\subseteq\mathcal I$ are $k$-rational,
hence $(r_{\mathcal K})_*(\alpha)$ is rational as well.
We thus obtain that $z_{j}$ is $k$-rational for every $j$ in $\mathcal J_0$ with maximal $|\mathcal J_0|$.
Therefore $z_{\mathcal{J}_0}$ is $k$-rational as well, 
and we can continue by induction with $\alpha - z_{\mathcal{J}_0}$ instead of $\alpha$.
\end{proof}

\subsection{Definition of $J(i,q)$}
\label{sec:def-J(i,q)}

Let $q$ be a  quadratic form over $k$ of dimension $\dim q=m$.  
Theorem~\ref{th:j-simple-def} allows us to define a discrete invariant for each orthogonal Grassmannian $\OGr(i,q)$, which can be considered as truncated versions of EDI, or as an approximation to its North--West triangle.

\begin{Prop}[{Restatement of Theorem~\ref{th:Ch_N-split}}]
\label{prop:CH_N(Y_K)}
Let $q$ be a  quadratic form over $k$ of dimension $\dim q=m$. For $i<\lfloor\frac{m}{2}\rfloor$, let $Y=\OGr(i,q)$ and $N=\OGr(i+1,q)$. 
Denote by $K=k(Y)$ and assume that $\iw(q_K)=i$.

Let 
$\mathcal I=\{m-2i,\ldots,m-i-1\}$
and $\mathcal K=\mathcal I\setminus\{2j\mid j\in \mathcal I\}$, 
and for $h\in\mathcal K$ denote by $k_h$ the minimal positive integer such that $2^{k_h}h \notin \mathcal I$. 
Then 
$$
\Ch_N(Y_K)\simeq\F2[z_{h}\mid h\in\mathcal K]/(z_{h}^{2^{k_h}}\mid h\in \mathcal K).
$$
\end{Prop}
\begin{proof}
Follows from~Theorem~\ref{th:Ch_N-split}, where we exclude $z_{2j}$ from the set of generators for $j\in \mathcal I$.
\end{proof}

\begin{Def}
\label{def:new-j-inv}
Let $q$ be a quadratic form over $k$ with $\dim q=m$. For $i<\lfloor\frac{m}{2}\rfloor$, let 
$\mathcal I=\{m-2i,\ldots,m-i-1\}$ and $\mathcal K=\mathcal I\setminus\{2j\mid j\in \mathcal I\}$. 
The \textsl{$J$-invariant of the $i$-th Grassmannian} $J(i,q)$, or the \textsl{$i$-th intermediate $J$-invariant} of $q$, is
 the following family of non-negative integers \family{j_h}{h\in \mc K}: 
\begin{enumerate}
    \item 
    If $i$ does not belong to the splitting pattern of $q$, put $j_h=0$ for all $h\in\mathcal K$. 
    \item 
    If $i$ belongs to the splitting pattern of $q$, then in the notation of Proposition~\ref{prop:CH_N(Y_K)}, 
    let $j_{h}$ be minimal with the property that $z_{h}^{2^{j_h}}$ is $k$-rational. 
\end{enumerate}
Additionally, for $i=\lfloor\frac{m}{2}\rfloor$  let us denote by $J(i,q)$ a renumbered version of the $J$-invariant.  
For $q$ with trivial discriminant, let $J(q)=(j'_{1},\ldots, j'_{r})$ be the $J$-invariant of $q$, and if $q$ has non-trivial discriminant, let $E$ denote its discriminant extension, and  $J(q_E)=(j'_{1},\ldots, j'_{r})$. 
\begin{enumerate}
\setcounter{enumi}{2}
    \item 
    For $i=\lfloor\frac{m}{2}\rfloor$, let $\mathcal K=\{2h-1\mid 1\leq h\leq r\}$ and define $J(i,q)$ as the family of integers $j_{2h-1}:=j_h'$, $1\leq h\leq r$.
\end{enumerate}
\end{Def}

Notation $J(i, q)$ for $i=\lfloor\frac{\dim q}{2}\rfloor$ of Definition~\ref{def:new-j-inv}\,(3)  
is introduced for the uniform statement of results.

\begin{Rk}
\label{J=0}
\phantom{a}
\begin{enumerate}
    \item 
    For the entries of the intermediate $J$-invariant  \family{j_h}{h\in \mc K}  
    one has $0\leq j_h\leq k_h$, for $k_h$ defined in Proposition~\ref{prop:CH_N(Y_K)}.
    \item 
    Assume that $i$ appears in the splitting pattern of a quadratic form $q$. Then $J(i,q)=0$ if and only if $\iw(q)=i$. Indeed, if $J(i,q)=0$ then the class of the point in $\Ch_N(Y_K)$ is $k$-rational, and its arbitrary lift to $\Ch(Y)$ is the $0$-cycle of degree $1\in\F2$. This implies that $Y$ has a rational point by Springer's Theorem.
\end{enumerate}
\end{Rk}

\begin{Prop}
\label{prop:poincare-u}
Let $q$ be a quadratic form over $k$ of dimension $\dim q=m$, and let $i<\lfloor\frac m2\rfloor$ belong to the splitting pattern of $q$. 
Let 
$J(i,q)= \family{j_h}{h\in \mc K}$ denote the $i$-th intermediate $J$-invariant of $q$, 
let $U$ denote the $\Ch_N$-specialization of the upper motive of $Y=\OGr(i,q)$ for $N=\OGr(i+1,q)$, and $K=k(Y)$. Then
$$
P(\Ch_N(U_K),\,t)=\prod_{h\in\mathcal K}\frac{t^{h\cdot 2^{j_h}}-1}{t^{h}-1}.
$$
\end{Prop}
\begin{proof}
The claim follows from Theorems~\ref{th:poly-iden} and~\ref{th:j-simple-def}, and the definition of $J(i,q)$.
\end{proof}

\begin{Rk}
\label{rk:EvsK}
In fact the same formula holds for any $E/k$ such that $\iw(q_E)=i$. More generally, let $M$ be a $\Ch_N$-motivic summand of $\OGr(j,q)$ for $j\leq i$. Then $M_K$ and $M_E$ are split by Lemma~\ref{lm:X_K-split}\,(1) and 
$$
P(\Ch_N(M_K),\,t)=P(\Ch_N(M_E),\,t).
$$
Indeed, $N$ remains anisotropic over $E(Y)$, since $E(Y)/E$ is purely transcendental. Then $\un_{E(Y)}\not\simeq 0$ by Lemma~\ref{lm:M_N=0}, and therefore the Poincar\'e polynomials of $M_E$ and $M_{E(Y)}$ coincide. Similarly, the Poincar\'e polynomials of $M_K$ and $M_{E(Y)}$ coincide.
\end{Rk}

\subsubsection{Canonical $2$-dimension}
The canonical $2$-dimension of orthogonal Grassmannians can be read off the invariant $J(i,q)$, similarly to the case of usual $J$-invariant~\cite[Th.~90.3]{EKM}.

\begin{Prop}
\label{prop:cdim}
Let $q$ be a quadratic form over $k$ of $\dim q=m$, and let $i<\lfloor\frac m2\rfloor$ belong to the splitting pattern of $q$.  
Let $J(i,q)= \family{j_h}{h\in \mc K}$ 
be its $i$-th intermediate $J$-invariant.
Then 
one has 
$$
\mathrm{cdim}_2\,\OGr(i,q)=\sum_{h\in\mathcal K}h(2^{j_h}-1).
$$
\end{Prop}
\begin{proof}
By~\cite[Th.~5.1]{Karp-poincare} the canonical $2$-dimension of $Y=\OGr(i,q)$ 
can be computed as the ``dimension'' of $U_{\Ch}(Y)$, i.e.\ the biggest integer $n$ such that the Tate summand  $\un\sh n$ 
is a summand of $\overline{U_{\Ch}(Y)}$. Let $U$ denote the $\Ch_N$-specialization of $U_{\Ch}(Y)$ for $N=\OGr(i+1,q)$.
Over $K=k(Y)$, $U_{\Ch}(Y)$ admits the Tate summand $\un\sh0$, and
by Poincar\'e duality~\cite[Prop.~5.2]{Karp-poincare}, it also admits the Tate summand $\un\sh n$. 
By Lemma~\ref{lm:X_K-split}\,(2), $U_K$ also has a Tate summand $\un\sh n$. 
Therefore, $n$ can be computed from the Poincar\'e polynomial of $\Ch_N(U_K)$ 
as the largest power of $t$ appearing in it, 
and Proposition~\ref{prop:poincare-u} yields the claim. 
\end{proof}

\begin{Rk}
If $i$ does not belong to the splitting pattern of $q$, then the upper motive of $\OGr(i,q)$ is isomorphic to the upper motive of $\OGr(i+1,q)$, and therefore the canonical $2$-dimension of $\OGr(i,q)$ can still be read off $J(i',q)$ for some $i'>i$.
\end{Rk}

\subsubsection{$J$-invariant of quadrics with non-trivial discriminant}
\label{sec:j-conormed-new}

We would also like to mention the relation of this invariant to the  $J$-invariant of quadrics with non-trivial discriminant as defined in~\cite{GZ}. 
Let $\dim q=2l$ and $i=l-1$. In this case $N$ is the maximal orthogonal Grassmannian of $q$, $Y$ is the submaximal Grassmannian, 
and the assumption $\iw(q_K)=i$ is equivalent to the condition that the discriminant of $q$ is non-trivial. Let $E$ denote the discriminant extension of $q$, and $\Ch_E=\Ch_{\,\Spec \!E}$ the conormed Chow group. Consider the following commutative diagram, where the vertical maps are well-defined by Lemma~\ref{lm:n-wtn}.
$$
\begin{tikzcd}
    \Ch_N(Y)\arrow[r, "\mathrm{res}"]\arrow[d,two heads]&\Ch_N(Y_K)\arrow[d,"="]\\
    \Ch_{E}(Y)\arrow[r, "\mathrm{res}"]&\Ch_{E}(Y_K)
\end{tikzcd}
$$
The left vertical map is surjective by definition of $\Ch_N$ and $\Ch_E$ as quotients of Chow theory, and the right vertical arrow is an isomorphism by Corollary~\ref{cr:Ch_N=Ch_wtN}. Then the subrings of $k$-rational elements in $\Ch_E(Y_K)$ and $\Ch_N(Y_K)$ coincide. 
Using the description of the latter ring from Theorem~\ref{th:j-simple-def} we conclude that the $J$-invariant of $q$ defined in~\cite[(8.13)]{GZ} is equal to $(0,j_2,\ldots,j_{s})$ for $s=2\lfloor\frac{l+1}{2}\rfloor-1$,  
where $J(l-1,q)= \family{j_h}{h\in \mc K}$ 
is the invariant of Definition~\ref{def:new-j-inv}, $\mathcal K=\{2,3,5,\ldots,s\}$.

\section{Characterization of virtual Pfister neighbours}
\label{sec:char-VPN}

\subsection{Virtual Pfister neighbours}
Given a quadratic form $q$ over a field $k$, it appeared beneficial to find a field extension of $k$,
over which $q$ becomes either a Pfister form, or is embedded into a Pfister form. 
In \cite[Lemma]{MerSK1} Merkurjev showed that
an anisotropic quadratic form $q\in I^2(k)$ with the Clifford algebra of maximal possible index
can be embedded into an anisotropic 
$(n+1)$-fold Pfister form over some field extension,
whenever 
$\dim q\le 2^{n}$. 
In~\cite{Hoffmann-sep}, Hoffmann provides a construction of such embedding without the assumption on the Clifford algebra of $q$ or $q$ lying in $I^2$. 
Moreover, his construction allows one to choose the field extension and the Pfister form in such a way that every anisotropic quadratic form over $k$ remains anisotropic over the function field of the Pfister form~[loc.cit., Main Lemma]. This was a key ingredient in the proof of the following statement on birational geometry of quadrics, known as Hoffmann's separation lemma:
for anisotropic quadratic forms $p$ and $q$ satisfying $\dim q\le 2^n<\dim p$, there is no rational map from the projective quadric of $p$ to that of $q$~[loc.cit., Th.~1].

Moreover, Hoffmann established that every anisotropic quadratic form of dimension $2^{n}+1$ can also be embedded into an anisotropic 
$(n+1)$-fold Pfister form over \textsl{some} field extension~\cite[Th.~2]{Hoffmann-sep}. 
However, 
not every quadratic form of dimension $2^n+2$ can be embedded into an $(n+1)$-fold Pfister form over some field extension~[loc.cit., Sec.~3].

Recall that a quadratic form $q$ such that $2^n<\dim q\leq 2^{n+1}$ is called a \textsl{Pfister neighbor} if there exists an anisotropic $(n+1)$-fold Pfister form $\pi$ such that $q$ is similar to a subform of $\pi$. The following notion is due to Izhboldin.

\begin{Def}[{\cite[p.~131]{Izh-VPN}}]
Let $q$ be a quadratic form  
and  
$n$ an integer such that $2^n< \dim q \le 2^{n+1}$. 
The form $q$ is called \textsl{virtual Pfister neighbour} if there exists a field extension $E/k$
and an anisotropic $(n+1)$-fold Pfister form $\pi$ over $E$ such that $q_E$ is similar to a subform of $\pi$.

If furthermore $\dim q = 2^{n+1}$ and, thus, $q_E$ is similar to $\pi$, $q$ is called
a \textsl{virtual Pfister form}.
\end{Def}

Now Hoffmann's result about quadratic forms of dimension $2^n+1$ can be restated as follows.

\begin{Th}[Hoffmann, {\cite[Th.~2]{Hoffmann-sep}}]
\label{th:hoffmann-2^n+1}
Let $q$ be an anisotropic quadratic form of dimension $2^n+1$ for $n\geq0$. Then $q$ is a virtual Pfister neighbour.
\end{Th}

Let $q$ be a quadratic form of dimension $2^n+i$ for $1\leq i\leq 2^n$. 
Note that if $q$ is a Pfister neighbour, 
its first Witt index $\iw(q_{k(q)})$  equals $i$.
In particular, if $q$ is a virtual Pfister neighbour, 
then the value $i$ belongs to the splitting pattern of $q$. 
Izhboldin showed that for $i=2$ this necessary condition is in fact also sufficient.

\begin{Th}[{\cite[Th.~5.8]{Izh-VPN}, see also~\cite[Th.~1.13]{Karp-VPN}}]
\label{th:Izhboldin}
Let $q$ be an anisotropic quadratic form of dimension $2^n+2$ for $n>1$. Then $q$ is a virtual Pfister neighbour if and only if $2$ belongs to the splitting pattern of~$q$.
\end{Th}

All the other cases of identifying virtual Pfister neighbours, except for dimensions $2^n+1$ and $2^{n}+2$,
seem to be open.
In the present paper, we 
provide  
a complete characterization 
of virtual Pfister neighbours in all dimensions
in terms of 
the invariants $J(i,q)$ introduced in Definition~\ref{def:new-j-inv}.

\begin{Th}
\label{th:vpn-new}
Let $k$ be a field of characteristic different from $2$
and $q$ a quadratic form over $k$ of dimension $\dim q=2^{n}+i$ for $0< i\leq 2^{n}$. 
Let $J(i,q)= \family{j_h}{h\in \mc K}$ 
denote the invariant introduced in Definition~\ref{def:new-j-inv},
where $\mathcal K=\mathcal I\setminus 2\mathcal I$ for $\mathcal I=\{2^n-i,\ldots,2^n-1\}$.

Then $q$ is a virtual Pfister neighbour if and only if 
$j_{2^n-1}=1$.
\end{Th}

The proof of this theorem is given in Section~\ref{sec:vpn-proof}. We first discuss several special cases and explain how the theorem recovers previously known results.

In dimensions $2^{n+1}-1$ and $2^{n+1}$ we obtain the characterization in terms of the 
$J$-invariant of $q$. 

\begin{Cr}
\label{cr:vpn-disc}
Let $q$ be a quadratic form of dimension $2^{n+1}$ or $2^{n+1}-1$.

\begin{enumerate}
    \item Assume that $q$ has trivial discriminant, and let $J(q)=(j_1 ,\ldots,j_{2^{n-1}})$ be its $J$-invariant. 
    Then $q$ is a virtual Pfister neighbour if and only if $j_{2^{n-1}}=1$.
    
    \item Assume $\dim q =  2^{n+1}$ and $q$ has non-trivial discriminant 
    $\delta$. Let 
    $E=k(\sqrt{\delta})$ and $J(q_E)=(j_1 ,\ldots,j_{2^{n-1}})$ be the $J$-invariant of $q_E$. 
    Then  $q$ is a virtual Pfister form if and only if $j_{2^{n-1}}=1$.
\end{enumerate}
\end{Cr}
\begin{proof}
Recall that in these cases the invariant $J(i,q)$ is a renumbered variant of the $J$-invariant according to Definition~\ref{def:new-j-inv}\,(3).
\end{proof}

\begin{Cr}\footnote{After the results of this paper were finalized, we learned that Scully proved this result by different methods over an arbitrary field (unpublished).}
\label{cr:vpn-in}
Assume that $k$ is a field of characteristic $0$. Then an anisotropic quadratic form from $I^n(k)$ of dimension $2^{n+1}$ is a virtual Pfister form if and only if it is anisotropic.
\end{Cr}
\begin{proof}
The claim follows from Corollary~\ref{cr:vpn-disc}\,(1) and Theorem~\ref{th:iso-j-inv}.
\end{proof}

\begin{Rk}
If $q$ is an anisotropic quadratic form of dimension $2^{n+1}-1$ that is ``as close as possible to $I^n$'', 
i.e.\ $q \perp\langle\delta\rangle \in I^n$ for  $\delta=-\mathrm d_{\pm}(q)$, it is not necessarily a virtual Pfister neighbour.
Indeed, consider an anisotropic quadratic form $q=p\perp\langle c\rangle$, where $c\in k^\times$ and $p\in I^n(k)$ of dimension $2^{n+1}-2$.
Then 
$q\perp\langle\delta\rangle$ is isotropic, and therefore $j_{2^{n-1}}=0$~\cite[\S88]{EKM}. By Corollary~\ref{cr:vpn-disc}  
$q$
is not a virtual Pfister neighbour.
\end{Rk}

Let $q$ be an anisotropic quadratic form of dimension $2^{n+1}-2$.
If $q$ has trivial discriminant, 
then it is \textsl{not} a virtual Pfister neighbor, since $2^n-2$ does not belong to its splitting pattern.
Therefore, if $q$ has a non-trivial discriminant $\delta$, one cannot expect to check if $q$
is a virtual Pfister neighbour solely by the $J$-invariant of $q_{K}$ for $K=k(\sqrt{\delta})$ (as in Corollary~\ref{cr:vpn-disc}). 
However, 
in this case
the criterion of Theorem~\ref{th:vpn-new} can be restated in terms of
the conormed $J$-invariant $J_K(q)$ of~\cite{GZ}.

\begin{Cr}
\label{cr:vpn-conormed}
Let $q$ be a quadratic form of dimension $2^{n+1}-2$ with non-trivial discriminant 
$\delta$,
and let 
$K=k(\sqrt{\delta})$.
Let $J_K(q)=(0,j_2,j_3,\ldots,j_{2^{n-1}+1})$ be the $J$-invariant of $q$, as introduced in~\cite{GZ}.

Then $q$ is a virtual Pfister neighbour  if and only if $j_{2^{n-1}+1}=1$.
\end{Cr}
\begin{proof}
    As explained  in Section~\ref{sec:j-conormed-new}, in $J(2^{n}-2, q)$ we have $j_{2^{n}-1}=1$ 
    if and only if $j_{2^{n-1}+1}=1$ in $J_K(q)$.
\end{proof}

Finally, let us explain how to deduce 
Theorems~\ref{th:hoffmann-2^n+1} and~\ref{th:Izhboldin} 
from Theorem~\ref{th:vpn-new}. We can in fact also deduce the following generalization of Theorem~\ref{th:hoffmann-2^n+1} which is also due to Hoffmann.

\begin{Th}[{\cite[Cr.~3\,i)]{Hoffmann-sep}}]
\label{th:hoffmann-max-split}
Let $q$ be an anisotropic quadratic form of dimension $2^n+i$ for $n\geq0$ and $1\leq i\leq 2^n$. Assume that the first Witt index $\iw(q_{k(q)})$ of $q$ equals $i$. Then $q$ is a virtual Pfister neighbour.
\end{Th}
\begin{proof}
If $i=2^n$ the assumption implies that $q$ is similar to a Pfister form~\cite[Cr.~23.4]{EKM}, and the claim follows.
Assume that $i<2^n$ and denote by $Q$ the corresponding projective quadric, $N=\OGr(i+1,q)$, $Y=\OGr(i,q)$, and $K=k(Y)$. 

Note that, since $\iw(q_{k(q)})=i$, the integer $i$ belongs to the splitting pattern of $q$. Therefore, Assumption \ref{as:iw(q)=i} is satisfied for $q$, and we may apply the results of Section \ref{sec:EDI_N} to the $\Ch_N$-motives of $Q$ and $Y$. 
By Lemma~\ref{lm:X_K-split}\,(1),
the quadric $Q$ is a $\Ch_N$-generically split variety. 
The rings $\overline{\Ch_N}(Q)$ and $\Ch_N(Q_K)$ are determined by Proposition~\ref{prop:Ch_N(Q)-split},
and by Theorem \ref{th:poly-iden} one computes $P(\Ch_N(U_K), t) = 1 + t^{2^n-1}$.

On the other hand, the assumption $\iw(q_{k(q)})=i$ implies that $U_{\Ch}(Q)\simeq U_{\Ch}(Y)$ by Proposition~\ref{prop:upper-iso}, and the Poincar\'e polynomial of $\Ch_N(U_K)$ is determined by the invariant $J(i,q)$ by Proposition~\ref{prop:poincare-u}. 
Due to the simple form of the Poincar\'e polynomial in our case,
we can conclude that in $J(i,q)$ we have $j_h=0$, $h\neq 2^n-1$ and $j_{2^n-1}=1$. 
Then $q$ is a virtual Pfister neighbour by Theorem~\ref{th:vpn-new}.
\end{proof}

\begin{proof}[Proof of Theorem~\ref{th:hoffmann-2^n+1}]
The Witt index of $q_{k(q)}$ equals $1$: this result was proved by Hoffmann in~\cite[Cr.~2]{Hoffmann-sep}, but to avoid logical loops one can deduce this from~\cite{KarpWitt}. Now the claim follows from Theorem~\ref{th:hoffmann-max-split}.
\end{proof}

\begin{proof}[Proof of Theorem~\ref{th:Izhboldin}]
Assume that $2$ belongs to the splitting pattern of $q$. Then the first Witt index $i_W(q_{k(q)})$ of $q$ is either $1$ or $2$. 
If $i(q_{k(q)}) = 2$, the statement follows from Theorem~\ref{th:hoffmann-max-split}.

Assume that $i(q_{k(q)})=1$ and consider $J(2, q) = (j_{2^n-2},j_{2^n-1})$, where $j_{2^n-2},j_{2^n-1} \in \{0, 1\}$, see Remark~\ref{J=0}\,(1). 
If $j_{2^n-1} =1$, then the statement follows from Theorem~\ref{th:vpn-new}. We now assume that $J(2, q) = (*,0)$ and seek a contradiction. 

Since $\iw(q_{k(q)})=1 < 2$, the variety $\OGr(2,q_{k(q)})$ does not have a rational point, in particular $J(2, q_{k(q)}) \neq (0,0)$, cf. Remark~\ref{J=0}\,(2).
Therefore $J(2, q) =J(2, q_{k(q)}) = (1,0)$, in particular, $J(2, q)$ remains unchanged over the function field of $Q$.

Let $Y=\OGr(2,q)$. Then by Proposition~\ref{prop:cdim}, $\mathrm{cdim}_2Y = \mathrm{cdim}_2 Y_{k(Q)}$. It follows from~\cite[Th.~3.2]{Kar15}, that the Tate twist of the upper motive $U_{\Ch}(Y)$ is a motivic summand of $Q$. Since the length of $U_{\Ch}(Y)$ equals $2^n-2$~\cite[Th.~5.1]{Karp-poincare} and $\mathrm{dim}\, Q = 2^n$, we obtain a contradiction to Vishik's excellent connections~\cite[Th.~1.3]{VishExc}.
\end{proof}

\subsection{Proof of Theorem~\ref{th:vpn-new}}
\label{sec:vpn-proof}

In this section we assume that $k$ is a field of characteristic different from $2$. By $\Ch$ we denote Chow theory with $\F 2$-coefficients. 
We start with the following reduction.

\begin{Lm}
\label{lm:vpn-disc}
Let $q$ be a form of dimension $2^{n+1}$  with non-trivial discriminant $\delta$ and $E=k(\sqrt{\delta})$.     
    Then $q$ is a virtual Pfister form if and only if 
 $q_E$ is a virtual Pfister form.
\end{Lm}
\begin{proof}

Clearly, if $q_E$ is a virtual Pfister form, then $q$ is a virtual Pfister form as well. 
Conversely, if $q_L$ is an anisotropic Pfister form over some field extension $L/k$, then $\delta_L$ is a square and therefore $E$ admits an embedding into $L$.
Thus, $q_L$ is isomorphic to $(q_E)_L$, and hence $q_E$ is a virtual Pfister form. 
\end{proof}

Let $q$ be a quadratic form over $k$ of $\dim q=2^{n}+i$ for $0< i\leq 2^{n}$, and assume that $q$ has trivial discriminant in the case $\dim q=2^{n+1}$. By the above lemma, it is enough to prove Theorem~\ref{th:vpn-new} under this additional assumption.

If $i<2^n$, let $Y=\OGr(i,q)$, and if $i=2^n$, let $Y=\Gr$ be the connected component of $\OGr(i,q)$; let $K=k(Y)$. 
If $i<2^n-1$ let $N=\OGr(i+1,q)$, following the notation of Section~\ref{sec:EDI_N}. Additionally, in the case $\dim q=2^{n+1}$ or $\dim q=2^{n+1}-1$, by $\Ch_N$ we will denote $\Ch$.

\begin{proof}[Proof of the ``only if'' part]
We may assume that $q$ is a Pfister neighbour, that is, $q\perp\wt q = \pi$ for some $(n+1)$-fold general Pfister form $\pi$. Let $P$ denote the projective quadric associated to  $\pi$. Note that $\wt q$ remains anisotropic over the function field of $P$, e.g.,  by Hoffmann's Separation Lemma~\cite[Th.~1]{Hoffmann-sep}. Hence, $\iw(q_{k(P)})=i$. Therefore, the varieties $Y$ and $P$ are isotropic over each other's function fields. It follows from Proposition \ref{prop:upper-iso} that their upper $\Ch$-motives are isomorphic: $U(Y) \simeq U(P) \simeq R$, where $R$ is a Rost motive of $\pi$. 

Since $\pi$ is split over $K=k(Y)$, the motive $R$ is also split over $K$. We have $(R_N)_K \simeq (R_K)_N \simeq \un \oplus \un(2^n-1) $. 
By Proposition~\ref{prop:poincare-u} if $i<2^n-1$ and
Proposition~\ref{gen-split} if $i=2^n-1,2^n$, this implies that $j_{2^n-1}=1$.
\end{proof}

The rest of this section is devoted to the proof of the ``if'' part of the theorem. 
We assume below that $j_{2^n-1}=1$, in particular $\iw(q_K)=i$, according to Definition~\ref{def:new-j-inv}.

Let $F:=k(t_1, \ldots, t_{n+1})$ be a purely transcendental field extension of $k$, and let $\pi$ be a ``generic'' $(n+1)$-fold Pfister form $\langle\langle t_1, t_2, \ldots, t_{n+1} \rangle\rangle$ over $F$. 

Consider the quadratic form $\wt{q}=q_F\perp -\pi$. Denote by $\wt i:=2^{n}+i$ and let  
$\wt Y$ denote the $\wt i$-th orthogonal Grassmannian $\OGr(\wt i, \wt q)$ of $\wt{q}$, or its connected component $\wt\Gr$ if $i=2^n$. Let $P$ denote the projective quadric associated to the Pfister form $\pi$.

Over the function field  ${\wt K}$ of $\wt{Y}$, the Witt index of $\wt{q}$ is at least $2^n+i$, so that $\dim (\wt q_{\wt K})_\an \leq 2^n-i$. Observe also that the quadratic form $q_{{\wt K}}\perp (-\wt q_{\wt K})_\an$  has dimension at most $2^{n+1}$ and is Witt-equivalent to the Pfister form $\pi_{\wt K}$  of dimension $2^{n+1}$.  We will show that $\pi_{\wt K}$ is anisotropic. It then follows that  $q_{{\wt K}}\perp (-\wt q_{\wt K})_\an$  is isometric to $\pi_{\wt K}$, and hence $q_{\wt K}$ is a Pfister neighbour with the complementary form $(-\wt q_{\wt K})_\an$.

Below we assume the contrary, namely, that $\pi_{\wt K}$ is split. 

\begin{Lm}
\label{lm:iw(wtq)}
One has the following Witt indices of the forms $q$ and $\wt q$ over $\wt K$:
$$
\iw(\wt q_{\wt K})=\wt i\quad\text{ and }\quad\iw(q_{\wt K})=i.
$$
\end{Lm}
\begin{proof}
Recall that $\wt{K}=F(\wt{Y})$, where $\wt{Y}$ is the $\wt{i}$-th orthogonal Grassmannian associated with \(\wt{q}\), or its connected component. Hence, $\iw(\wt q_{\wt K}) \geq \wt{i}$. Moreover, to prove the equality, it suffices to show that \(\wt{i}\) belongs to the splitting pattern of \(\wt{q}\). We claim that the Witt index of \(\wt{q}\) over the function field of $\pi_{F(Y)}$ is equal to \(\wt{i}\).

Indeed, since $F= k(t_1, \ldots, t_{n+1}) $, we have $F(Y) = k(Y)(t_1, \ldots, t_{n+1})$. Hence, $F(Y)$ is a purely transcendental field extension of $k(Y)$ and $\pi_{F(Y)}$ is the ``generic'' Pfister form over $k(Y)$.  We conclude that the function field $E$ of $\pi_{F(Y)}$ is purely transcendental over $k(Y)$. In particular, it does not change the Witt index of $q_{k(Y)}$, i.e.\ $\iw(q_E)=i$. 

On the other hand, since $\pi$ splits over $E$, the quadratic form  $\wt q_E = q_E\perp -\pi_E$ is Witt-equivalent to $q_E$. Consequently, its Witt index equals $\iw(q_E)+2^n=\wt i$. This shows that $\wt i$ belongs to the splitting pattern of $\wt q$, and  therefore  $\iw(\wt q_{\wt K}) = \wt i$. 

Since $\pi_{\wt K}$ is split, the forms $q_{\wt K}$ and $\wt q_{\wt K}$ are Witt-equivalent. Hence we obtain  $\iw(q_{\wt K})=i$.
\end{proof}

\begin{Lm}
\label{lm:YxP=wtY}
The upper $\Ch$-motives of $Y_F\times P$ and $\wt Y$ are isomorphic.
\end{Lm}
\begin{proof}
Over the function field ${\wt K}$ of $\wt{Y}$, the quadric $P$ is split by the assumptions, and 
by Lemma~\ref{lm:iw(wtq)} we have $\iw(q_{\wt K})=i$. This implies that $Y_{\wt K}$ is isotropic, and therefore so is $(Y_F\times P)_{\wt K}$.

Over the function field of $Y_F\times P$, the form $\wt q$ becomes Witt-equivalent to $q$, and the latter has anisotropic dimension at most $2^n-i$. This implies that $\wt Y$ is isotropic. 
It remains to apply Proposition~\ref{prop:upper-iso}.
\end{proof}

Let $U$ denote the upper $\Ch$-motive of $Y$, let $\wt U$ denote the upper $\Ch$-motive of $\wt Y$, 
and let $R$ denote the Rost motive corresponding to $\pi$. 
Let $\wt N$ denote the $(\wt i+1)$-th orthogonal Grassmannian of $\wt q$ if $i<2^n-1$, and let $\Ch_{\wt N}$ denote $\Ch$ if $i=2^n-1, 2^n$. 
By Lemma~\ref{lm:iw(wtq)}, the Assumption~\ref{as:iw(q)=i} holds for $\wt q$, therefore we may apply the results of Section~\ref{sec:EDI_N} to the theory $\Ch_{\wt N}$.

\begin{Lm}
\label{lm:Poin_N-vs-wtN}
 The   $\Ch_{\wt N}$-specialization of $U_{\wt K}$ is split and one has the following identity of Poincar\'e polynomials:
$$
P(\Ch_{\wt N}(U_{{\wt K}}),t)=P(\Ch_N(U_K),t).
$$
\end{Lm}
\begin{proof}
For $i<2^n-1$, the varieties $N_{\wt K}$  and  $\wt N_{\wt K}$ are isotropic over the function fields of each other, since $\wt q_{\wt K}$ and $q_{\wt K}$ are Witt-equivalent, cf.~the proof of Lemma~\ref{lm:iw(wtq)}. Therefore the theories $\Ch_N$ and $\Ch_{\wt N}$ considered on the category of $\wt K$-smooth varieties coincide by Corollary~\ref{cr:Ch_N=Ch_wtN}. In particular, since $U_{N}$ splits over $\wt K$ by Lemma~\ref{lm:iw(wtq)}, we conclude that $U_{\wt N}$ splits as well, and their Poincar\'e polynomials coincide, i.e.\ 
$$
P(\Ch_{\wt N}(U_{{\wt K}}),t)=P(\Ch_N(U_{\wt K}),t).
$$
For $i=2^n-1,2^n$ the same holds tautologically.

On the other hand, 
$
P(\Ch_{N}(U_{{\wt K}}),t)=P(\Ch_N(U_K),t),
$
by Lemma~\ref{lm:iw(wtq)} and Remark~\ref{rk:EvsK}.
\end{proof}

\begin{Prop}
\label{prop:U'=UxR}
The $\Ch_{\wt N}$-specialization $U'$ of the upper $\Ch$-motive of $Y\times P$ is isomorphic to the $\Ch_{\wt N}$-specialization of $U_F\otimes R$.    
\end{Prop}
\begin{proof}
Let $K'$ denote the function field of $Y_F\times P$.
Note that $N_{K'(\wt N)}$ and $\wt N_{K'(N)}$ are isotropic, 
therefore the theories $\Ch_N$ and $\Ch_{\wt N}$ considered on the category of $K'$-smooth varieties coincide by Corollary~\ref{cr:Ch_N=Ch_wtN}. 
In particular, 
the $\Ch_{\wt N}$-motive of $Y_F\times P$ splits over $K'$, as its $\Ch_{N}$-motive does. 
In other words, the variety $Y_F\times P$ is $\Ch_{\wt N}$-generically split. Then the $\Ch_{\wt N}$-specialization of $U_F \otimes R$ decomposes 
as a direct sum of the Tate twists of the motive $U'$ by Theorem~\ref{th:poly-iden}. Therefore to prove our claim it is enough to show that  $(U_F \otimes R)_{\wt N}\simeq (U_F)_{\wt N}\otimes R_{\wt N}$ is indecomposable. 
 
Since $R$ splits into a sum of two Tate motives over $F(P)$, we get $(U_F \otimes R)_{F(P)} \simeq U_{F(P)} \oplus U_{F(P)}(2^n-1) $. Recall that $(U_F)_{\wt N}$ remains indecomposable over $F(P)$ by Lemma~\ref{conorm-indec}\,(1) using that $F(P)/k$ is a purely transcendental field extension. 

It follows that either $(U_F \otimes R)_{\wt N} \simeq U'$ or $(U_F \otimes R)_{\wt N} \simeq U' \oplus  U'(2^n-1)$. Let us show that the second case is impossible. Indeed, if $(U_F \otimes R)_{\wt N} \simeq U' \oplus  U'(2^n-1)$, then $U'_{F(P)} \simeq (U_{F(P)})_{\wt N}$, in particular, $U'$ remains indecomposable over $F(P)$. 

Hence, by Theorem~\ref{th:poly-iden} and Proposition~\ref{gen-split}, the subrings of $F$-rational and $F(P)$-rational cycles in $\Ch_{\wt N}((Y_F \times P)_{K'})$ coincide. However, the cycle $1 \times l_0 \in \Ch_{\wt N}((Y_F \times P)_{K'}) $ is clearly $F(P)$-rational, and we show now that it is not $F$-rational. 

Indeed, if $1 \times l_0$ is  $F$-rational, then passing to the generic point of $Y$ we conclude that the cycle $l_0 \in \Ch_{\wt N}( P_{K'})$ is $F(Y)$-rational. 
Lifting the $F(Y)$-rational preimage of $l_0$ from $\Ch_{\wt N}(P_{F(Y)})$ to $\Ch(P_{F(Y)})$, we obtain a zero cycle of degree $1$ on $P_{F(Y)}$. Since $P_{F(Y)}$ is the ``generic'' Pfister quadric over $F(Y) = k(Y)(t_1, \ldots, t_{n+1})$, this leads to a contradiction. 
\end{proof}

\begin{proof}[Proof of the ``if'' part of Theorem~\ref{th:vpn-new}]
As explained before Lemma~\ref{lm:iw(wtq)}, to finish the proof it remains to obtain the contradiction with the assumption that $\pi_{\wt K}$ is split, which is provided by the argument below.

The Poincar\'e polynomial of $\Ch_{\wt N}(\widetilde{U}_{\wt K})$ can be computed via the $J(\wt i,\wt q)$-invariant 
 \family{\wt j_{h}}{h\in\wt {\mathcal K}} 
of  $\widetilde{q}$, see Proposition~\ref{prop:poincare-u} if $i<2^n-1$ and Proposition~\ref{gen-split} if $i=2^n-1,2^n$.
Similarly, the Poincar\'e polynomial of $\Ch_{\wt N}({U}_{\wt K})$ can be computed via the $J(i,q)$-invariant of ${q}$ using Lemma~\ref{lm:Poin_N-vs-wtN}. 

Since the $\Ch_{\wt N}$-specializations of $U_F \otimes R$  and $\widetilde{U}$ are isomorphic by Lemma~\ref{lm:YxP=wtY} and Proposition~\ref{prop:U'=UxR}, the Poincar\'e polynomials 
of $\Ch_{\wt N}({\wt U}_{\wt K})$ and $\Ch_{\wt N}({U}_{\wt K})\otimes \Ch_{\wt N}(R_{\wt K})$ 
are equal. Combining these results together, we get

\begin{equation}
\label{eq:poly}
 \frac{t^{2(2^n-1)}-1}{t^{2^n-1}-1}  
\cdot \prod_{h\in\mathcal K}^{} \frac{t^{h2^{j_h}}-1}{t^{h}-1} =  \prod_{h\in\wt{\mathcal K}}^{} \frac{t^{h2^{\tilde{j}_h}}-1}{t^{h}-1} \, .    
\end{equation}

Recall that $\mathcal K = \mathcal I \setminus 2 \mathcal I$, where $\mathcal I=\{2^n-i, \ldots, 2^{n}-1\}$,
and for $h\in \mathcal K$ the number $k_h$ is the minimal positive integer such that $h2^{k_h}\notin \mathcal I$.
Thus, $ h \cdot 2^{k_h} \leq 2(2^n-1) $, and since $j_h\le k_h$, also  $h\cdot 2^{j_h} \leq 2(2^n-1)$.
Therefore the primitive $r$-th root of unity can be a complex root of the left-hand side polynomial of~\eqref{eq:poly} only if $r\le 2(2^n-1)$.
Thus, the same is true about the polynomial in the right hand side, 
and hence   for all $h \in \wt{\mathcal K}$  we  have $h\cdot 2^{{\wt j}_h} \leq 2(2^n-1)$.

Moreover, by the assumption that $j_{2^n-1} = 1$,  the primitive complex $2(2^n-1)$-th root of unity 
is a root of multiplicity $2$ of the left hand side of \eqref{eq:poly}. By the above, the multiplicity of this root of unity
as a root
of the right hand side is at most $1$, providing a contradiction.
\end{proof}

\appendix

\section{Morava approach to the characterization of virtual Pfister forms}

We present another proof of the following partial case of Theorem~\ref{th:vpn-new} using  Morava K-theory.

\begin{Th}
\label{th:vpn}
    Assume $\char k=0$ and let $n\ge 1$.
    Let $q$ be a quadratic form of dimension $2^{n+1}$ with trivial discriminant.
    Let $J(q) = (j_1, \ldots, j_{2^{n-1}})$ be the $J$-invariant of $q$. 
    
    Then $q$ is a virtual Pfister form if and only if 
 $j_{2^{n-1}}=1$.
\end{Th}

\begin{proof}
    The ``only if'' part
    follows from the description of the $J$-invariant of Pfister forms~\cite[Ex.~3.2]{Vish-u-inv} (cf. also Theorem~\ref{th:jinv-in}).
    
    Assume that $j_{2^{n-1}}=1$, which, in particular, implies that $q$ is anisotropic~\cite[Lm.~88.3]{EKM}. 
    Let $K:=k(t_1, \ldots, t_{n+1})$ be a purely transcendental field extension of $k$, 
    and let $\pi$ be a ``generic'' $(n+1)$-fold Pfister form $\langle\langle t_1, t_2, \ldots, t_{n+1} \rangle\rangle$ over $K$.
    Let $\alpha$ denote the class of $\pi$ in $\HH^{n+1}(K,\ZZ/2)$.      
    Consider the quadratic form $\wt{q}=q_K\perp -\pi$. Let $(\wt j_1,\ldots,\wt j_r)$ denote the $J$-invariant of $\wt q$ over $K$.
    Denote by $\Gr$ and by $\wt{\Gr}$ the connected components  of the maximal orthogonal Grassmannian of $q$ and of $\wt{q}$, respectively, and by $P$ the quadric associated to the Pfister form $\pi$.

    Over the function field of $\wt{\Gr}$ the form $\wt{q}$ becomes split,  and therefore $q$ and $\pi$ become isometric.
    The latter form however is either split or an anisotropic Pfister form. 
    Therefore to prove that $q$ is a virtual Pfister form, 
    it suffices to show that $q$ does not become split over the function field of $\wt{\Gr}$,
    as $\pi$ then also cannot become split over this field.

 Since an anisotropic $4$-dimensional quadratic form with the trivial discriminant is similar to a $2$-fold Pfister form, we may also assume $n>1$.

Since  $j_{2^{n-1}}=1$ in the $J$-invariant of $q$,
the $J$-summand $R$ of $\MKn{\Gr}$ decomposes as a sum of non-isomorphic motives $R\simeq R_1\oplus R_2$ (see Section~\ref{sec:kn-ogr}).

Note that $\pi$ remains anisotropic  over the function field of $\Gr_K$: 
this field is a purely transcendental field extension of the function field of $\Gr$,
and $\pi$ is isometric to a ``generic'' Pfister form given by a transcendence basis of it.

Since the form $\wt q$ becomes Witt-equivalent to $\pi$ over the function field of $\Gr_K$,
its $J$-invariant over this field can be related to the one of a Pfister form \cite[Ex.~3.2]{Vish-u-inv}.
In particular, 
we can conclude that $\wt j_{2^{n-1}}>0$.
Thus, the $J$-summand $\wt R$ of $\MKn{\wt{\Gr}}$ decomposes as $\wt R\simeq \wt{R_1}\oplus\wt{R_2}$.

For the proof below, the Tate twists of the motives involved play no essential role. 
The reader may therefore safely ignore them, although we include them for the sake of formal correctness.

We claim that for 
any $s\in \ZZ$ the following holds:
\begin{equation}
\label{eq:claim}
\wt{R_1}\simeq (R_1)_K \ot L_\alpha \not\simeq (R_1)_K \sh{s}, \quad \wt{R_2}\simeq (R_2)_K.     
\end{equation}
We first show how the theorem follows from this claim.

Assume that $q$ becomes 
    split over $K(\wt{\Gr})$ and we will derive a contradiction from it.     
    The variety $\Gr$ splits over $K(\wt{\Gr})$, and hence $(R_1)_{K(\wt{\Gr})}$ splits as well.
    By \hyperref[lm:rel-mot]{Motivic Spreading-Out} 
    we get 
\begin{equation}\label{eq:R_i_mult_first_proof}
    (R_1)_K \otimes \bigoplus_{i\in\mathcal I}\left (\wt{R_1}\oplus\wt{R_2}\right) \sh i
    \simeq \bigoplus_{j\in\mathcal J}\left (\wt{R_1}\oplus\wt{R_2}\right)           \sh j
\end{equation}
for some finite multisets of integers 
$\mathcal I$, $\mathcal J$. 
However, $(R_1)_K \otimes \wt{R_2}$ decomposes as a direct sum of 
Tate twists of 
$(R_1)_K$: indeed, 
one has $\wt{R_2}\simeq (R_2)_K$ by~\eqref{eq:claim} and applies the multiplication table 
from Proposition~\ref{prop:kn-ogr2}. 
Thus, 
a Tate twist of 
the motive $(R_1)_K$ appears in the RHS of~(\ref{eq:R_i_mult_first_proof}),
and by the Krull--Schmidt property it has to be isomorphic either to
a Tate twist of 
$\wt{R_1}$,
or to 
a Tate twist of 
$\wt{R_2}$. The first possibility is explicitly excluded by~(\ref{eq:claim}),
and the second possibility is excluded by the computation of $\oKn$ of these motives (see Definition~\ref{def:j-summand}).
Hence we arrived at a contradiction.

It remains to prove the claim~\eqref{eq:claim}. 
First, we show that $\wt{R_1} \not\simeq (R_1)_K \sh{s} $ for any $s\in\ZZ$.
Indeed, over the function field of $\Gr_K$ the form $q$ splits, and so does $R_1$,
but the form $\wt{q}$ becomes Witt-equivalent to an anisotropic Pfister form, 
and so $\wt{R_1}$ does not split.

Second, over $K(P)$ the forms $q$ and $\wt{q}$ become Witt-equivalent,
and therefore the motives $(R_1)_{K(\pi)}$
and $(\wt{R_1})_{K(\pi)}$ decompose into direct sums of the Tate twists of the same indecomposable summand~$N$\footnote{In fact, it follows from Vishik's result~\cite[Cr.~3.5]{VishGenPoint} (Main Tool Lemma) that both $R_1$ and $\wt{R_1}$ remain indecomposable over $K(\pi)$, but we do not need this for the proof.}:
\[
(R_1)_{K(\pi)} \simeq N \otimes \bigoplus_{i\in \mathcal E}\un \sh i, \quad (\wt{R_1})_{K(\pi)}\simeq N \otimes \bigoplus_{i\in \wt{\mathcal E}} \un \sh i
\]
for some finite multisets of integers ${\mathcal E}, \wt{\mathcal E}$ (see Lemma~\ref{lm:ri-field-ext}).
Hence 
the motives $\bigoplus_{s\in \wt{\mathcal E}} (R_1)_K\sh{s}$
and  $\bigoplus_{s'\in\mathcal E} \wt{R_1}\sh{s'}$ become isomorphic after base change to $K(P)$.

By \hyperref[lm:rel-mot]{Motivic Spreading-Out} we get that 
\[
    \bigoplus_{s\in \wt{\mathcal E}} (R_1)_K \sh{s} \otimes \MKn{P} \simeq \bigoplus_{s'\in {\mathcal E}} \wt{R_1}\sh{s'} \otimes \MKn{P}.
\]
Note that $\MKn{P}$ decomposes as a direct sum of the Tate twists of the invertible motives $\un$ and $L_\alpha$, see Example~\ref{ex:J-summand-n-Pfister}.
Since a tensor product of an indecomposable motive with an invertible motive is still indecomposable,
we get that a Tate twist of $(R_1)_K$ has to be isomorphic either to a Tate twist of $\wt{R_1}$ or to a Tate twist of $\wt{R_1}\ot L_\alpha$.
Since we showed already that the first possibility cannot happen, $(R_1)_K$ is isomorphic to $\wt{R_1}\ot L_\alpha(i_0)$
for some $i_0\in\ZZ$. Tensoring this isomorphism with $L_\alpha(-i_0)$ (note that $L_\alpha^{\otimes 2}\simeq \un$, see Example~\ref{ex:J-summand-n-Pfister}),
we get
\[
    \wt{R}_1 \simeq (R_1)_K \ot L_\alpha(-i_0).
\]
To get the claimed isomorphism, it suffices to note that $i_0$ can be chosen to be zero. The field extension $K(P)/k$ is purely transcendental,
and hence $R_1$ remains indecomposable over it. Therefore by Corollary~\ref{cr:well-def}, the motives $R_1$ and $R_1(i_0)$
are not isomorphic over this field for any $i_0 \notin (2^n-1)\ZZ$. On the other hand, $\wt{R_1}$ and $(R_1)_K$ become isomorphic,
as the quadratic forms $q$ and $\wt q$ become similar. This forces $i_0$ to be zero modulo $2^n-1$.

Finally, the second isomorphism of~\eqref{eq:claim} follows from the first one
and the multiplication table of Proposition~\ref{prop:kn-ogr2}. 
This finishes the first proof of the theorem.
\end{proof}

\end{document}